\documentclass[10pt,a4paper]{article}
\usepackage{amsfonts}

\usepackage{mathrsfs}

\usepackage{stmaryrd}
\usepackage{amsmath}
\usepackage{amssymb}
\usepackage{xcolor}
\usepackage{bbm}
\usepackage{mathrsfs}
\usepackage{graphicx}
\usepackage{lipsum}
\usepackage{appendix}

\usepackage{enumerate}
\usepackage{theorem}
\usepackage{indentfirst}
\usepackage{hyperref}
\hypersetup{
	colorlinks=true,
	linkcolor=blue,
	citecolor=red,
}
\makeatletter
\def\tank#1{\protected@xdef\@thanks{\@thanks
		\protect\footnotetext[0]{#1}}}
\def\bigfoot{
	
	\@footnotetext}
\makeatother

\renewcommand{\theequation}{\arabic{section}.\arabic{equation}}
\newcommand{\ea}{\end{array}}

\allowdisplaybreaks[4]

\newtheorem{theorem}{Theorem}[section]

\newtheorem{lemma}{Lemma}[section]
\newtheorem{definition}{Definition}[section]
\newtheorem{remark}{Remark}[section]
\numberwithin{equation}{section}

{\theorembodyfont{\rmfamily}
}

\newenvironment{proof}[1][\normalfont\bfseries Proof]{
	\noindent #1.\hspace{0.5em}%
	\ignorespaces%
}{%
	\hfill $\square$%
	\par%
}

\renewcommand{\theequation}{\arabic{section}.\arabic{equation}}

\begin{document}
\title{{\Large \bf Averaging principle for slow--fast systems of rough stochastic differential equations}}
\author{{Miaomiao Li$^{a}$},~~{Yongge Li$^{a,c}$},~~{Bin Pei$^{a,c}$}\footnote{Corresponding author: binpei@nwpu.edu.cn},~~{Yong Xu$^{a,c}$}
	\\
	\scriptsize $a.$ School of Mathematics and Statistics, Northwestern Polytechnical University, Xi'an 710072, China \\
    \scriptsize $c.$ MOE Key Laboratory of Complexity Science in Aerospace, Northwestern Polytechnical University, Xi'an 710072, China }

\date{}
\maketitle
\begin{center}
	\begin{minipage}{145mm}
		
		{\bf Abstract.} In this paper, we apply the theory of rough stochastic differential equations to the study of slow--fast systems and establish the corresponding averaging principle. Within the framework of stochastic controlled rough paths, we employ a Khasminskii-type time discretization method to prove that, as the time-scale separation parameter $\varepsilon$ tends to zero, the slow component converges to the solution of the averaged rough stochastic differential equation in an appropriate H\"{o}lder topology.

\vspace{3mm} {\bf Keywords: Rough stochastic differential equations; Averaging principle; Slow--fast system}

	\end{minipage}
\end{center}

\tableofcontents

\section{Introduction}

The theory of rough stochastic differential equations (RSDEs for short), recently developed by Friz et al. \cite{FHL24},
gives meaning and well-posedness of equations of the form
\begin{equation}\label{inteq1}
\mathrm{d} X_t=b_t(X_t)\mathrm{d}t+\sigma_t(X_t)\mathrm{d}W_t+f_t(X_t)\mathrm{d}\boldsymbol{\eta}_t,
\end{equation}
where $W=W(\omega)$ is a Brownian motion and $\boldsymbol{\eta}=(\eta,\eta^{(2)})$ is a deterministic $\alpha$-H\"{o}lder rough path with $\alpha\in(1/3,1/2]$. The coefficients
$$
b_t(x)=b(t,\omega,x),
~~~~\sigma_t(x)=\sigma(t,\omega,x),
~~~~f_t(x)=f(t,\omega,x),
$$
together with $f_t^\prime(x)=f^\prime(t,\omega,x)$, are progressively measurable in $(t,\omega)$, and $(f,f^\prime)$ is a stochastic controlled rough path in the sense of \cite[Definition 3.1]{FHL24}.
The theory provides a unified approach to It\^{o}'s theory of stochastic differential equations (SDEs for short) and Lyons' theory of rough differential equations (RDEs for short).
Indeed, when $f\equiv 0$, Eq. (\ref{inteq1}) reduces to a classical SDE, whose well-posedness can be established under suitable Lipschitz and growth conditions on the coefficients.
In this setting, the coefficients are required to be non-anticipative, as ensured by their progressive measurability, so that the stochastic integrals are
well-defined and standard martingale methods can be applied.
On the other hand, when $\sigma \equiv 0$, Eq. (\ref{inteq1}) reduces to an RDE driven by the rough path $\boldsymbol{\eta}$.
In this case, Lyons' rough path theory \cite{Ly98} establishes well-posedness under the assumption that the vector field $f$ is sufficiently regular, typically requiring bounded derivatives up to order three.

The interest in studying RSDEs stems from their applications in various areas,
including pathwise stochastic filtering, pathwise stochastic optimal control, and mean-field analysis of stochastic systems with common noise.
An important and compelling motivation for studying RSDEs comes in the form of ``doubly stochastic differential equations" (doubly SDEs), namely:
\begin{equation}\label{doubleSDE}
\mathrm{d}X_t=b_t(X_t)\mathrm{d}t+\sigma_t(X_t)\mathrm{d}W_t+f_t(X_t) \mathrm{d}B_t,
\end{equation}
where $B=B(\omega)$ is a Brownian motion independent of $W$, and the equation is considered conditionally on the realization of $B$.
This class of equations has a history spanning more than four decades and provides a natural framework for studying $N$-particle systems in which each particle is driven by its own Brownian motion $W^i, i=1,\cdots,N$, as well as by a common noise $B$.
Under suitable assumptions, as $N\to\infty$, the empirical measure of the particle system converges to a random measure $\mu_t=\mathcal L(X_t ~|~ \sigma(B_s, s\leq t))$,
which is the conditional law of the solution $X$ to Eq. (\ref{doubleSDE}) given the common noise $B$.
This limiting behavior is known as conditional propagation of chaos.
For a more comprehensive discussion of the motivations for studying RSDEs and their applications, we refer the reader to \cite{FHL24}.

It is worth emphasizing that (\ref{inteq1}) is more general than (\ref{doubleSDE}).
Indeed, if the stochastic process $B$ has sample paths that are H\"{o}lder continuous of order $\alpha\in(1/3,1/2]$ and admits a suitable rough path lift,
then the deterministic rough path $\boldsymbol{\eta}$ in \eqref{inteq1} can be viewed as a sample path of the enhanced process $\mathbf{B} = (B, B^{(2)})$ (where $B^{(2)}$ denotes the iterated integral of $B$).
For instance, the driving signal $B$ may be fractional Brownian motion with Hurst parameter $H< 1/2$, or more general Gaussian processes, provided that their sample paths admit a suitable rough path lift.

The goal of this work is to apply the theory of RSDEs to slow--fast systems and to establish an averaging principle for such systems.
To this end, we consider the following slow--fast system:
\begin{equation}\label{inteq}
	\left\{ \begin{aligned}
		&\mathrm{d} X_t^\varepsilon= b_t (X_t^\varepsilon,Y_t^\varepsilon) \mathrm{d} t+\sigma_t (X_t^\varepsilon)\mathrm{d}  W_t +f_t X_t^\varepsilon \mathrm{d} \boldsymbol{\eta}_t ,\\
		&\mathrm{d} Y_t^\varepsilon=\frac 1\varepsilon h_t (X_t^\varepsilon,
		Y_t^\varepsilon) \mathrm{d} t+\frac 1{\sqrt{\varepsilon}} g_t (X_t^\varepsilon,
		Y_t^\varepsilon)  \mathrm{d}  W_t,\\
		&X_0^\varepsilon=\xi, ~~ Y_0^\varepsilon=\gamma,
	\end{aligned}  \right.
\end{equation}
where $\varepsilon>0$ is a small parameter characterizing the separation of time scales between the slow
component $X_t^\varepsilon$ and the fast component $Y_t^\varepsilon$,
$\xi$ and $\gamma$ are $\mathcal F_0$-measurable random variables defined on the probability space $(\Omega,\mathcal{F},\mathbb{P})$.
The coefficients $b,\sigma, f,h,g$ satisfy certain assumptions, which will be detailed in Section \ref{AP} below.
Slow--fast systems appear frequently in many real-world dynamical systems,
including climate dynamics, material science, biology, and chemical kinetics; see, e.g., \cite{EE03,Ki01} and the references therein.
However, the analysis of such systems is challenging due to the widely separated time scales and the cross interactions between the slow and fast components.
The averaging principle provides an effective approach to overcoming these difficulties.
The key idea is to construct an effective approximation of the slow component by averaging its parameters with respect to the fast variables.
This effective system no longer depends on the fast component and is therefore more suitable for analysis and simulation.

Since the averaging principle for ordinary differential equations was established by Bogoliubov and Mitropolsky \cite{BM61},
it has attracted increasing attention and stimulated a growing body of research.
For slow--fast systems driven by Brownian motion, the averaging principle has been extensively studied; we refer the reader to \cite{C09,CF09,CL17,GR16,HLL22,K68,LRSX20} and the references therein.
For slow--fast systems driven by fractional Brownian motion with Hurst parameter $H > 1/2$,
some notable works include \cite{HL20,HXPW22,LGQ25,LS22,PIX23,PIX20,PSX24,PXW20,SXW22}.
These developments naturally raise the question of whether the averaging principle still holds for slow--fast systems driven by fractional Brownian motion with Hurst parameter $H<1/2$, or more generally, by irregular (non-semimartingale) signals.
From a mathematical standpoint, this presents significant challenges due to the increased
roughness and the lack of both the semimartingale and Markov properties.

Motivated by these considerations, Pei et al. \cite{PIX21} considered slow--fast systems in which the slow component is driven by a fractional Brownian motion with Hurst parameter $H \in (1/3, 1/2]$, while the fast component is driven by a Brownian motion, and established an averaging principle using fractional calculus.
Subsequently, Inahama \cite{In22} extended this result to a more general setting using controlled rough path theory, where the slow component is driven by a general random $\alpha$-H\"{o}lder rough path with $\alpha \in (1/3, 1/2)$; see also \cite{In25} for an extension to the more singular regime $\alpha \in (1/4, 1/3)$.
Recently, Pei et al. \cite{PHSX23} further extended the framework to slow--fast systems in which both the slow and fast components are driven by fractional Brownian motions with Hurst parameter $H \in (1/3, 1/2]$, and established an almost sure averaging principle based on controlled rough path theory.
Beyond averaging principles, other asymptotic behaviors of slow--fast systems driven by irregular signals have also been investigated; see \cite{YX25,YX26,YXP25}.
We note that the aforementioned studies mainly concern finite-dimensional RDEs.
In the infinite-dimensional setting, Li et al. \cite{LLPX25} established an averaging principle for semilinear slow--fast rough partial differential equations (RPDEs for short) using controlled rough path theory, with the semigroup incorporated into the definition of controlled rough paths, following the approach of \cite{GH19}.
However, the convergence of the slow component to the solution of the averaged equation in \cite{LLPX25} depends on the underlying semigroup.
More recently, Li et al. \cite{LPXY26} extended this analysis to a monotone family of interpolation Hilbert spaces, thereby removing the dependence of the convergence result on the semigroup.

However, we would like to emphasize that the references mentioned above on slow--fast RDEs and slow--fast RPDEs employs the random rough path method.
The key idea of this approach is to treat $W$ and $\boldsymbol{\eta}=(\eta,\eta^{(2)})$ jointly as a random rough path, denoted by $\mathbf{M}=\mathbf{M}(\omega)=(M(\omega), M^{(2)}(\omega))$, where the first level is given by $M(\omega):=(W(\omega),\eta)$ and the second level $M^{(2)}(\omega)$ is naturally specified via four blocks, given by
\begin{equation*}
\int W \otimes \mathrm{d} W, ~\int \eta \otimes \mathrm{d} W,~\int W \otimes \mathrm{d} \eta:=W \otimes \eta-\int (\mathrm{d} W) \otimes \eta ~\text{and}~\eta^{(2)}.
\end{equation*}
Here, all $\mathrm{d} W$-integrals are understood in the It\^{o} sense, and $\eta^{(2)}$ is the second level component of the rough path $\boldsymbol{\eta}$.
Once a suitable joint lift $\mathbf{M}=\mathbf{M}(\omega)$ has been constructed, random rough path methods rely on deterministic analysis and therefore cannot benefit from the partial martingale structure inherent in Eq. (\ref{inteq}).

To this end, this work aims to fully intertwine stochastic and rough analysis, providing a powerful approach to studying the averaging principle for slow--fast systems driven by Brownian motion and deterministic rough paths.
Motivated by \cite{FHL24}, we employ the theory of RSDEs to investigate the averaging principle for system (\ref{inteq}).
At the heart of this theory is a new class of processes known as ``stochastic controlled rough paths", which extends the classical notion of controlled rough paths (see \cite{G04}).
Although conceptually related to rough semimartingales \cite{FZK23} in their ability to combine martingales with adapted controlled processes, stochastic controlled rough paths are analytically very different, being based on an extension of stochastic sewing \cite{Le20}.
Within this framework, we demonstrate that the slow component converges to the solution of the averaged equation in an appropriate H\"{o}lder topology.
More precisely, under appropriate assumptions and using a time discretization argument, we rigorously derive the following convergence result:
\begin{equation*}
\lim_{\varepsilon\rightarrow 0}  \sup_{0 \leq s < t \leq T} \frac {\mathbb E |X_t^\varepsilon-\bar{X}_t-(X_s^\varepsilon-\bar{X}_s)|^p}{|t-s|^{\bar{\alpha}}}=0,~~\text{for}~p \geq 2,
\end{equation*}
where $\bar{X}$ is the solution of the averaged equation (see (\ref{aveq}) below) and $\bar{\alpha}$ is as stated in condition ($\mathbf{A4}$).
Notably, our results also extend and improve upon existing results in several respects.
First, we avoid imposing the excessive regularity requirements on the coefficients.
Second, we substantially relax the assumptions on the coefficients: for instance, for the drift term $b$,
unlike \cite{LLPX25,LPXY26}, we no longer require it to be bounded but only to have linear growth; furthermore, we can relax the coefficients to be progressively measurable rather than deterministic coefficient fields.
In particular, within the framework of stochastic controlled rough paths, we can obtain the $L^p$-integrability of the solution to Eq. (\ref{inteq}) for $p \geq 2$.

The paper is organized as follows: In Section \ref{sect2}, we introduce some notations related to functional spaces, stochastic controlled rough paths, and rough stochastic integrals, and present the main result of this paper.
In Section \ref{sect3}, we provide a detailed proof of the main result.
In the Appendix, we give detailed proofs of some estimates for the reader's convenience.

\section{Preliminaries and main result}\label{sect2}

We first introduce some notations and concepts that will be used throughout the paper.
We fix a finite time horizon $T>0$.
Denote by $\mathbf{N}:=\{1,2,3,\cdots\}$ and $\mathbf{N}_0:=\mathbf{N}\cup\{0\}$ the sets of positive and nonnegative integers, respectively, and by $\mathbb{R}$ the set of real numbers.
For $a,b \in \mathbb{R}$, we write $a\wedge b=\min \{a,b\}$ and $a\vee b= \max\{a,b\}$.
Let $V$ and $\bar V$ be Euclidean spaces,
and let $|\cdot|$ and $\langle\cdot,\cdot\rangle$ denote the Euclidean norm and inner product, respectively.
We denote by $\mathcal{L}(V;\bar V)$ the space of bounded linear operators from $V$ to $\bar V$.
For simplicity of notation, the matrix and operator norms will also be denoted by $|\cdot|$.
For nonnegative quantities $a$ and $b$, we write $a\lesssim b$ if there exists a generic constant $C>0$ such that $a\leq Cb$.
Throughout the paper, the notation $C$ with or without subscripts will denote a generic positive constant, whose value may change from line to line, and $C$ with subscripts will be used to emphasize that it depends on certain parameters.

\subsection{Rough paths}

Let $Y:[0,T]\to\mathbb{R}^d$ be a path. For $0\leq s\leq t\leq T$, we define its increment by
\begin{equation*}
Y_{s,t}:=Y_t-Y_s.
\end{equation*}
For $\alpha\in(0,1]$, we define the $\alpha$-H\"{o}lder seminorm of $Y$ by
\begin{equation}\label{onepath}
|Y|_{\alpha}:=\sup_{0\leq s<t\leq T}
\frac{|Y_{s,t}|}{|t-s|^{\alpha}},
\end{equation}
and denote by
$$
\mathcal{C}^{\alpha}([0,T];\mathbb{R}^d):=\{Y:[0,T]\to\mathbb{R}^d: |Y|_{\alpha}<\infty\}$$
the space of $\alpha$-H\"{o}lder continuous functions from $[0,T]$ into $\mathbb{R}^d$.

Let $\Delta_{[0,T]} := \{(s, t) \in [0,T] \times [0,T]: s < t\}$ denote the simplex over $[0,T]$.
For a finite-dimensional vector space $V$, we consider a two-parameter function $A:\Delta_{[0,T]}\to V$, where $V$ is typically taken to be $\mathbb R^{d \times d}$.
Similarly, for two-parameter functions one can also introduce the notion of H\"{o}lder continuity.
For $\alpha\in(0,1]$, we define the H\"{o}lder norm of $A$ by
\begin{equation}\label{twopara}
|A|_{\alpha}:=
\sup_{(s,t) \in \Delta_{[0,T]}}
\frac{|A_{s,t}|}{|t-s|^{\alpha}}.
\end{equation}
We denote by $\mathcal{C}^{\alpha}(\Delta_{[0,T]};V)$ the space of $\alpha$-H\"{o}lder continuous two-parameter functions on $\Delta_{[0,T]}$ with values in $V$.

We now recall the definition of a two-step, $\alpha$-H\"{o}lder rough path (see e.g. \cite[Chapter 2]{FH20}).

\begin{definition}\label{RP}
	Let $\alpha \in (1/3, 1/2]$.
A pair $\boldsymbol{\eta} =(\eta,\eta^{(2)})$ is called a two-step, $\alpha$-H\"{o}lder rough path on $[0,T]$ with values in $\mathbb{R}^d$ if
	$\eta \in \mathcal{C}^\alpha ([0,T];\mathbb{R}^d)$, $\eta^{(2)} \in \mathcal{C}^{2\alpha}(\Delta_{[0,T]};\mathbb{R}^{d \times d})$ and Chen's relation:	
\begin{equation*}
 \eta^{(2)}_{s,t}- \eta^{(2)}_{u,t} - \eta^{(2)}_{s,u} = \eta_{s,u} \otimes \eta_{u,t}
\end{equation*}
holds for every $0\leq s \leq u \leq t \leq T$.
The space of all such two-step $\alpha$-H\"{o}lder rough paths is denoted by $\mathscr{C}^{\alpha}=\mathscr{C}^{\alpha}([0,T]; \mathbb{R}^d)$.
For $\boldsymbol{\eta}=(\eta,\eta^{(2)}), \bar{\boldsymbol{\eta}}= (\bar{\eta},\bar{\eta}^{(2)}) \in \mathscr{C}^{\alpha}$, we define the rough path metric and seminorm by
\begin{equation*}
	\varrho_{\alpha}(\boldsymbol{\eta},\bar{\boldsymbol{\eta}}) = |\eta - \bar{\eta}|_{\alpha} + |\eta^{(2)} - \bar{\eta}^{(2)}|_{2\alpha}	 ~~\text{and}~~\interleave \boldsymbol{\eta} \interleave_\alpha:=|\eta|_\alpha +\sqrt{ |\eta^{(2)}|_{2\alpha} }.
\end{equation*}
\end{definition}

\subsection{Rough stochastic integral}

From now on, we work on a filtered probability space $(\Omega,\mathcal{F},\{\mathcal{F}_t\}_{t\ge0},\mathbb{P})$ satisfying the usual conditions.
Expectation with respect to $\mathbb{P}$ is denoted by $\mathbb{E}$.

For any $p<\infty$, we denote by $L^p(\Omega; V)$ the space of all $V$-valued $p$-integrable random variables, equipped with the norm
\begin{equation*}
\|\xi\|_p:=\left(\mathbb{E}|\xi|^p\right)^{\frac 1 p}.
\end{equation*}
Let $L^\infty(\Omega; V)$ denote the space of all essentially bounded $V$-valued measurable functions on $\Omega$, with the norm defined by
\begin{equation*}
\|\xi\|_{\infty}
:=\operatorname*{ess\,sup}_{\omega\in\Omega}|\xi(\omega)|.
\end{equation*}
Throughout the paper, whenever there is no risk of confusion, we simply write $L^p$ and $L^\infty$ for $L^p(\Omega; V)$ and $L^\infty(\Omega; V)$, respectively.

We next extend the notions in (\ref{onepath}) and (\ref{twopara}) to the stochastic processes $Y: [0,T] \times \Omega \to V$ and $A: \Delta_{[0,T]} \times \Omega \to V$, which will be used throughout the analysis of RSDEs.
We say that $Y$ and $A$ are $L^p$-integrable if $Y_t, A_{s,t} \in L^p (\Omega; V)$ for all $t \in [0,T]$ and $(s,t)\in \Delta_{[0,T]}$.
For $Y: [0,T] \times \Omega \to V$, we define the $\alpha$-H\"{o}lder seminorm
\begin{equation*}
\|Y\|_{\alpha,p}:=\sup_{0\leq s<t\leq T} \frac{\|Y_{s,t}\|_p}{|t-s|^{\alpha}}.
\end{equation*}
We denote by $\mathcal{C}^\alpha ([0,T]; L^p)$ the space of processes $Y$ for which $\|Y\|_{\alpha,p} <\infty$.
Similarly, for the two-parameter process $(A_{s,t})_{(s,t) \in \Delta_{[0,T]}}$, we set
\begin{equation*}
\|A\|_{\alpha,p}:=\sup_{(s,t) \in \Delta_{[0,T]}} \frac{\|A_{s,t}\|_p}{|t-s|^{\alpha}}.
\end{equation*}
Finally, for a two-parameter process $A$, we define the conditional expectation operator $\mathbb{E}_{\bullet}A$ by
\begin{equation*}
(s,t;\omega) \mapsto \mathbb{E}_s A_{s,t} (\omega) := \mathbb{E}[A_{s,t} \mid \mathcal{F}_s](\omega).
\end{equation*}
This notation will be used in what follows in the definition of stochastic controlled rough paths and rough stochastic integrals.

We now recall the notion of a stochastic controlled rough path, as introduced in \cite[Definition 3.1]{FHL24} and \cite[Definition 2.2]{HZ26}.

\begin{definition}\label{CRP}
(\textit{Stochastic controlled rough paths}).
Let $p \in [2, \infty]$ and
let $\boldsymbol{\eta} =(\eta,\eta^{(2)}) \in \mathscr{C}^\alpha ([0,T]; \mathbb{R}^d)$ for some $\alpha \in (1/3,1/2]$.
Let $ Y:[0,T] \times \Omega\to V$ and $Y^\prime:[0,T] \times \Omega\to\mathcal{L}(\mathbb{R}^{d};V)$ be progressively measurable processes.
The pair $(Y,Y^\prime )$ is called a stochastic controlled rough path of $p$-integrability and $(\beta,\beta')$-H\"{o}lder regularity with $\beta, \beta' \in (0,\alpha]$, if the following conditions hold:
\begin{enumerate}[(i)]
\item
The process $Y$ satisfies
\begin{equation*}
\|Y_0\|_p < \infty, \quad   \|Y\|_{\beta,p} := \sup_{0 \leq s < t \leq T} \frac{\|Y_{s,t}\|_p}{|t - s|^\beta} < \infty.
\end{equation*}

\item The Gubinelli derivative
$Y^{\prime}$ of $Y$ satisfies
\begin{equation*}
\|Y^{\prime}_0\|_p < \infty, \quad  \|Y^{\prime}\|_{\beta',p} := \sup_{0 \leq s < t \leq T} \frac{\|Y^{\prime}_{s,t}\|_p}{|t - s|^{\beta'}} < \infty.
\end{equation*}

\item
 The remainder
	\begin{equation}\label{remainder}
		R_{s,t}^Y = Y_{s,t}-Y_s^{\prime}  \eta_{s,t}
	\end{equation}
satisfies
\begin{equation*}
\|\mathbb{E}_{\bullet} R^Y\|_{\beta+\beta',p} := \sup_{(s,t) \in \Delta_{[0,T]}} \frac{\|\mathbb{E}_s R_{s,t}^Y\|_p}{|t - s|^{\beta+\beta'}} < \infty.
\end{equation*}
\end{enumerate}
\end{definition}

The space of all such stochastic controlled rough paths will be denoted by $\mathbf{D}_{\eta}^{\beta, \beta'}L^p([0,T], \Omega; V)$ or simply written $\mathbf{D}_{\eta}^{\beta, \beta'}L^p$.
We endow the space $\mathbf{D}_{\eta}^{\beta, \beta'}L^p$ with the following seminorm (and sometimes we will use $\|\cdot, \cdot\|_{\eta, \beta, \beta',p ,[0,T]}$ to emphasize the time horizon):
\begin{equation}\label{norm}
	\|Y,Y^{\prime}\|_{\eta, \beta, \beta',p}=
	\|Y\|_{\beta,p}
	+ \|Y^{\prime}\|_{\beta',p}
	+\|\mathbb E_\bullet R^Y\|_{\beta+\beta',p} .
\end{equation}
The pseudometric between two stochastic controlled rough paths $(Y, Y^{\prime})\in \mathbf{D}_{\eta}^{\beta, \beta'}L^p $ and $(\bar{Y}, \bar{Y}^{\prime}) \in \mathbf{D}_{\bar{\eta}}^{\beta, \beta'}L^p$ with another $\bar{\boldsymbol{\eta}} \in \mathscr{C}^\alpha ([0,T]; \mathbb{R}^d)$, can be defined as follows:
\begin{equation}\label{dis}
	\|Y-\bar{Y}, Y^{\prime}-\bar{Y}^{\prime}\|_{\eta,\bar{\eta}, \beta, \beta',p}=
	\|Y-\bar{Y}\|_{\beta,p}
	+ \|Y^{\prime}-\bar{Y}^{\prime}\|_{\beta',p}
	+\|\mathbb E_\bullet R^Y-\mathbb E_\bullet \bar{R}^{\bar{Y}}\|_{\beta+\beta',p},
\end{equation}
where $\bar{R}_{s,t}^{\bar{Y}} = \bar{Y}_{s,t}-\bar{Y}_s^{\prime}  \bar{\eta}_{s,t}$ and ``triangle inequality" for the quantity defined in (\ref{dis}) holds only in the sense that
\begin{equation*}
\|Y-\bar{Y},Y^{\prime}-\bar{Y}^{\prime}\|_{\eta,\bar{\eta}, \beta, \beta',p} \leq \|Y-\hat{Y},Y^{\prime}-\hat{Y}^{\prime}\|_{\eta,\hat{\eta}, \beta, \beta',p}+\|\hat{Y}-\bar{Y}, \hat{Y}^{\prime}-\bar{Y}^{\prime}\|_{\hat{\eta},\bar{\eta}, \beta, \beta',p},
\end{equation*}
for another $\hat{\boldsymbol{\eta}} \in \mathscr{C}^\alpha ([0,T]; \mathbb{R}^d)$ and $(\hat{Y}, \hat{Y}^{\prime}) \in \mathbf{D}_{\hat{\eta}}^{\beta, \beta'}L^p$.

\begin{remark}
(i) For the pseudometric introduced in (\ref{dis}), we observe that if $\boldsymbol{\eta}=\bar{\boldsymbol{\eta}}$, then $\|\cdot,\cdot\|_{\eta,\eta, \beta, \beta',p}=\|\cdot,\cdot\|_{\eta,\beta, \beta',p}$, where $\|\cdot,\cdot\|_{\eta,\beta,\beta',p}$ being the seminorm defined in (\ref{norm}).

(ii) When the time interval $[0,T]$ is replaced by a subinterval $[s,t]\subset[0,T]$, all relevant (semi)norms and related notation are indexed explicitly by the time interval. For instance, we write $\|Y\|_{\beta,p,[s,t]},\|Y,Y'\|_{\eta,\beta,\beta',p,[s,t]}$, and similarly for other related quantities.
\end{remark}

With the notion of stochastic controlled rough paths introduced above, we define the rough stochastic integral of a progressively measurable process $Y: [0,T] \times \Omega \to \mathcal L(\mathbb{R}^d; V)$ against a rough path $\boldsymbol{\eta} =(\eta,\eta^{(2)}) \in \mathscr{C}^\alpha ([0,T]; \mathbb{R}^d)$.

\begin{definition}\label{RoughInt}
(\cite[Theorem 3.4]{FHL24} or \cite[Proposition 2.4]{HZ26}).
Let $\boldsymbol{\eta}=(\eta,\eta^{(2)}) \in \mathscr{C}^{\alpha}([0,T];\mathbb{R}^{d})$ with $\alpha \in (1/3, 1/2]$.
Let $(Y,Y^{\prime}) \in \mathbf{D}_{\eta}^{\beta, \beta'} L^p([0,T], \Omega ; \mathcal L(\mathbb{R}^d; V)) $ be a stochastic controlled rough path with $p \in [2, \infty], \beta \in (0, \alpha]$, and $\beta' \in (0, \beta]$ satisfy $\alpha + \beta > \frac{1}{2}, \alpha + \beta + \beta' > 1$.
Then the rough stochastic integral of $Y$ with respect to $\boldsymbol{\eta}$ is well-defined by
\begin{equation*}
\int_{0}^{t} Y_{s} \mathrm{d}  \boldsymbol{\eta}_{s}:=\int_{0}^{t} (Y_{s}, Y^{\prime}_s) \mathrm{d}  \boldsymbol{\eta}_{s}:=\lim_{| \pi|\to 0}\sum_{[u,v]\in \pi} (Y_{u} \eta_{u,v}+Y_{u}^{\prime} \eta^{(2)}_{u,v}),
\end{equation*}
where the limit is taken in the sense of convergence in probability, along any partitions $\pi$ of $[0,t]$ as mesh $| \pi|$ tending to zero.
Moreover, for every $(s, t) \in \Delta_{[0,T]}$, the integral satisfies the following bound:
\begin{align}
\left\| \int_s^t Y_r \mathrm{d} \boldsymbol{\eta}_r - Y_s  \eta_{s,t}-Y_s^{\prime} \eta_{s,t}^{(2)} \right\|_p
\lesssim & \left(\interleave \boldsymbol{\eta} \interleave_{\alpha} \| Y \|_{\beta,p} + \interleave \boldsymbol{\eta} \interleave_{\alpha}^2 \sup_{r \in [s,t]} \| Y_r^{\prime} \|_p \right) |t - s|^{\alpha + \beta} \nonumber\\
&+ \left(\interleave \boldsymbol{\eta} \interleave_{\alpha} \| \mathbb E_\bullet R^Y \|_{\beta + \beta',p} + \interleave \boldsymbol{\eta} \interleave_{\alpha}^2 \| \mathbb E_\bullet Y^\prime \|_{\beta',p} \right) |t - s|^{\alpha + \beta + \beta'},  \label{int} \\
\left\| \mathbb E_s \left[\int_s^t Y_r \mathrm{d}  \boldsymbol{\eta}_r - Y_s  \eta_{s,t} - Y^{\prime}_s \eta^{(2)}_{s,t} \right] \right\|_p
\lesssim & \left(\interleave \boldsymbol{\eta} \interleave_{\alpha} \| \mathbb E_\bullet R^Y \|_{\beta + \beta',p} + \interleave \boldsymbol{\eta} \interleave_{\alpha}^2 \| \mathbb E_\bullet Y^{\prime} \|_{\beta',p} \right) |t - s|^{\alpha + \beta + \beta'}. \label{Eint}
\end{align}

\end{definition}

The following lemma establishes the continuity of the rough stochastic integral.
In particular, it provides a metric estimate for two rough stochastic integrals defined with respect to the same reference rough path.
A similar argument applies to the case of different reference rough paths; see, for example, \cite[Corollary 3.5]{FHL24}.
The estimate below is sufficient for the purposes of this paper, and the proof is included in the Appendix for the reader's convenience.

\begin{lemma} \label{stab}
Let $\boldsymbol{\eta}=(\eta,\eta^{(2)}) \in \mathscr{C}^{\alpha}([0,T];\mathbb{R}^{d})$, and let $(Y,Y^{\prime}), (\bar{Y},\bar{Y}^{\prime}) \in \mathbf{D}_{\eta}^{\beta, \beta'} L^p([0,T], \Omega; \mathcal L(\mathbb{R}^d; V))$, where $p,\alpha,\beta,\beta'$ satisfy the assumptions of
Definition~\ref{RoughInt}. Then the integration map
\begin{equation*}
(Y,Y^{\prime}) \mapsto (Z,Z^{\prime}):= \left(\int_0^t Y_s \mathrm{d} \boldsymbol{\eta}_s, Y \right) \in \mathbf{D}_{\eta}^{\alpha,\beta} L^p ([0,T], \Omega; V)
\end{equation*}
is well-defined. If $T \leq 1$, then the following estimate holds:
\begin{align}\label{Int}
 \left\| \int_0^\cdot Y_s \mathrm{d} \boldsymbol{\eta}_s, Y \right\|_{\eta, \alpha, \beta,p}
 \lesssim & \interleave \boldsymbol{\eta} \interleave_{\alpha} (1 + \interleave \boldsymbol{\eta} \interleave_{\alpha}) (\|Y_0\|_p+\|Y_0^{\prime}\|_p)+\|Y\|_{\beta,p}  \nonumber\\
 &+ \interleave \boldsymbol{\eta} \interleave_{\alpha} (1 + \interleave \boldsymbol{\eta} \interleave_{\alpha}) \|Y, Y^{\prime}\|_{\eta, \beta, \beta',p} T^{\beta'}.
\end{align}
Moreover, for $T\leq1$ and $(Y,Y^\prime),(\bar Y,\bar Y^\prime) \in \mathbf{D}_{\eta}^{\beta, \beta'} L^p([0,T], \Omega; \mathcal L(\mathbb{R}^d; V))$, we have
\begin{align}\label{disrest}
 \left\| \int_0^\cdot Y_s-\bar{Y}_s \mathrm{d} \boldsymbol{\eta}_s, Y-\bar{Y} \right\|_{\eta, \alpha, \beta,p} \lesssim &\interleave \boldsymbol{\eta} \interleave_{\alpha} (1 + \interleave \boldsymbol{\eta} \interleave_{\alpha}) (\|Y_0-\bar{Y}_0\|_p+\|Y_0^{\prime}-\bar{Y}_0^{\prime}\|_p)
  +\|Y - \bar{Y}\|_{\beta,p} \nonumber\\
 &+ \interleave \boldsymbol{\eta} \interleave_{\alpha} (1 + \interleave \boldsymbol{\eta} \interleave_{\alpha})
 \|Y-\bar{Y}, Y^{\prime}-\bar{Y}^{\prime}\|_{\eta, \beta, \beta',p} T^{\beta'}.
 \end{align}
\end{lemma}

With the definition of the rough stochastic integral in hand, we consider the following $\mathbb{R}^n$-valued RSDE driven by a $d_1$-dimensional Brownian motion $(W_t)$ and a rough path $\boldsymbol{\eta}=(\eta,\eta^{(2)}) \in \mathscr{C}^{\alpha}([0,T];\mathbb{R}^{d})$:
\begin{equation}\label{rsde}
\mathrm{d} X_t=b_t (X_t)\mathrm{d}t+\sigma_t(X_t) \mathrm{d} W_t +f_t X_t \mathrm{d} \boldsymbol{\eta}_t, ~~~~X_0=\xi.
\end{equation}
Here, the coefficients $b: [0,T] \times \Omega \times \mathbb{R}^{n}  \to \mathbb{R}^{n}$ and $\sigma: [0,T] \times \Omega \times \mathbb{R}^{n} \to \mathbb{R}^{n \times d_1} $ are progressively measurable, and $(f, f^{\prime}) \in \mathbf{D}_{\eta}^{\beta, \beta'} L^\infty([0,T], \Omega; \mathcal L(\mathbb{R}^d; \mathbb{R}^n))$ is assumed to be a stochastic controlled rough path.

\begin{definition}\label{defi}(\cite[Definition 3.1]{HZ26})
A continuous $\{\mathcal F_t\}$-adapted process $\{X_t\}_{t\in[0,T]}$ is called a $p$-integrable solution to the RSDE (\ref{rsde}) if the following conditions are satisfied:
\begin{enumerate}[(i)]
\item
The integrability condition
$$\int_0^T |b_t(X_t)| \mathrm{d} t + \int_0^T |\sigma_t \sigma_t^\top (X_t)| \mathrm{d} t<\infty$$
holds $\mathbb P$-a.s..
\item
There exist parameters $p \geq 2$, $\beta\in(0,\alpha]$, and $\beta'\in(0,\beta]$ satisfying $\alpha + \beta > \frac{1}{2}, \alpha + \beta + \beta' > 1$
such that the process $(fX, f'X + f(fX))$
is a stochastic controlled rough path belonging to $\mathbf{D}_{\eta}^{\beta, \beta'} L^p([0,T], \Omega; \mathcal L(
\mathbb{R}^d; \mathbb{R}^{n}))$.

\item
For every $t\in[0,T]$,
\begin{equation*}
X_t = \xi + \int_0^t b_s(X_s) \mathrm{d} s + \int_0^t \sigma_s(X_s) \mathrm{d} W_s + \int_0^t f_s X_s \mathrm{d} \boldsymbol{\eta}_s, ~~\mathbb P \text{-a.s.}.
\end{equation*}
\end{enumerate}
\end{definition}

It follows from \cite[Theorem 3.5]{HZ26} that, under suitable assumptions, Eq. (\ref{rsde}) admits a unique solution in the sense of Definition \ref{defi} for every $\xi \in L^p (\Omega, \mathcal F_0; \mathbb{R}^n)$.

\subsection{Main result}\label{AP}

Let $(\Omega, \mathcal{F}, \{\mathcal{F}_t\}_{t \in [0, T]},\mathbb{P})$ be a filtered probability space satisfying the usual conditions and supporting a $d_1$-dimensional standard Brownian motion $(W_t)_{t\in[0,T]}$.
We consider the following slow--fast system of rough stochastic differential equations:
\begin{equation}\label{eq1}
	\left\{ \begin{aligned}
		&\mathrm{d} X_t^\varepsilon= b_t (X_t^\varepsilon,Y_t^\varepsilon) \mathrm{d} t+\sigma_t (X_t^\varepsilon)\mathrm{d}  W_t +f_t X_t^\varepsilon \mathrm{d} \boldsymbol{\eta}_t ,\\
		&\mathrm{d} Y_t^\varepsilon=\frac 1\varepsilon h_t (X_t^\varepsilon,
		Y_t^\varepsilon) \mathrm{d} t+\frac 1{\sqrt{\varepsilon}} g_t (X_t^\varepsilon,
		Y_t^\varepsilon)  \mathrm{d}  W_t,\\
		&X_0^\varepsilon=\xi, ~~ Y_0^\varepsilon=\gamma,
	\end{aligned}  \right.
\end{equation}
where
$\boldsymbol{\eta}=(\eta, \eta^{(2)})$ be a deterministic rough path in $\mathscr{C}^{\alpha}([0,T];\mathbb{R}^{d})$ with $\alpha \in (1/3, 1/2]$.
We assume that the coefficients
\begin{equation*}
 b: [0,T] \times \Omega \times \mathbb{R}^n \times  \mathbb{R}^m \to \mathbb{R}^{n},
\end{equation*}
and
\begin{equation*}
 \sigma: [0,T] \times \Omega \times \mathbb{R}^{n} \to  \mathbb{R}^{n \times d_1}
\end{equation*}
are progressive measurable in $(t,\omega)$, namely, for every fixed $(x,y)\in\mathbb R^n\times\mathbb R^m$, their restrictions to $[0,t]\times\Omega$ are
$\mathcal B([0,t])\otimes\mathcal F_t$-measurable for every $t\in[0,T]$.
Moreover, we assume that
\begin{equation*}
h: [0,T]  \times  \mathbb{R}^{n}  \times  \mathbb{R}^{m} \to \mathbb{R}^{m},
~~~~g: [0,T]  \times \mathbb{R}^{n} \times  \mathbb{R}^{m} \to \mathbb{R}^{m \times d_1}
\end{equation*}
are measurable mappings.

We shall impose the following assumptions on the coefficients $b, \sigma,f, h$ and $g$ appearing in the slow--fast system (\ref{eq1}).

	\begin{enumerate}
		
\item [$({\mathbf{A1}})$] Let $p \in [2,\infty), \alpha \in (1/3,1/2]$, and $\beta \in (0, \alpha]$. Assume that there exists a constant $C>0$ such that for all $s, t \in [0,T]$, $x,x_1,x_2 \in  \mathbb{R}^n$ and $y, y_1, y_2 \in \mathbb{R}^m$ we have
\begin{align}
 \operatorname*{ess\,sup}_{\omega\in\Omega}  |b_t(x_1,y_1)-b_s(x_2,y_2)| \leq & C(|t-s|+|x_1-x_2|+|y_1-y_2|), \label{F1Lip}\\
 \operatorname*{ess\,sup}_{\omega\in\Omega} |\sigma_t(x_1)-\sigma_s(x_2)| \leq & C(|t-s|+|x_1-x_2|). \label{F2Lip}
\end{align}
Moreover, there exist $\mathbb{R}_+$-valued $\{\mathcal F_t\}$-adapted processes $K^b$ and $K^\sigma$ such that
\begin{align}
|b_t(x,y)| \leq &  K_t^b(\omega)+C(|x|+|y|), \label{bbound}\\
 |\sigma_t(x)| \leq & K_t^\sigma(\omega)+C|x|. \label{sigbound}
	\end{align}
The processes $K^b$ and $K^\sigma$ satisfy
\begin{equation*}
\left[ \mathbb E \left( \int_0^T |K_t^b|^{n^b} \mathrm{d} t \right)^{\frac p {n^b}} \right]^{\frac 1p} <\infty,
~~~~\left[ \mathbb E \left( \int_0^T |K_t^\sigma|^{n^\sigma} \mathrm{d} t \right)^{\frac p {n^\sigma}} \right]^{\frac 1p} <\infty,
~~\text{and}~~\sup_{t \in [0,T]} \mathbb E |K_t^b|^2 <\infty,
\end{equation*}
where the parameters $n^b$ and $n^\sigma$ are chosen such that
\begin{equation*}
n^b \geq \frac 1{1-(\alpha+\beta)}\vee p,~~~~n^\sigma \geq \frac 2{1-2\beta}\vee p.
\end{equation*}

\item[$({\mathbf{A2}})$] For any $T>0$, there exist $\lambda>0, C>0$ and $C_T>0$ such that for all $s, t \in [0,T]$, $x,x_1,x_2 \in  \mathbb{R}^n$ and $y, y_1, y_2 \in \mathbb{R}^m$ we have
\begin{equation}\label{mon}
2\langle h_t(x, y_1)-h_t(x,y_2), y_1-y_2\rangle+|g_t(x, y_1)-g_t(x,y_2)|^2 \leq -\lambda |y_1-y_2|^2 ,
\end{equation}
and
\begin{align*}
|h_t(x_1, y_1)-h_s(x_2,y_2)| \leq & C (|t-s|+|x_1-x_2|+|y_1-y_2|), \\
|g_t(x_1,y_1)-g_s(x_2,y_2)| \leq & C (|t-s|+|x_1-x_2|+|y_1-y_2|),\\
|h_t(x,y)| \leq & C_T (1+|x|+|y|), \\
|g_t(x,y)| \leq & C_T (1+|x|+|y|).
\end{align*}

\item [$({\mathbf{A3}})$]
There exist $\kappa>0, C_T >0$ such that for any $t \in [0,T], x \in \mathbb{R}^n, y \in \mathbb{R}^m$ we have
\begin{equation*}
	2\langle h_t(x, y), y\rangle+(p-1)|g_t(x, y)|^2 \leq -\kappa |y|^2+C_T(1+|x|^2).
\end{equation*}

\item [$({\mathbf{A4}})$] Let $\bar{\alpha}:=(\frac 12-\frac 1{n^\sigma}) \wedge \alpha$. Assume that there exist constants $\beta\in(0,\bar{\alpha}]$
and $\beta'\in(0,\beta]$ satisfying
$$\alpha+\beta> \frac 12 ~~\text{and} ~~\bar{\alpha}+\beta+\beta'>1,$$
such that $(f,f')$ is a stochastic controlled rough path with
$$(f, f^{\prime}) \in \mathbf{D}_{\eta}^{\beta, \beta'} L^\infty([0,T], \Omega; \mathcal L(\mathbb R^{d}; \mathbb{R}^{n})).$$
Furthermore, for some constant $K>0$,
\begin{equation}\label{sup}
\operatorname*{ess\,sup}_{t \in [0,T],\omega\in\Omega} |f_t| \vee |f_t^\prime|  \vee \|f, f^\prime\|_{\eta, \beta, \beta',\infty} \leq K.
\end{equation}
\end{enumerate}

\begin{remark}
(i) Conditions $(\mathbf{A1})$ and $(\mathbf{A2})$ ensure the existence and uniqueness of solutions to system (\ref{eq1}).
Compared with \cite[Assumption 3.2]{HZ26}, we impose the additional condition
$\sup_{t\in[0,T]}\mathbb{E}|K_t^b|^2<\infty,$
which is needed to estimate $\Psi_k(s,r)$ in the proof of the averaging principle; see Lemma \ref{phiest} for details.

(ii) Condition (\ref{mon}) ensures the exponential ergodicity of the frozen equation (see Eq. (\ref{frozen}) below),
whereas condition $(\mathbf{A3})$ guarantees the existence of an invariant measure for this equation.

(iii) Condition $(\mathbf{A4})$ ensures that the rough stochastic integral is well-defined and is also essential to the proof of the averaging principle. In particular, the parameter $\bar{\alpha}$ plays a key role in deriving time-increment estimates for the slow component of system (\ref{eq1}); see the proof of Lemma \ref{Xdifflem}.
\end{remark}

The following theorem gives the existence and uniqueness result for system (\ref{eq1}), is a direct consequence of the theory established in \cite[Section 3]{HZ26}. The proof is deferred to the Appendix.

\begin{theorem}\label{wellpose} Let $ p \in [2,\infty)$.
Assume that $(\mathbf{A1})$, $(\mathbf{A2})$ and $(\mathbf{A4})$ hold.
Then, for any initial values $\xi \in L^p (\Omega, \mathcal F_0; \mathbb{R}^n), \gamma\in L^p (\Omega, \mathcal F_0; \mathbb{R}^m)$,
system (\ref{eq1}) admits a unique solution $(X^\varepsilon,Y^\varepsilon)$ and for $T>0$, $(X^\varepsilon ,f X^\varepsilon)\in  \mathbf{D}_{\eta}^{\bar{\alpha}, \beta} L^p([0,T], \Omega; \mathbb{R}^n) $ and $ (Y^\varepsilon ,0)  \in  \mathbf{D}_{\eta}^{\bar{\alpha}, \beta} L^p([0,T], \Omega; \mathbb{R}^m) $.
In addition, for every $t \in [0,T]$,
\begin{equation*}
	\left\{ \begin{aligned}
X_t^\varepsilon=& \xi+ \int_0^t b_s (X_s^\varepsilon,Y_s^\varepsilon) \mathrm{d} s+ \int_0^t \sigma_s (X_s^\varepsilon)\mathrm{d}  W_s + \int_0^t f_s X_s^\varepsilon \mathrm{d} \boldsymbol{\eta}_s, \\
Y_t^\varepsilon=&\gamma+\frac 1\varepsilon \int_0^t h_s (X_s^\varepsilon,Y_s^\varepsilon) \mathrm{d} s+\frac 1{\sqrt{\varepsilon}} \int_0^t g_s (X_s^\varepsilon,
		Y_s^\varepsilon)  \mathrm{d}  W_s.
\end{aligned} \right.
\end{equation*}
\end{theorem}

The averaged equation associated with system \eqref{eq1} is given by
\begin{equation}\label{aveq}
	\left\{ \begin{aligned}
		\mathrm{d} \bar{X}_t&=\bar{b}_t (\bar{X}_t) \mathrm{d} t+\sigma_t (\bar{X}_t)\mathrm{d}  W_t +f_t \bar{X}_t \mathrm{d} \boldsymbol{\eta}_t,\\
		\bar{X}_0&=\xi,
	\end{aligned} \right.
\end{equation}
where the averaged drift coefficient is defined by $\bar{b}_t (x):=\displaystyle \int_{\mathbb{R}^m} b_t (x,y) \mu^{t,x} (\mathrm{d} y)$ and $\mu^{t,x}$ denotes the unique invariant measure for the transition semigroup of the corresponding frozen equation
\begin{equation}\label{frozen}
	\left\{ \begin{aligned}
		\mathrm{d} Y_s&=h_t(x,Y_s)\mathrm{d} s+g_t(x,Y_s) \mathrm{d} \widetilde{W}_s,\\
		Y_0&= y,
	\end{aligned} \right.
\end{equation}
where $\{\widetilde{W}_s\}_{s\geq0}$ is a $d_1$-dimensional Brownian motion defined on another probability space $(\widetilde{\Omega} ,\widetilde{\mathcal F},\{\widetilde{\mathcal F}_t\}_{t\geq0},\widetilde{\mathbb P})$, and independent of $\{W_t\}_{t \in [0,T]}$.

It follows from the Lipschitz continuity of $b$ in (\ref{F1Lip}) that $\bar{b}: [0,T] \times \Omega \times \mathbb{R}^n  \to \mathbb{R}^{n} $ is also Lipschitz continuous.
More precisely, for any $x_1,x_2 \in \mathbb{R}^n$ we have
\begin{equation}\label{Fbar}
	|\bar{b}_t(x_1)-\bar{b}_s(x_2)| \leq C (|t-s|+|x_1-x_2|)
\end{equation}
almost surely for all $s,t\in[0,T]$. Thus, Eq. \eqref{aveq} admits a unique global solution $\{\bar{X}_t\}_{t\in[0,T]}$, see \cite[Theorem 3.5]{HZ26}.

Now we  formulate the main result of this paper.

\begin{theorem}\label{MainRes}
	Suppose that $(\mathbf{A1})$-$(\mathbf{A4})$ hold. Then for any $p \in [ 2, \infty)$ we have
	\begin{equation}\label{Averaging}
\lim_{\varepsilon\rightarrow 0}  \sup_{0 \leq s < t \leq T} \frac {\mathbb E |X_t^\varepsilon-\bar{X}_t-(X_s^\varepsilon-\bar{X}_s)|^p}{|t-s|^{\bar{\alpha}}}=0.
	\end{equation}
\end{theorem}

\section{Proof of the main result}\label{sect3}

\subsection{Some a priori estimates}

\begin{lemma}\label{funCRP}
Suppose that condition $(\mathbf{A1})$ holds. For $p \in [2,\infty)$ and $T>0$,	let $(f,f') \in \mathbf{D}_{\eta}^{\beta, \beta'} L^\infty([0,T], \Omega; \mathcal L(\mathbb R^{d}; \mathbb{R}^{n}))$ and let $(X^\varepsilon,
(X^\varepsilon)^\prime) \in \mathbf{D}_{\eta}^{\bar{\alpha}, \beta} L^p([0,T], \Omega; \mathbb{R}^{n})$ be the solution of the slow component of system (\ref{eq1}). 	
	Then $(f X^\varepsilon, (f X^\varepsilon)^\prime)$ belongs to $ \mathbf{D}_{\eta}^{\beta, \beta'}L^p([0,T], \Omega; \mathcal L(\mathbb R^{d}; \mathbb{R}^{n}))$ and satisfies the following bound:
	$$\|f X^\varepsilon, (f X^\varepsilon)^\prime\|_{\eta, \beta, \beta',p}
	\leq C_T K(1+K) \left( \sup_{t\in [0,T]}\|X_t^\varepsilon\|_p+\|X^\varepsilon, (X^\varepsilon)^\prime\|_{\eta, \bar{\alpha}, \beta,p} \right).$$
\end{lemma}
\begin{proof}
By (\ref{norm}), it is easy to see that
\begin{equation*}
\|f X^\varepsilon, (f X^\varepsilon)^\prime\|_{\eta, \beta, \beta',p}=\|f X^\varepsilon\|_{\beta,p}+\|(f X^\varepsilon)^\prime\|_{\beta',p}+\|\mathbb E_\bullet R^{f X^\varepsilon}\|_{\beta+\beta',p}.
\end{equation*}
To estimate $\|fX^\varepsilon\|_{\beta,p}$, we first control its increments. By (\ref{sup}) we have
\begin{align*}
\|f_t X_t^\varepsilon-f_s X_s^\varepsilon \|_p \leq & \|(f_t-f_s)X_t^\varepsilon\|_p + \|f_s (X_t^\varepsilon-X_s^\varepsilon)\|_p \\
\leq &\|f\|_{\beta, \infty} \|X_t^\varepsilon\|_p |t-s|^\beta+ \|f_s\|_\infty \|X^\varepsilon\|_{\bar{\alpha}, p} |t-s|^{\bar{\alpha}}\\
\leq & K \|X_t^\varepsilon\|_p |t-s|^\beta+ K \|X^\varepsilon\|_{\bar{\alpha}, p} |t-s|^{\bar{\alpha}}.
\end{align*}
Consequently,
\begin{align}\label{f11}
\|fX^\varepsilon\|_{\beta,p} \leq K \sup_{t \in [0,T]}\|X_t^\varepsilon\|_p +C_T K\|X^\varepsilon\|_{\bar{\alpha}, p} .
\end{align}
For $\| (fX^\varepsilon)^{\prime} \|_{\beta',p}$,  it follows from (\ref{sup}) that
\begin{align*}
\|(fX^\varepsilon)^{\prime}_{s,t}\|_p =&\|f_t^\prime  X_t^\varepsilon+ f_t f_t X_t^\varepsilon -f_s^\prime  X_s^\varepsilon - f_s f_s X_s^\varepsilon \|_p  \\
\leq & \|(f_t^\prime-f_s^\prime) X_t^\varepsilon \|_p +\|f_s^\prime (X_t^\varepsilon-X_s^\varepsilon)\|_p+\|f_t(f_t-f_s)X_t^\varepsilon\|_p \\
&+\|f_t f_s (X_t^\varepsilon-X_s^\varepsilon)\|_p+ \|(f_t-f_s) f_s X_s^\varepsilon\|_p  \\
\leq & \|f_t^\prime-f_s^\prime\|_\infty  \|X_t^\varepsilon \|_p+\|f_s^\prime\|_\infty \|X_t^\varepsilon-X_s^\varepsilon\|_p +\|f_t\|_\infty \|f_t-f_s\|_\infty \|X_t^\varepsilon\|_p \\
&+\|f_t\|_\infty \|f_s\|_\infty \|X_t^\varepsilon-X_s^\varepsilon\|_p+ \|f_t-f_s\|_\infty \|f_s\|_\infty \|X_s^\varepsilon\|_p \\
\leq & \|f^\prime\|_{\beta',\infty} \|X_t^\varepsilon \|_p |t-s|^{\beta'}+ K \|X^\varepsilon\|_{\bar{\alpha}, p}  |t-s|^{\bar{\alpha}}+K \|f\|_{\beta, \infty} \|X_t^\varepsilon \|_p |t-s|^{\beta} \\
&+K^2 \|X^\varepsilon\|_{\bar{\alpha}, p}  |t-s|^{\bar{\alpha}}+ K\|f\|_{\beta, \infty}  \|X_s^\varepsilon \|_p |t-s|^{\beta}\\
\leq & K \sup_{t\in [0,T]}\|X_t^\varepsilon\|_p |t-s|^{\beta'}+K \|X^\varepsilon\|_{\bar{\alpha}, p}  |t-s|^{\bar{\alpha}}+2K^2 \sup_{t\in [0,T]}\|X_t^\varepsilon\|_p |t-s|^{\beta}+K^2 \|X^\varepsilon\|_{\bar{\alpha}, p}  |t-s|^{\bar{\alpha}}.
\end{align*}
Thus one has
\begin{align}\label{fpri}
\| (fX^\varepsilon)^{\prime} \|_{\beta',p}=\sup_{0 \leq s<t \leq T} \frac {\|(fX^\varepsilon)^{\prime}_{s,t} \|_p} {|t-s|^{\beta'}}
\leq  C_T K(1+K) \left( \sup_{t\in [0,T]}\|X_t^\varepsilon\|_p+\|X^\varepsilon\|_{\bar{\alpha}, p}\right).
\end{align}
From (\ref{remainder}), (\ref{sup}) and the properties of conditional expectation, it follows that
\begin{align*}
\|\mathbb E_s R^{fX^\varepsilon}_{s,t}\|_p=&\|\mathbb E_s ( f_t X_t^\varepsilon -f_s X_s^\varepsilon -(fX^\varepsilon)_s^\prime \eta_{s,t} )\|_p \\
\leq & \|\mathbb E_s [( f_t -f_s) (X_t^\varepsilon -X_s^\varepsilon)]\|_p +\|\mathbb E_s[(f_t-f_s-f_s^\prime \eta_{s,t}) X_s^\varepsilon]\|_p \\
&+\|\mathbb E_s [f_s (X_t^\varepsilon -X_s^\varepsilon-f_s X_s^\varepsilon \eta_{s,t})]\|_p \\
\leq & \|( f_t -f_s) (X_t^\varepsilon -X_s^\varepsilon)\|_p +\|X_s^\varepsilon \mathbb E_s [R_{s,t}^f]\|_p +\| f_s \mathbb E_s [R^{X^\varepsilon}_{s,t}]\|_p \\
\leq & \|f\|_{\beta,\infty}\|X^\varepsilon\|_{\bar{\alpha}, p} |t-s|^{\bar{\alpha}+\beta}+\|\mathbb E_s R_{s,t}^f\|_\infty \|X_s^\varepsilon\|_p
+\|f_s\|_\infty \|\mathbb E_s R^{X^\varepsilon}_{s,t}\|_p \\
\leq & K \|X^\varepsilon\|_{\bar{\alpha}, p} |t-s|^{\bar{\alpha}+\beta} +\|\mathbb E_\bullet R^f\|_{\beta+\beta', \infty} \|X_s^\varepsilon\|_p |t-s|^{\beta+\beta'}
+K\|\mathbb E_\bullet R^{X^\varepsilon}\|_{\bar{\alpha}+\beta,p} |t-s|^{\bar{\alpha}+\beta}.
\end{align*}
It is easy to obtain that
\begin{align}\label{f13}
\| \mathbb E_\bullet R^{fX^\varepsilon} \|_{\beta + \beta',p} \leq & C_T K \left(\|X^\varepsilon\|_{\bar{\alpha}, p}+\|\mathbb E_\bullet R^{X^\varepsilon}\|_{\bar{\alpha}+\beta,p}\right) +K  \sup_{t\in [0,T]}\|X_t^\varepsilon\|_p \nonumber\\
\leq & C_T K \|X^\varepsilon, (X^\varepsilon)^\prime\|_{\eta, \bar{\alpha}, \beta,p}+K  \sup_{t\in [0,T]}\|X_t^\varepsilon\|_p.
\end{align}
Combining estimates (\ref{f11}), (\ref{fpri}), and (\ref{f13}), we obtain
\begin{equation*}
\|f X^\varepsilon, (f X^\varepsilon)^\prime\|_{\eta, \beta, \beta',p} \leq C_T K(1+K) \left( \sup_{t\in [0,T]}\|X_t^\varepsilon\|_p+\|X^\varepsilon, (X^\varepsilon)^\prime\|_{\eta, \bar{\alpha}, \beta,p}\right).
\end{equation*}
The proof is completed.
\end{proof}

\begin{lemma}\label{slowest}	
		Let $\xi \in L^p (\Omega, \mathcal F_0; \mathbb{R}^n), \gamma \in L^p (\Omega, \mathcal F_0; \mathbb{R}^m)$. Then there exists a constant $C_{T,K,\interleave\boldsymbol{\eta}\interleave_\alpha}>0$ dependent on the parameters $T$, $K$, and
$\interleave\boldsymbol{\eta}\interleave_\alpha$ such that	
\begin{equation}\label{X1}
			\|X^\varepsilon, (X^\varepsilon)^\prime\|_{\eta, \bar{\alpha}, \beta,p} \leq  C_{T, K, \interleave\boldsymbol{\eta} \interleave_{\alpha}} (1+\|\xi\|_p+\|\gamma\|_p), \end{equation}
and
\begin{equation}\label{Yres}
\sup_{t \in [0,T]} \|Y_t^\varepsilon\|_p \leq C_{T, K, \interleave\boldsymbol{\eta} \interleave_{\alpha}} (1+\|\xi \|_p+\|\gamma \|_p).
\end{equation}	
\end{lemma}
\begin{proof}
For $|Y_t^\varepsilon|^2$, applying It\^{o}'s formula (cf. \cite[Theorem 4.2.5]{LR15}) we have
\begin{align*}
| Y_t^\varepsilon |^2
=|\gamma|^2+\frac 2\varepsilon \int_0^t  \langle h_s (X_s^\varepsilon, Y_s^\varepsilon), Y_s^\varepsilon \rangle \mathrm{d} s
+\frac 2{\sqrt{\varepsilon}} \int_0^t  \langle  g_s (X_s^\varepsilon, Y_s^\varepsilon) \mathrm{d} W_s, Y_s^\varepsilon \rangle
+\frac 1\varepsilon \int_0^t  | g_s (X_s^\varepsilon, Y_s^\varepsilon) |^2 \mathrm{d} s .
\end{align*}
Let $f(x):=x^{\frac p2}, x:=|Y_t^\varepsilon |^2$, applying It\^{o}'s formula again, we obtain
\begin{align*}
| Y_t^\varepsilon |^p
=& |\gamma|^p+\frac p\varepsilon \int_0^t  | Y_s^\varepsilon |^{p-2} \langle h_s (X_s^\varepsilon, Y_s^\varepsilon), Y_s^\varepsilon \rangle \mathrm{d} s \\
&+\frac p{\sqrt{\varepsilon}} \int_0^t | Y_s^\varepsilon |^{p-2} \langle   g_s (X_s^\varepsilon, Y_s^\varepsilon) \mathrm{d} W_s, Y_s^\varepsilon \rangle  \\
&+\frac p{2\varepsilon} \int_0^t  | Y_s^\varepsilon |^{p-2} | g_s (X_s^\varepsilon, Y_s^\varepsilon) |^2 \mathrm{d} s \\
&+\frac {p(p-2)}{2\varepsilon} \int_0^t  | Y_s^\varepsilon |^{p-4} | g_s (X_s^\varepsilon, Y_s^\varepsilon)^* Y_s^\varepsilon |^2 \mathrm{d} s.
\end{align*}
Taking the expectation of the above formula, we get
\begin{align*}
\frac {\mathrm{d} }{\mathrm{d} t} \mathbb E| Y_t^\varepsilon |^p
=&\frac p{2\varepsilon} \mathbb E \Big[ | Y_t^\varepsilon |^{p-2}  \big(2\langle h_t (X_t^\varepsilon, Y_t^\varepsilon), Y_t^\varepsilon \rangle
+| g_t (X_t^\varepsilon, Y_t^\varepsilon) |^2 \big) \Big] \\
&+\frac {p(p-2)}{2\varepsilon} \mathbb E \left[ | Y_t^\varepsilon |^{p-4} | g_t (X_t^\varepsilon, Y_t^\varepsilon)^* Y_t^\varepsilon |^2\right] \\
\leq &\frac p{2\varepsilon} \mathbb E \Big[ | Y_t^\varepsilon |^{p-2}  \big(2\langle h_t (X_t^\varepsilon, Y_t^\varepsilon), Y_t^\varepsilon \rangle
+(p-1)| g_t (X_t^\varepsilon, Y_t^\varepsilon) |^2 \big) \Big] .
\end{align*}
By conditions $({\mathbf{A3}})$ and Young's inequality we have
\begin{align*}
\frac {\mathrm{d} }{\mathrm{d} t} \mathbb E|  Y_t^\varepsilon|^p
\leq& -\frac {\kappa p}{2\varepsilon} \mathbb E |Y_t^\varepsilon |^p +\frac {p}{2\varepsilon} \mathbb E \big[ | Y_t^\varepsilon |^{p-2} C_T(1+|X_t^\varepsilon|^2)  \big] \\
\leq & -\frac {p(\kappa -\epsilon) }{2\varepsilon} \mathbb E |Y_t^\varepsilon |^p
+\frac {C_{p,T}}{2\varepsilon} (1+\mathbb E |X_t^\varepsilon|^p),
\end{align*}
where we used Young's inequality for a constant $\epsilon$ satisfying $\kappa-\epsilon>0$.
The comparison theorem implies that
\begin{align}\label{Yest}
\mathbb E|  Y_t^\varepsilon|^p
\leq & \mathbb E |\gamma|^p e^{-\frac {p(\kappa-\epsilon )}{2\varepsilon} t}+ \frac {C_{p,T}}{2\varepsilon} \int_0^t e^{-\frac {p(\kappa-\epsilon )}{2\varepsilon} (t-s)} (1+\mathbb E |X_s^\varepsilon|^p) \mathrm{d} s  \nonumber\\
\leq & \mathbb E |\gamma|^p e^{-\frac {p(\kappa-\epsilon )}{2\varepsilon} t}+\left(1+\sup_{s\in [0,t] }\mathbb E|X_s^\varepsilon|^p \right) \cdot \frac {C_{p,T}}{2\varepsilon} \int_0^t e^{-\frac {p(\kappa-\epsilon )}{2\varepsilon} (t-s)} \mathrm{d} s \nonumber\\
\leq & \mathbb E |\gamma|^p+C_{p,T} \left(1+\sup_{s\in [0,t] }\mathbb E|X_s^\varepsilon|^p \right).
\end{align}

		Now we estimate $\|X^\varepsilon,(X^\varepsilon)^\prime \|_{\eta, \bar{\alpha}, \beta,p}$. It is easy to see that
		\begin{align*}
			\|X^\varepsilon,(X^\varepsilon)^\prime \|_{\eta, \bar{\alpha}, \beta,p}
			\leq & \|\xi, 0 \|_{\eta, \bar{\alpha}, \beta,p}
			+\left\|\int_0^\cdot b_s (X_s^\varepsilon,Y_s^\varepsilon) \mathrm{d} s, 0 \right\|_{\eta, \bar{\alpha}, \beta,p} \\
            &+\left\|\int_0^\cdot \sigma_s (X_s^\varepsilon) \mathrm{d} W_s, 0 \right\|_{\eta, \bar{\alpha}, \beta,p}
			+\left\|\int_0^\cdot f_s X_s^\varepsilon \mathrm{d} \boldsymbol{\eta}_s, f X^\varepsilon \right\|_{\eta, \bar{\alpha}, \beta,p}.
		\end{align*}
		It is clear that
        \begin{equation}\label{xi}
		\|\xi, 0\|_{\eta, \bar{\alpha}, \beta,p}=0.
        \end{equation}
		For the drift term, since
		\begin{align*}
			\left\|\int_0^\cdot b_s (X_s^\varepsilon,Y_s^\varepsilon) \mathrm{d} s, 0 \right\|_{\eta, \bar{\alpha}, \beta,p}
			=\left\|\int_0^\cdot b_s (X_s^\varepsilon,Y_s^\varepsilon) \mathrm{d} s \right\|_{\bar{\alpha}, p}
			+\left\| \mathbb E_\bullet \int_0^\cdot b_s (X_s^\varepsilon,Y_s^\varepsilon) \mathrm{d} s \right\|_{\bar{\alpha}+\beta,p}.
		\end{align*}
		By assumptions (\ref{F1Lip}) and (\ref{bbound}), together with H\"{o}lder's inequality and Minkowski's inequality, we obtain
\begin{align}\label{bst}
		 \left \| \int_s^t b_r (X_r^\varepsilon,Y_r^\varepsilon) \mathrm{d} r \right \|_p
\leq & \left \| \int_s^t b_r (X_r^\varepsilon,Y_r^\varepsilon)-b_r(0,0) \mathrm{d} r \right \|_p+ \left\|\int_s^t b_r(0,0) \mathrm{d} r \right \|_p \nonumber\\
\leq &  \int_s^t \|b_r (X_r^\varepsilon,Y_r^\varepsilon)-b_r(0,0)\|_p \mathrm{d} r +  \left[ \mathbb E \left(\int_s^t |b_r(0,0)|^{n^b}\mathrm{d} r \right)^{\frac p {n^b}} \right]^{\frac 1p} (t-s)^{1-\frac 1{n^b}}\nonumber\\
\leq & C\left(\sup_{t \in [0,T]} \|X_t^\varepsilon\|_p+ \sup_{t\in [0,T]} \|Y_t^\varepsilon\|_p \right) (t-s) + \left[ \mathbb E \left(\int_s^t |K_r^b|^{n^b}\mathrm{d} r \right)^{\frac p {n^b}} \right]^{\frac 1p} (t-s)^{1-\frac 1{n^b}} .
	\end{align}
Consequently,
		\begin{align}\label{F1sup}
			\left\|\int_0^\cdot b_s (X_s^\varepsilon,Y_s^\varepsilon) \mathrm{d} s \right\|_{\bar{\alpha}, p}
			\leq & C \left(\sup_{t \in [0,T]} \|X_t^\varepsilon\|_p+ \sup_{t\in [0,T]} \|Y_t^\varepsilon\|_p \right) T^{1-\bar{\alpha}}+ C T^{1-\frac 1{n^b}-\bar{\alpha}}.
		\end{align}
		For $\left\| \mathbb E_\bullet \int_0^\cdot b_s (X_s^\varepsilon,Y_s^\varepsilon) \mathrm{d} s \right\|_{\bar{\alpha}+\beta,p}$, (\ref{bst}) and the properties of conditional expectation implies that
		\begin{align}\label{F1alp}
			& \left\| \mathbb E_\bullet \int_0^\cdot b_s (X_s^\varepsilon,Y_s^\varepsilon) \mathrm{d} s \right\|_{\bar{\alpha}+\beta,p}
			\leq  \left\|  \int_0^\cdot b_s (X_s^\varepsilon,Y_s^\varepsilon) \mathrm{d} s \right\|_{\bar{\alpha}+\beta,p} \nonumber\\
            \leq & C \left(\sup_{t \in [0,T]} \|X_t^\varepsilon\|_p+ \sup_{t\in [0,T]} \|Y_t^\varepsilon\|_p \right) T^{1-\bar{\alpha}-\beta} +C T^{1-\frac 1{n^b}-\bar{\alpha}-\beta}.
		\end{align}
		Combining the above estimates, we obtain
		\begin{align}\label{F1res}
			\left\|\int_0^\cdot b_s (X_s^\varepsilon,Y_s^\varepsilon) \mathrm{d} s, 0 \right\|_{\eta, \bar{\alpha}, \beta,p}
			\leq & C \left(\sup_{t \in [0,T]} \|X_t^\varepsilon\|_p+ \sup_{t\in [0,T]} \|Y_t^\varepsilon\|_p \right)
              \left( T^{1-\bar{\alpha}-\beta}+T^{1-\bar{\alpha}} \right) \nonumber\\
             &+ C \left( T^{1-\frac 1{n^b}-\bar{\alpha}-\beta}+T^{1-\frac 1{n^b}-\bar{\alpha}} \right).
		\end{align}

For $\left\|\int_0^\cdot \sigma_s (X_s^\varepsilon) \mathrm{d} W_s, 0 \right\|_{\eta, \bar{\alpha}, \beta,p}$, we have
\begin{align*}
			\left\|\int_0^\cdot \sigma_s (X_s^\varepsilon) \mathrm{d} W_s, 0 \right\|_{\eta, \bar{\alpha}, \beta,p}
			=\left\|\int_0^\cdot \sigma_s (X_s^\varepsilon) \mathrm{d} W_s \right\|_{\bar{\alpha}, p}
			+\left\| \mathbb E_\bullet \int_0^\cdot \sigma_s (X_s^\varepsilon) \mathrm{d} W_s \right\|_{\bar{\alpha}+\beta,p}.
		\end{align*}
It is straightforward that
\begin{equation*}
\left\| \mathbb E_\bullet \int_0^\cdot \sigma_s (X_s^\varepsilon) \mathrm{d} W_s \right\|_{\bar{\alpha}+\beta,p}=0
\end{equation*}	
By the Burkholder--Davis--Gundy's inequality, H\"{o}lder's inequality, (\ref{F2Lip}) and (\ref{sigbound}), we obtain
		\begin{align}\label{sigst}
	 \left \| \int_s^t  \sigma_r(X_r^\varepsilon) \mathrm{d} W_r \right \|_p
\leq & \left\| \int_s^t  \sigma_r(X_r^\varepsilon)-\sigma_r(0) \mathrm{d} W_r \right \|_p +  \left\| \int_s^t  \sigma_r(0) \mathrm{d} W_r \right \|_p \nonumber\\
\leq & C \left( \int_s^t \|\sigma_r(X_r^\varepsilon)-\sigma_r(0)\|_p^2 \mathrm{d} r \right)^{\frac 12}+C \left[ \mathbb E \left(\int_s^t |\sigma_r(0)|^2 \mathrm{d} r \right)^{\frac p2} \right]^{\frac 1p} \nonumber\\
\leq & C \left( \int_s^t \|X_r^\varepsilon\|_p^2 \mathrm{d}r  \right)^{\frac 12} +C \left[ \mathbb E \left(\int_s^t |\sigma_r(0)|^{n^\sigma}\mathrm{d} r \right)^{\frac p {n^\sigma}} \right]^{\frac 1p} (t-s)^{\frac 12-\frac 1{n^\sigma}} \nonumber\\
\leq & C \sup_{t \in [0,T]}  \|X_t^\varepsilon\|_p (t-s)^{\frac 12}+ C \left[ \mathbb E \left(\int_s^t |K_r^\sigma|^{n^\sigma}\mathrm{d} r \right)^{\frac p {n^\sigma}} \right]^{\frac 1p} (t-s)^{\frac 12-\frac 1{n^\sigma}} \nonumber\\
\leq & C \sup_{t \in [0,T]}  \|X_t^\varepsilon\|_p (t-s)^{\frac 12}+ C (t-s)^{\frac 12-\frac 1{n^\sigma}}.
	\end{align}		
Using estimate (\ref{sigst}), we obtain
\begin{align*}
\left\|\int_0^\cdot \sigma_s (X_s^\varepsilon) \mathrm{d} W_s \right\|_{\bar{\alpha}, p}
\leq  C \sup_{t \in [0,T]}  \|X_t^\varepsilon\|_p T^{\frac 12-\bar{\alpha}}+ C T^{\frac 12-\frac 1{n^\sigma}-\bar{\alpha}}.
\end{align*}
	Therefore,
		\begin{equation}\label{sigres}
			\left\|\int_0^\cdot \sigma_s (X_s^\varepsilon) \mathrm{d} W_s, 0 \right\|_{\eta, \bar{\alpha}, \beta,p}
			\leq  C \sup_{t \in [0,T]}  \|X_t^\varepsilon\|_p T^{\frac 12-\bar{\alpha}}+ C T^{\frac 12-\frac 1{n^\sigma}-\bar{\alpha}}.
		\end{equation}

For $ \left\|\int_0^\cdot f_s X_s^\varepsilon \mathrm{d} \boldsymbol{\eta}_s, f X^\varepsilon \right\|_{\eta, \bar{\alpha}, \beta,p}$,
using (\ref{Int}), (\ref{f11}) and Lemma \ref{funCRP}, we have the following estimate for $T\leq 1$:
\begin{align}\label{G1Int}
&\left\|\int_0^\cdot f_s X_s^\varepsilon \mathrm{d} \boldsymbol{\eta}_s, f X^\varepsilon \right\|_{\eta, \bar{\alpha}, \beta,p}
\lesssim  \interleave \boldsymbol{\eta} \interleave_{\alpha} (1+\interleave \boldsymbol{\eta} \interleave_{\alpha}) (\|f_0 X_0^\varepsilon\|_p+\|(f X^\varepsilon)^\prime_0\|_p) \nonumber\\
&+\|f X^\varepsilon\|_{\beta,p}+\interleave \boldsymbol{\eta} \interleave_{\alpha} (1+\interleave \boldsymbol{\eta} \interleave_{\alpha})\|f X^\varepsilon, (f X^\varepsilon)^\prime\|_{\eta, \beta, \beta',p} T^{\alpha-\bar{\alpha}+\beta'}  \nonumber\\
\lesssim & \interleave \boldsymbol{\eta} \interleave_{\alpha} (1+\interleave \boldsymbol{\eta} \interleave_{\alpha}) (\|f_0 X_0^\varepsilon\|_p+\|f^\prime_0 X^\varepsilon_0\|_p+\|f_0 f_0 X_0^\varepsilon\|_p)+K \sup_{t \in [0,T]} \|X_t^\varepsilon\|_p+K \|X^\varepsilon\|_{\bar{\alpha}, p} T^{\bar{\alpha}-\beta} \nonumber\\
&+C_T K(1+K)  \interleave \boldsymbol{\eta} \interleave_{\alpha} (1+\interleave \boldsymbol{\eta} \interleave_{\alpha})\left( \sup_{t\in [0,T]}\|X_t^\varepsilon\|_p+\|X^\varepsilon, (X^\varepsilon)^\prime\|_{\eta, \bar{\alpha}, \beta,p}\right) T^{\alpha-\bar{\alpha}+\beta'} \nonumber\\
\lesssim & \interleave \boldsymbol{\eta} \interleave_{\alpha} (1+\interleave \boldsymbol{\eta} \interleave_{\alpha}) K(1+K) \|\xi \|_p
+K \sup_{t \in [0,T]} \|X_t^\varepsilon\|_p+K \|X^\varepsilon\|_{\bar{\alpha}, p} T^{\bar{\alpha}-\beta}  \nonumber\\
&+C_T K(1+K)  \interleave \boldsymbol{\eta} \interleave_{\alpha} (1+\interleave \boldsymbol{\eta} \interleave_{\alpha})\left( \sup_{t\in [0,T]}\|X_t^\varepsilon\|_p+\|X^\varepsilon, (X^\varepsilon)^\prime\|_{\eta, \bar{\alpha}, \beta,p}\right) T^{\alpha-\bar{\alpha}+\beta'}.
		\end{align}
Finally, combining estimates (\ref{xi}), (\ref{F1res}), (\ref{sigres}) and (\ref{G1Int}), we obtain, for $T \leq 1$,
\begin{align*}
& \|X^\varepsilon,(X^\varepsilon)^\prime\|_{\eta, \bar{\alpha}, \beta,p}
\lesssim  C_T(1+\|\xi \|_p+\|\gamma \|_p)+C_T K(1+K)\interleave \boldsymbol{\eta} \interleave_{\alpha} (1+\interleave \boldsymbol{\eta} \interleave_{\alpha})  \|\xi \|_p \\
&+C_T (1+ K(1+K)\interleave \boldsymbol{\eta} \interleave_{\alpha} (1+\interleave \boldsymbol{\eta} \interleave_{\alpha})) \|X^\varepsilon,(X^\varepsilon)^\prime\|_{\eta, \bar{\alpha}, \beta,p} (T^{1-\beta}+T+T^{\frac 12}+T^{\bar{\alpha}}+T^{\bar{\alpha}-\beta}+T^{\alpha+\beta'}+T^{\alpha-\bar{\alpha}+\beta'}),
\end{align*}
where we used estimates (\ref{Yest}) and $\sup_{t\in [0,T]}\|X_t^\varepsilon\|_p \leq \|X^\varepsilon\|_{\bar{\alpha}, p} T^{\bar{\alpha}} +\|\xi \|_p \leq \|X^\varepsilon,(X^\varepsilon)^\prime\|_{\eta, \bar{\alpha}, \beta,p} T^{\bar{\alpha}}+\|\xi \|_p$.
Assuming that the time horizon $T\in (0,1]$ is small enough such that $7 C_T (1+ K(1+K)\interleave \boldsymbol{\eta} \interleave_{\alpha} (1+\interleave \boldsymbol{\eta} \interleave_{\alpha})) T^{\bar{\alpha}-\beta} \leq 1/2$, we directly deduce the following estimate:
		\begin{equation*}
			\|X^\varepsilon,(X^\varepsilon)^\prime\|_{\eta, \bar{\alpha}, \beta,p} \leq  C_{T}(1+C_{K,\interleave\boldsymbol{\eta} \interleave_{\alpha}})(1+\|\xi \|_p+\|\gamma \|_p),
		\end{equation*}
where $C_{K,\interleave\boldsymbol{\eta}\interleave_{\alpha}}:=K(1+K)\interleave\boldsymbol{\eta} \interleave_{\alpha} (1+\interleave\boldsymbol{\eta} \interleave_{\alpha})$.

		For any $T>0$, we divide the time interval $[0,T]$ into $N \in \mathbf N$ identical subintervals such that $   1/4 < 7 C_T (1+ K(1+K)\interleave \boldsymbol{\eta} \interleave_{\alpha} (1+\interleave \boldsymbol{\eta} \interleave_{\alpha})) {(\frac T N)}^{\bar{\alpha}-\beta}  \leq 1/2$,
		then on each subinterval $\left[t_k,t_{k+1} \right]$ with $t_k= \frac kN T, k=0, \cdots , N-1$, we have
		\begin{equation}\label{normk}
			\|X^\varepsilon,(X^\varepsilon)^\prime\|_{\eta, \bar{\alpha}, \beta,p, [t_k,t_{k+1}]}
			\leq  C_T(1+C_{K, \interleave\boldsymbol{\eta} \interleave_{\alpha}}) (1+\|X^\varepsilon_{t_k}\|_p+\|Y^\varepsilon_{t_k}\|_p).
		\end{equation}
		Therefore, for $k=0$, according to (\ref{normk}) we obtain
		\begin{equation*}
			\|X^\varepsilon,(X^\varepsilon)^\prime\|_{\eta, \bar{\alpha}, \beta,p, [0,t_1]}
			\leq C_T(1+C_{K, \interleave\boldsymbol{\eta} \interleave_{\alpha}}) (1+\|\xi \|_p+\|\gamma \|_p).
		\end{equation*}
		For $k=1$, by (\ref{Yest}) we have
		\begin{align*}
			\|X^\varepsilon,(X^\varepsilon)^\prime\|_{\eta, \bar{\alpha}, \beta,p, [t_1,t_2 ] }
			\leq & C_T(1+C_{K, \interleave\boldsymbol{\eta} \interleave_{\alpha}}) (1+\|X^\varepsilon_{t_1}\|_p+\|Y^\varepsilon_{t_1 }\|_p) \nonumber\\
			\leq & C_T(1+C_{K, \interleave\boldsymbol{\eta} \interleave_{\alpha}}) \left(1+\|X^\varepsilon_{t_1}\|_p+\|\gamma \|_p+ \sup_{s \in [0, t_1]} \|X_s^\varepsilon\|_p \right) \\
			\leq & C_T(1+C_{K, \interleave\boldsymbol{\eta} \interleave_{\alpha}}) (1+\|\xi \|_p+\|\gamma \|_p+ \|X^\varepsilon\|_{\bar{\alpha}, p, [0,t_1]}) \\
\leq & C_T(1+C_{K, \interleave\boldsymbol{\eta} \interleave_{\alpha}}) (1+ \|\xi \|_p+\|\gamma \|_p+\|X^\varepsilon,(X^\varepsilon)^\prime\|_{\eta, \bar{\alpha}, \beta,p, [0,t_1]} ) \\
\leq & 2 C_T^2(1+C_{K, \interleave\boldsymbol{\eta} \interleave_{\alpha}})^2 (1+\|\xi \|_p+\|\gamma \|_p),
		\end{align*}
where the second inequality follows from (\ref{Yest}), and the third from the estimate $\sup_{s\in [0,t_1]}\|X_s^\varepsilon\|_p \leq \|X^\varepsilon\|_{\bar{\alpha}, p, [0,t_1]} \left(\frac TN \right)^{\bar{\alpha}} +\|\xi \|_p $.
Similarly, for $k = 2$, we have
		\begin{align*}
			\|X^\varepsilon,(X^\varepsilon)^\prime\|_{\eta, \bar{\alpha}, \beta,p, [t_2,t_3 ] }
			\leq & C_T(1+C_{K, \interleave\boldsymbol{\eta} \interleave_{\alpha}}) (1+\|X^\varepsilon_{t_2 }\|_p+\|Y^\varepsilon_{t_2 }\|_p) \nonumber\\
			\leq & C_T(1+C_{K, \interleave\boldsymbol{\eta} \interleave_{\alpha}}) \left(1+\|X^\varepsilon_{t_2 }\|_p+\|\gamma \|_p+ \sup_{s \in [0, t_2]} \|X_s^\varepsilon\|_p \right) \\
			\leq & C_T(1+C_{K, \interleave\boldsymbol{\eta} \interleave_{\alpha}}) (1+ \|\xi \|_p+\|\gamma \|_p+ \|X^\varepsilon\|_{\bar{\alpha}, p, [0,t_1]}+\|X^\varepsilon\|_{\bar{\alpha}, p, [t_1,t_2]}) \\
\leq & 2^2 C_T^3 (1+C_{K, \interleave\boldsymbol{\eta} \interleave_{\alpha}})^3 (1+\|\xi \|_p+\|\gamma \|_p).
		\end{align*}
		Using (\ref{normk}) recursively, we can conclude that
		\begin{equation}\label{xk}
			\|X^\varepsilon,(X^\varepsilon)^\prime\|_{\eta, \bar{\alpha}, \beta,p,[t_k,t_{k+1}]}
			\leq 2^k C_T^{k+1} (1+C_{K, \interleave\boldsymbol{\eta} \interleave_{\alpha}})^{k+1} (1+\|\xi \|_p+\|\gamma \|_p), ~~~~\text{for any}~ k=0,\cdots, N-1.
		\end{equation}
		Therefore, it is easy to obtain that
		\begin{equation*}
			\|X^\varepsilon,(X^\varepsilon)^\prime\|_{\eta, \bar{\alpha}, \beta,p,[0,T]}
			\leq  \sum_{k=0}^{N-1} \|X^\varepsilon,(X^\varepsilon)^\prime\|_{\eta, \bar{\alpha}, \beta,p,[t_k,t_{k+1}]}
			\leq 2^{N} C_T^{N} (1+C_{K, \interleave\boldsymbol{\eta} \interleave_{\alpha}})^{N} (1+\|\xi \|_p+\|\gamma \|_p).
		\end{equation*}
		Finally, using $  7 C_T (1+ K(1+K)\interleave \boldsymbol{\eta} \interleave_{\alpha} (1+\interleave \boldsymbol{\eta} \interleave_{\alpha})) {(\frac T N)}^{\bar{\alpha}-\beta}>1/4 $ we can bound
		$N < T (4 \cdot 7 C_T (1+ K(1+K)\interleave \boldsymbol{\eta} \interleave_{\alpha} (1+\interleave \boldsymbol{\eta} \interleave_{\alpha})) )^{ \frac 1{\bar{\alpha}-\beta}}$.
		Therefore, combining the above calculations, we obtain that, for any $T>0$,
			\begin{equation}\label{Xres}
			\|X^\varepsilon,(X^\varepsilon)^\prime\|_{\eta, \bar{\alpha}, \beta,p,[0,T]} \leq C_{T, K, \interleave\boldsymbol{\eta} \interleave_{\alpha}} (1+\|\xi \|_p+\|\gamma \|_p) ,
		\end{equation}
where $C_{T, K, \interleave\boldsymbol{\eta} \interleave_{\alpha}} $ is a constant depending only on the parameters $T$, $K$, and
$\interleave\boldsymbol{\eta}\interleave_\alpha$.
Finally, inserting estimate (\ref{Xres}) into (\ref{Yest}), we get
\begin{align*}
\|Y_t\|_p \leq& \|\gamma \|_p+C\left(1+ \sup_{s\in [0,t] }\|X_s^\varepsilon\|_p \right) \leq \|\gamma \|_p+ C_T (1+\|\xi \|_p+ \|X^\varepsilon\|_{\bar{\alpha}, p})\\
\leq & C_T (1+\|\gamma \|_p+\|\xi \|_p+\|X^\varepsilon,(X^\varepsilon)^\prime\|_{\eta, \bar{\alpha}, \beta,p})
\leq C_{T, K, \interleave\boldsymbol{\eta} \interleave_{\alpha}} (1+\|\xi \|_p+\|\gamma \|_p).
\end{align*}
	The proof is completed.
	\end{proof}

\subsection{A time increment estimate and frozen equation}\label{fro}

In order to employ the time discretization method,
we provide an estimate of time increments of the slow component to Eq. (\ref{eq1}).

\begin{lemma}\label{Xdifflem}
	Let $\bar{\alpha}:=\alpha \wedge \left(\frac 12-\frac 1{n^\sigma} \right)$. Then for every $\xi \in L^2(\Omega, \mathcal F_0; \mathbb{R}^n), \gamma \in L^2 (\Omega, \mathcal F_0; \mathbb{R}^m)$ and any $0 \leq s <t \leq T$ with $|t-s|<1$, we have
	$$\sup_{\varepsilon \in (0,1)} \|X_t^\varepsilon-X_s^\varepsilon \|_2
	\leq   C_{T, K, \interleave\boldsymbol{\eta} \interleave_{\alpha}} (1+\|\xi \|_2+\|\gamma \|_2) |t-s|^{\bar{\alpha}}.$$
\end{lemma}
\begin{proof}
	 It is straightforward that
	\begin{align*}
		\|X_t^\varepsilon-X_s^\varepsilon\|_2 &\leq \left\|\int_s^t  b_r(X_r^\varepsilon, Y_r^\varepsilon) \mathrm{d} r \right\|_2
        +\left\| \int_s^t  \sigma_r(X_r^\varepsilon) \mathrm{d}W_r \right\|_2
		+\left\|\int_s^t f_r X_r^\varepsilon \mathrm{d}  \boldsymbol{\eta}_r \right\|_2 .
	\end{align*}
	Following an argument similar to that leading to (\ref{bst}), together with condition ($\mathbf{A1}$), we obtain that
	\begin{align*}
		\left \| \int_s^t  b_r(X_r^\varepsilon, Y_r^\varepsilon) \mathrm{d} r \right \|_2
\leq & C\left(\sup_{t \in [0,T]} \|X_t^\varepsilon\|_2+ \sup_{t\in [0,T]} \|Y_t^\varepsilon\|_2 \right) (t-s) + \left[ \mathbb E \left(\int_s^t |K_r^b|^{n^b}\mathrm{d} r \right)^{\frac 2 {n^b}} \right]^{\frac 12} (t-s)^{1-\frac 1{n^b}} \\
\leq & C \sup_{t \in [0,T]} \left(  \|X_t^\varepsilon\|_2+ \|Y_t^\varepsilon\|_2 \right) (t-s)+C (t-s)^{1-\frac 1{n^b}}.
	\end{align*}
	Similarly to (\ref{sigst}), we have
	\begin{align*}
	\left \| \int_s^t  \sigma_r(X_r^\varepsilon) \mathrm{d} W_r \right \|_2
\leq C \sup_{t \in [0,T]}  \|X_t^\varepsilon\|_2 (t-s)^{\frac 12}+ C (t-s)^{\frac 12-\frac 1{n^\sigma}}.
	\end{align*}
It is clear that
	\begin{align*}
		  \left \|\int_s^t f_r X_r^\varepsilon \mathrm{d}  \boldsymbol{\eta}_r  \right\|_2
		\leq & \left\|\int_s^t f_r X_r^\varepsilon \mathrm{d}  \boldsymbol{\eta}_r -f_s X_s^\varepsilon \eta_{s,t}-(f X^\varepsilon)^{\prime}_s \eta^{(2)}_{s,t}  \right\|_2 \nonumber\\
&+\|f_s X_s^\varepsilon \eta_{s,t}\|_2+\|(f X^\varepsilon)^{\prime}_s \eta^{(2)}_{s,t}\|_2.
	\end{align*}
	For $\|f_s X_s^\varepsilon \eta_{s,t}\|_2$, we have
	\begin{align}\label{B1}
		\|f_s X_s^\varepsilon \eta_{s,t}\|_2 \leq & |\eta|_{\alpha} |t-s|^\alpha \|f_s X_s^\varepsilon\|_2
\leq  \interleave \boldsymbol{\eta} \interleave_{\alpha} |t-s|^\alpha \|f_s\|_\infty \|X_s^\varepsilon\|_2 \nonumber\\
\leq & K \interleave \boldsymbol{\eta} \interleave_{\alpha} \sup_{t \in [0,T]}\|X_t^\varepsilon\|_2 |t-s|^\alpha.
	\end{align}
For $\|(f X^\varepsilon)^{\prime}_s \eta^{(2)}_{s,t}\|_2$ we have
\begin{align}\label{B2}
\|(f X^\varepsilon)^{\prime}_s \eta^{(2)}_{s,t}\|_2 \leq & |\eta^{(2)}|_{2\alpha} |t-s|^{2\alpha} \|(f X^\varepsilon)^{\prime}_s\|_2
\leq \interleave \boldsymbol{\eta} \interleave_{\alpha}^2 |t-s|^{2\alpha} \left(\|f_s^{\prime} X_s^\varepsilon\|_2+ \|f_s f_s X_s^\varepsilon\|_2 \right)\nonumber\\
\leq & \interleave \boldsymbol{\eta} \interleave_{\alpha}^2 |t-s|^{2\alpha} \left(\|f_s^{\prime}\|_\infty \| X_s^\varepsilon\|_2+ \|f_s\|_\infty^2 \|X_s^\varepsilon\|_2 \right)\nonumber\\
\leq & K(1+K)\interleave \boldsymbol{\eta} \interleave_{\alpha}^2 |t-s|^{2\alpha} \sup_{t \in [0,T]}\|X_t^\varepsilon\|_2,
\end{align}
For $\|\int_s^t f_r X_r^\varepsilon \mathrm{d}  \boldsymbol{\eta}_r -f_s X_s^\varepsilon \eta_{s,t}-(f X^\varepsilon)^{\prime}_s \eta^{(2)}_{s,t}\|_2$, according to (\ref{int}) and Lemma \ref{funCRP}, we have
\begin{align}\label{f1}
& \left\|\int_s^t f_r X_r^\varepsilon \mathrm{d}  \boldsymbol{\eta}_r -f_s X_s^\varepsilon \eta_{s,t}-(f X^\varepsilon)^{\prime}_s \eta^{(2)}_{s,t}  \right\|_2 \nonumber\\
\lesssim & \left(\interleave \boldsymbol{\eta} \interleave_{\alpha} \|fX^\varepsilon\|_{\beta,2}+  \interleave \boldsymbol{\eta} \interleave_{\alpha}^2 \sup_{r \in [s,t]} \|(fX^\varepsilon)_r^{\prime}\|_2 \right) |t-s|^{\alpha+\beta} \nonumber\\
&+ \left(\interleave \boldsymbol{\eta} \interleave_{\alpha} \| \mathbb E_\bullet R^{fX^\varepsilon} \|_{\beta + \beta',2} + \interleave \boldsymbol{\eta} \interleave_{\alpha}^2 \| \mathbb E_\bullet (fX^\varepsilon)^{\prime} \|_{\beta',2} \right) |t-s|^{\alpha + \beta + \beta'} \nonumber\\
\lesssim & \left(\interleave \boldsymbol{\eta} \interleave_{\alpha} \|fX^\varepsilon\|_{\beta,2}+  \interleave \boldsymbol{\eta} \interleave_{\alpha}^2 K(1+K)\sup_{t \in [0,T]} \|X^\varepsilon_t\|_2 \right) |t-s|^{\alpha+\beta} \nonumber\\
&+ \left(\interleave \boldsymbol{\eta} \interleave_{\alpha} \| \mathbb E_\bullet R^{fX^\varepsilon} \|_{\beta + \beta',2} + \interleave \boldsymbol{\eta} \interleave_{\alpha}^2 \| (fX^\varepsilon)^{\prime} \|_{\beta',2} \right) |t-s|^{\alpha + \beta + \beta'} \nonumber\\
\lesssim & \interleave \boldsymbol{\eta} \interleave_{\alpha} (1+\interleave \boldsymbol{\eta} \interleave_{\alpha}) \|f X^\varepsilon, (f X^\varepsilon)^\prime\|_{\eta, \beta, \beta',2} |t-s|^{\alpha +\beta}+\interleave \boldsymbol{\eta} \interleave_{\alpha}^2 K(1+K)\sup_{t \in [0,T]} \|X^\varepsilon_t\|_2  |t-s|^{\alpha +\beta} \nonumber\\
\leq & C_T \interleave \boldsymbol{\eta} \interleave_{\alpha} (1+\interleave \boldsymbol{\eta} \interleave_{\alpha}) K(1+K) \left( \sup_{t \in [0,T]} \|X^\varepsilon_t\|_2 +\|X^\varepsilon, (X^\varepsilon)^\prime\|_{\eta, \bar{\alpha}, \beta, 2}\right) |t-s|^{\alpha+\beta},
\end{align}		
where the second inequality follows from the properties of conditional expectation, which yield $\| \mathbb E_\bullet (fX^\varepsilon)^{\prime} \|_{\beta',2} \leq \| (fX^\varepsilon)^{\prime} \|_{\beta',2}$, together with the estimate
\begin{align}\label{f12}
\sup_{r \in [s,t]} \|(fX^\varepsilon)_r^{\prime}\|_2 =&\sup_{r \in [s,t]} \|f_r^{\prime} X_r^\varepsilon+f_r f_r X_r^\varepsilon\|_2
\leq \sup_{r \in [s,t]} \left(\|f_r^{\prime}\|_\infty \|X_r^\varepsilon\|_2+\|f_r\|_\infty^2 \|X_r^\varepsilon\|_2 \right) \nonumber\\
\leq & K(1+K) \sup_{t \in [0,T]}\|X_t^\varepsilon\|_2.
\end{align}
Putting together the estimates in (\ref{B1}), (\ref{B2}) and (\ref{f1}), we obtain
\begin{align}\label{Xdif3}
\left \|\int_s^t f_r X_r^\varepsilon \mathrm{d}  \boldsymbol{\eta}_r  \right\|_2
\leq  C_T K(1+K) \interleave \boldsymbol{\eta} \interleave_{\alpha} (1+\interleave \boldsymbol{\eta} \interleave_{\alpha}) \left(\|X^\varepsilon, (X^\varepsilon)^\prime\|_{\eta, \bar{\alpha}, \beta,2}+ \sup_{t\in [0,T]}\|X_t^\varepsilon\|_2 \right) |t-s|^{\alpha}.
\end{align}	
Combining the above calculations and Lemma \ref{slowest}, we obtain that
\begin{align*}
\|X_t^\varepsilon-X_s^\varepsilon\|_2 \leq & C \left(1+ \sup_{t \in [0,T]} \|X_t^\varepsilon\|_2+ \sup_{t\in [0,T]} \|Y_t^\varepsilon\|_2 \right) |t-s|^{\frac 12-\frac 1{n^\sigma} }\\
&+C_T K(1+K) \interleave \boldsymbol{\eta} \interleave_{\alpha} (1+\interleave \boldsymbol{\eta} \interleave_{\alpha}) \left(\|X^\varepsilon, (X^\varepsilon)^\prime\|_{\eta, \bar{\alpha}, \beta,2}+ \sup_{t\in [0,T]}\|X_t^\varepsilon\|_2 \right) |t-s|^{\alpha } \\
\leq & C_T(1+K(1+K) \interleave \boldsymbol{\eta} \interleave_{\alpha} (1+\interleave \boldsymbol{\eta} \interleave_{\alpha})) \left(1+\|\xi \|_2+\|X^\varepsilon, (X^\varepsilon)^\prime\|_{\eta, \bar{\alpha}, \beta,2}+\sup_{t\in [0,T]} \|Y_t^\varepsilon\|_2 \right) |t-s|^{\bar{\alpha}} \\
\leq & C_{T, K, \interleave\boldsymbol{\eta} \interleave_{\alpha}} (1+\|\xi \|_2+\|\gamma \|_2) |t-s|^{\bar{\alpha} },
\end{align*}
where the second inequality follows from
$$\sup_{t \in [0,T]} \|X_t^\varepsilon\|_2 \leq \sup_{t \in [0,T]} \|X_t^\varepsilon-X_0^\varepsilon\|_2 +\|X_0^\varepsilon\|_2
 \leq C_T \|X^\varepsilon\|_{\bar{\alpha}, 2}+\|\xi \|_2 \leq C_T \|X^\varepsilon, (X^\varepsilon)^\prime\|_{\eta, \bar{\alpha}, \beta,2}+\|\xi \|_2.$$
The proof is completed.
\end{proof}

Next, we consider the frozen equation associated with the fast component of system (\ref{eq1}).
For fixed $ t>0$ and fixed slow component $x \in \mathbb{R}^n$, the frozen equation corresponding to the fast component is given by
\begin{equation*}
	\left\{ \begin{aligned}
		\mathrm{d} Y_s&=h_t(x,Y_s) \mathrm{d} s+g_t(x,Y_s) \mathrm{d} \widetilde{W}_s,\\
		Y_0&= y \in \mathbb{R}^m ,
	\end{aligned} \right.
\end{equation*}
where $\{\widetilde{W}_s\}_{s\geq0}$ is a $d_1$-dimensional Brownian motion defined on another probability space $(\widetilde{\Omega} ,\widetilde{\mathcal F},\{\widetilde{\mathcal F}_s\}_{s\geq0},\widetilde{\mathbb P})$.

Under assumptions $(\mathbf{A2})$ and $(\mathbf{A3})$, the frozen equation admits a unique strong solution, denoted by $\{Y_s^{t,x,y}\}_{s\geq 0}$, which is a time homogeneous Markov process.
Let $\{P^{t,x}_s\}_{s\geq0}$ be the Markov transition semigroup of process $\{Y_s^{t,x,y}\}_{s\geq 0}$, namely, for any bounded measurable function $f:\mathbb{R}^m \rightarrow \mathbb{R}^n$ we have
$$P^{t,x}_s f(y):=\widetilde{\mathbb E} [f(Y^{t,x,y}_s)],~~~~ y \in \mathbb{R}^m,~s>0,$$
where $\widetilde{\mathbb E}$ denotes the expectation with respect to $\widetilde{\mathbb P}$.
According to \cite[Theorem 4.3.9]{LR15}, for each fixed $x \in \mathbb{R}^n$ and $t>0$, the transition semigroup $\{P^{t,x}_s\}_{s\geq0}$ admits a unique invariant probability measure, denoted by $\mu^{t,x}$.

The following lemma establishes the exponential ergodicity of the frozen equation.
Its proof follows from an argument similar to that of \cite[Proposition 3.9]{LRSX20}.

\begin{lemma}\label{ergo}
For fixed $ t>0$ and fixed slow component $x \in \mathbb{R}^n$, there exists a constant $C_T> 0$ such that for any $y \in \mathbb{R}^m$ and any $s \geq 0$, we have
$$\left|\widetilde{\mathbb E}b_t(x, Y_s^{t,x,y})-\displaystyle\int_{\mathbb{R}^m} b_t (x,z) \mu^{t,x} (\mathrm{d}z) \right| \leq C_T e^{ -\frac \lambda 2 s} (1+| x |+| y |).$$
\end{lemma}

Furthermore, by adapting the argument used in the proof of \cite[Lemma 3.6]{RSX21}, we obtain the following estimates for the frozen equation.

\begin{lemma}\label{lem3.4}
	For any given $x,x_1,x_2 \in \mathbb{R}^n,y\in \mathbb{R}^m$, there exists a constant $C>0$ such that
	\begin{align}
		&\sup_{s\geq0}\widetilde{\mathbb E}|Y_s^{t,x_1,y}-Y_s^{t,x_2,y}|^2\leq C|x_1-x_2|^2, \label{frozendifference}\\
		&\sup_{s\geq0}\widetilde{\mathbb E}|Y^{t,x,y}_s|^2\leq C(1+|x|^2+|y|^2).\label{frozenest}
	\end{align}
\end{lemma}

By adapting the arguments in the proofs of Lemmas \ref{slowest} and \ref{Xdifflem}, we obtain the following estimates for the solution to the averaged equation (\ref{aveq}).
The proof is omitted for brevity.

\begin{lemma}\label{barXest}
	Let $p \in [2, \infty)$ and $ \xi \in L^p (\Omega, \mathcal F_0; \mathbb{R}^n)$. Then for any $0\leq s < t \leq T$ with $|t-s|<1$, there exists a constant $ C_{T, K, \interleave\boldsymbol{\eta} \interleave_{\alpha}} > 0 $ such that
	\begin{equation*}
		\|\bar{X},(\bar{X})^\prime\|_{\eta, \bar{\alpha}, \beta,p} \leq  C_{T, K, \interleave\boldsymbol{\eta} \interleave_{\alpha}} (1+\|\xi \|_p),
	\end{equation*}
and
\begin{equation*}
\|\bar{X}_t-\bar{X}_s\|_2
	\leq   C_{T, K, \interleave\boldsymbol{\eta} \interleave_{\alpha}} (1+\|\xi \|_2) |t-s|^{\bar{\alpha}}.
\end{equation*}
\end{lemma}

\subsection{Proof of Theorem \ref{MainRes}}\label{proof}

The time discretization technique introduced by Khasminskii \cite{K68} is adopted to establish the averaging principle. More precisely, we divide the time interval $[0,T]$ into subintervals of length $\delta>0$, where $\delta>0$ depends on
$\varepsilon$ and will be specified later. For each $k\in\mathbf{N}_0$, we construct an auxiliary process $\hat{Y}^{\varepsilon}$ on the subinterval $[k\delta,(k+1)\delta)$ by freezing the slow component at the left endpoint of the interval.
We then derive a suitable estimate for the difference between the fast component $Y^{\varepsilon}$ and the auxiliary process $\hat{Y}^{\varepsilon}$.
Combining this estimates with the exponential ergodicity of the corresponding frozen equation, we further establish the convergence estimate between the slow component $X^{\varepsilon}$ and the averaged process $\bar{X}$.

Now, we introduce an auxiliary process by freezing the slow component on
each small time interval:
\begin{equation}\label{Auxeq}
	\left\{ \begin{aligned}
		\mathrm{d} \hat{Y}_t^\varepsilon&=\frac 1\varepsilon h_{t(\delta)} (X_{t(\delta)}^\varepsilon,\hat{Y}_t^\varepsilon) \mathrm{d} t+\frac 1{\sqrt{\varepsilon}} g_{t(\delta)} (X_{t(\delta)}^\varepsilon,\hat{Y}_t^\varepsilon)\mathrm{d} W_t,\\
		\hat{Y}_0^\varepsilon&=\gamma,
	\end{aligned} \right.
\end{equation}
where $t(\delta):=[\frac{t}{\delta}]\delta$ with $[x]$ being the floor function, i.e. $[x]$ is the largest integer not exceeding $x$.
It follows that, on each subinterval $[k\delta,(k+1)\delta \wedge T]$, $k\in\mathbf{N}_0$, the above equation can be rewritten as
\begin{equation*}
	\hat{Y}_t^\varepsilon=\hat{Y}_{k\delta}^\varepsilon+\frac 1\varepsilon\int_{k\delta}^t h_{k\delta}(X_{k\delta}^\varepsilon,\hat{Y}_s^\varepsilon) \mathrm{d} s+\frac 1{\sqrt{\varepsilon}}\int_{k\delta}^t g_{k\delta} (X_{k\delta}^\varepsilon,\hat{Y}_s^\varepsilon)\mathrm{d} W_s.
\end{equation*}

We next establish an estimate for the difference between the fast component $Y^\varepsilon$ and the auxiliary process $\hat{Y}^\varepsilon$.
Since the proof relies on standard arguments widely used in the literature, we defer it to the appendix for completeness and the reader's convenience.

\begin{lemma}\label{AuxiliaryEstimate}
For sufficiently small $\varepsilon,\delta>0$, there exists a constant $C_{T,K,\interleave\boldsymbol{\eta}\interleave_{\alpha}}>0$, independent of $\varepsilon$ and $\delta$, such that, for every $\xi \in L^2(\Omega, \mathcal F_0; \mathbb{R}^n)$ and $\gamma \in L^2(\Omega, \mathcal F_0; \mathbb{R}^m)$, we have
	\begin{equation}\label{AimAuxdifference}
		\|  Y_t^\varepsilon-\hat{Y}_t^\varepsilon\|_2 \leq C_{T, K, \interleave\boldsymbol{\eta} \interleave_{\alpha}} (1+\|\xi\|_2+\|\gamma\|_2) \delta^{\bar{\alpha}},
	\end{equation}
	and
	\begin{equation}\label{Auxest}
		\sup_{t\in[0,T]}\|\hat{Y}_t^\varepsilon\|_2 \leq C_{T, K, \interleave\boldsymbol{\eta} \interleave_{\alpha}} (1+\|\xi \|_2+\|\gamma \|_2).
	\end{equation}
\end{lemma}

We establish the following estimate for the controlled rough path $\big\|f(X^\varepsilon-\bar X),\big(f(X^\varepsilon-\bar X)\big)'\big\|_{\eta,\beta,\beta',p}$, which will be used in the proof of Theorem $\ref{MainRes}$.

\begin{lemma}\label{Glem2}
Let $(f, f^{\prime}) \in \mathbf{D}_{\eta}^{\beta, \beta'} L^\infty([0,T], \Omega; \mathcal L(\mathbb R^{d}; \mathbb{R}^{n}))$ be a stochastic controlled rough path satisfying condition $(\mathbf{A4})$.
Let $(X^\varepsilon, (X^\varepsilon)^\prime)$ and $(\bar{X}, \bar{X}^\prime)$  denote the solutions to system \eqref{eq1} and Eq. \eqref{aveq}, respectively. Then the following estimate holds:
\begin{align*}
	& \|f (X^\varepsilon-\bar{X}),(f(X^\varepsilon-\bar{X}))^\prime\|_{\eta, \beta, \beta',p} \nonumber\\
	\leq & C_T K (1+K) \|X^\varepsilon-\bar{X},f (X^\varepsilon-\bar{X}) \|_{\eta, \bar{\alpha}, \beta,p}.
\end{align*}
\end{lemma}
\begin{proof}
By (\ref{norm}), we have
	\begin{align*}
		\|f (X^\varepsilon-\bar{X}),(f(X^\varepsilon-\bar{X}))^\prime\|_{\eta, \beta, \beta',p}
		=\|f (X^\varepsilon-\bar{X})\|_{\beta,p}	
		+\|(f(X^\varepsilon-\bar{X}))^\prime\|_{\beta',p}
		+\|\mathbb E_{\bullet} R^{f (X^\varepsilon-\bar{X})}\|_{\beta+\beta',p}.
	\end{align*}	
Notice that
\begin{align*}
&\|f_t(X_t^\varepsilon-\bar{X}_t)-f_s(X_s^\varepsilon-\bar{X}_s)\|_p \\
\leq & \|(f_t-f_s) (X_t^\varepsilon-\bar{X}_t)\|_p+\|f_s (X_t^\varepsilon-\bar{X}_t-(X_s^\varepsilon-\bar{X}_s))\|_p \\
\leq & \|f_t-f_s\|_\infty \|X_t^\varepsilon-\bar{X}_t\|_p +\|f_s\|_\infty \|X_t^\varepsilon-\bar{X}_t-(X_s^\varepsilon-\bar{X}_s)\|_p \\
\leq & \|f\|_{\beta,\infty} |t-s|^\beta \|X^\varepsilon-\bar{X}\|_{\bar{\alpha}, p} t^{\bar{\alpha}}+K \|X^\varepsilon-\bar{X}\|_{\bar{\alpha}, p} |t-s|^{\bar{\alpha}}.
\end{align*}
Therefore, we have
	\begin{align}\label{Gdif1}
		\|f (X^\varepsilon-\bar{X})\|_{\beta,p}
		\leq C_T K \|X^\varepsilon-\bar{X}\|_{\bar{\alpha}, p}.
	\end{align}	
	For $\|(f(X^\varepsilon-\bar{X}))^\prime\|_{\beta',p} $, by (\ref{sup}) we have
	\begin{align*}
		\|(f(X^\varepsilon-\bar{X}))^\prime_{s,t}\|_p
		=& \|f_t^\prime (X_t^\varepsilon-\bar{X}_t)+f_t(f_t X_t^\varepsilon-f_t \bar{X}_t )-f_s^\prime (X_s^\varepsilon-\bar{X}_s)-f_s(f_s X_s^\varepsilon-f_s \bar{X}_s )\|_p \nonumber\\
		\leq & \|(f_t^\prime-f_s^\prime) (X_t^\varepsilon-\bar{X}_t)\|_p+\|f_s^\prime (X_t^\varepsilon-\bar{X}_t-(X_s^\varepsilon-\bar{X}_s))\|_p
         +\|f_t (f_t-f_s) (X_t^\varepsilon-\bar{X}_t)\|_p\nonumber\\
         & +\|f_t f_s (X_t^\varepsilon-\bar{X}_t-(X_s^\varepsilon-\bar{X}_s))\|_p
         +\|(f_t-f_s)f_s (X_s^\varepsilon-\bar{X}_s)\|_p \nonumber \\
         \leq & \|f_t^\prime-f_s^\prime\|_\infty \|X_t^\varepsilon-\bar{X}_t\|_p+\|f_s^\prime\|_\infty \|X_t^\varepsilon-\bar{X}_t-(X_s^\varepsilon-\bar{X}_s)\|_p \nonumber\\
         &+ \|f_t\|_\infty \|f_t-f_s\|_\infty \|X_t^\varepsilon-\bar{X}_t\|_p+ \|f_t-f_s\|_\infty \|f_s\|_\infty \|X_s^\varepsilon-\bar{X}_s\|_p \nonumber\\
         &+ \|f_t\|_\infty \|f_s\|_\infty \|X_t^\varepsilon-\bar{X}_t-(X_s^\varepsilon-\bar{X}_s)\|_p \nonumber\\
         \leq & \|f^\prime\|_{\beta',\infty} |t-s|^{\beta'} \|X_t^\varepsilon-\bar{X}_t\|_p+ K\|X^\varepsilon-\bar{X}\|_{\bar{\alpha}, p} |t-s|^{\bar{\alpha}} \nonumber\\
         &+K \|f\|_{\beta, \infty} |t-s|^{\beta}  \|X_t^\varepsilon-\bar{X}_t\|_p  +K \|f\|_{\beta, \infty} |t-s|^{\beta} \|X_s^\varepsilon-\bar{X}_s\|_p \nonumber\\
         &+ K^2 \|X^\varepsilon-\bar{X}\|_{\bar{\alpha}, p} |t-s|^{\bar{\alpha}} \nonumber\\
         \leq & K |t-s|^{\beta'} \|X^\varepsilon-\bar{X}\|_{\bar{\alpha}, p} t^{\bar{\alpha}}+K\|X^\varepsilon-\bar{X}\|_{\bar{\alpha}, p} |t-s|^{\bar{\alpha}} \nonumber\\
         &+2 K^2 |t-s|^{\beta} \|X^\varepsilon-\bar{X}\|_{\bar{\alpha}, p} t^{\bar{\alpha}} + K^2 \|X^\varepsilon-\bar{X}\|_{\bar{\alpha}, p} |t-s|^{\bar{\alpha}}.
	\end{align*}
	It is clear that
	\begin{align}\label{fXpri}
		\|(f(X^\varepsilon-\bar{X}))^\prime\|_{\beta',p} \leq C_T K (1+K) \|X^\varepsilon-\bar{X}\|_{\bar{\alpha}, p}.
	\end{align}
	Below we estimate the remainder $\|\mathbb E_{\bullet} R^{f (X^\varepsilon-\bar{X})}\|_{\beta+\beta',p}$.
	Using (\ref{remainder}) we have
	\begin{align}\label{Rf}
		R_{s,t}^{f (X^\varepsilon-\bar{X})}
		=&f_t (X_t^\varepsilon-\bar{X}_t)-f_s (X_s^\varepsilon-\bar{X}_s)-(f(X^\varepsilon-\bar{X}))^\prime_s \eta_{s,t} \nonumber\\
		=& f_t (X_t^\varepsilon-\bar{X}_t-(X_s^\varepsilon-\bar{X}_s)) +(f_t-f_s) (X_s^\varepsilon-\bar{X}_s)\nonumber\\
         &- f_s^\prime (X_s^\varepsilon-\bar{X}_s) \eta_{s,t} -f_s (f_s X_s^\varepsilon-f_s \bar{X}_s) \eta_{s,t} \nonumber\\
        =& (f_t-f_s)(X_t^\varepsilon-\bar{X}_t-(X_s^\varepsilon-\bar{X}_s)) +R_{s,t}^f  (X_s^\varepsilon-\bar{X}_s)+f_s R_{s,t}^{X^\varepsilon-\bar{X}}.
	\end{align}	
For the first term on the right-hand side of \eqref{Rf}, by H\"{o}lder's inequality and the $L^p$-contraction property of conditional expectation, we obtain
	\begin{align}\label{J1}
		&\|\mathbb E_s [(f_t-f_s)(X_t^\varepsilon-\bar{X}_t-(X_s^\varepsilon-\bar{X}_s))] \|_p \nonumber\\
		\leq & \|(f_t-f_s)(X_t^\varepsilon-\bar{X}_t-(X_s^\varepsilon-\bar{X}_s))\|_p  \nonumber\\
        \leq &  \|f_t-f_s\|_\infty \|X_t^\varepsilon-\bar{X}_t-(X_s^\varepsilon-\bar{X}_s)\|_p \nonumber\\
        \leq & \|f\|_{\beta, \infty}  \|X^\varepsilon-\bar{X}\|_{\bar{\alpha}, p} |t-s|^{\bar{\alpha}+\beta} \nonumber\\
        \leq & K \|X^\varepsilon-\bar{X}\|_{\bar{\alpha}, p} |t-s|^{\bar{\alpha}+\beta}.
	\end{align}	
	For the second term on the right-hand side of (\ref{Rf}), we have
	\begin{align}\label{J11}
		\|\mathbb E_s [R_{s,t}^f  (X_s^\varepsilon-\bar{X}_s)]\|_p \leq & \|(X_s^\varepsilon-\bar{X}_s) \mathbb E_s R_{s,t}^f\|_p
       \leq  \|\mathbb E_s R_{s,t}^f\|_\infty \|X_s^\varepsilon-\bar{X}_s\|_p  \nonumber\\
       \leq & \|\mathbb E_{\bullet} R^f\|_{\beta+\beta', \infty} |t-s|^{\beta+\beta'} \|X^\varepsilon-\bar{X}\|_{\bar{\alpha}, p} s^{\bar{\alpha}} \nonumber\\
       \leq & K \|X^\varepsilon-\bar{X}\|_{\bar{\alpha}, p}  |t-s|^{\beta+\beta'} T^{\bar{\alpha}}.
	\end{align}
	For the third term on the right-hand side of (\ref{Rf}), we have
	\begin{align}\label{J12}
	\|\mathbb E_s [f_s R_{s,t}^{X^\varepsilon-\bar{X}}]\|_p
       \leq  \|f_s\|_\infty \|\mathbb E_s R_{s,t}^{X^\varepsilon-\bar{X}}\|_p
       \leq  K \|\mathbb E_{\bullet} R^{X^\varepsilon-\bar{X}} \|_{\bar{\alpha}+\beta,p} |t-s|^{\bar{\alpha}+\beta}.
	\end{align}	
Combining the estimates obtained in (\ref{J1})--(\ref{J12}), we have
\begin{align}\label{G1rem1}
\|\mathbb E_{\bullet} R^{f (X^\varepsilon-\bar{X})}\|_{\beta+\beta',p} \leq C_T K  \left(\|X^\varepsilon-\bar{X}\|_{\bar{\alpha}, p} +\|\mathbb E_{\bullet} R^{X^\varepsilon-\bar{X}} \|_{\bar{\alpha}+\beta,p} \right).
\end{align}	
Combining (\ref{Gdif1}), (\ref{fXpri}) and (\ref{G1rem1}), we obtain the desired estimate:
\begin{align*}
& \|f (X^\varepsilon-\bar{X}),(f(X^\varepsilon-\bar{X}))^\prime\|_{\eta, \beta, \beta',p} \nonumber\\
\leq & C_T K  \left(\|X^\varepsilon-\bar{X}\|_{\bar{\alpha}, p} +\|\mathbb E_{\bullet} R^{X^\varepsilon-\bar{X}} \|_{\bar{\alpha}+\beta,p} \right) +C_T K (1+K) \|X^\varepsilon-\bar{X}\|_{\bar{\alpha}, p} \nonumber\\
\leq & C_T K (1+K) \|X^\varepsilon-\bar{X},f (X^\varepsilon-\bar{X}) \|_{\eta, \bar{\alpha}, \beta,p}.
\end{align*}
The proof is completed.
\end{proof}

The following convergence estimate plays a key role in the proof of Theorem \ref{MainRes}.

\begin{lemma}\label{bint}
Suppose that assumption $(\mathbf{A1})$ is satisfied. Then, for sufficiently small $\varepsilon,\delta>0$, there exists a constant $C_{T, K, \interleave\boldsymbol{\eta} \interleave_{\alpha}} >0$, independent of $\varepsilon$ and $\delta$, such that
\begin{align*}
& \left\|\int_0^\cdot b_s(X_s^\varepsilon,Y_s^\varepsilon)-\bar{b}_s(X_s^\varepsilon) \mathrm{d} s,0  \right\|_{\eta, \bar{\alpha}, \beta, 2}\\
\leq & C_{T, K, \interleave\boldsymbol{\eta} \interleave_{\alpha}} (1+\|\xi\|_2+\|\gamma\|_2)
 \left ( \delta^{1-\bar{\alpha}-\beta}+\frac {\varepsilon}{\delta^{2+\bar{\alpha}+\beta}} +\frac {\varepsilon^{\frac 12}}{\delta^{\frac 32+\bar{\alpha}+\beta}} \right)+C \delta^{1-\frac 1{n^b}-\bar{\alpha}-\beta}.
\end{align*}
\end{lemma}
\begin{proof}
It is easy to see that
\begin{align*}
& \left\|\int_0^\cdot b_s(X_s^\varepsilon,Y_s^\varepsilon)-\bar{b}_s(X_s^\varepsilon) \mathrm{d} s,0  \right\|_{\eta, \bar{\alpha}, \beta, 2}  \\
\leq & \left\| \displaystyle\int_0^\cdot  b_s(X_s^\varepsilon,Y_s^\varepsilon)
-b_{s(\delta)}(X_{s(\delta)}^\varepsilon,\hat{Y}_s^\varepsilon) \mathrm{d} s,0 \right\|_{\eta, \bar{\alpha}, \beta, 2} \\
&+ \left\| \displaystyle\int_0^\cdot  b_{s(\delta)}(X_{s(\delta)}^\varepsilon,\hat{Y}_s^\varepsilon)-\bar{b}_{s(\delta)}(X_{s(\delta)}^\varepsilon) \mathrm{d} s,0 \right\|_{\eta, \bar{\alpha}, \beta, 2} \\
&+ \left\| \displaystyle\int_0^\cdot  \bar{b}_{s(\delta)}(X_{s(\delta)}^\varepsilon)
-\bar{b}_s(X_s^\varepsilon) \mathrm{d} s,0 \right\|_{\eta, \bar{\alpha}, \beta, 2}\\
=: & I_1+I_2+I_3 .
\end{align*}
For the term $I_1$, it follows from \eqref{norm} that
\begin{align*}
I_1&=   \left\| \int_0^\cdot  b_s(X_s^\varepsilon,Y_s^\varepsilon)
-b_{s(\delta)}(X_{s(\delta)}^\varepsilon,\hat{Y}_s^\varepsilon) \mathrm{d} s \right\|_{\bar{\alpha},2} \nonumber\\	
&~~~+ \left\| \mathbb E_\bullet \displaystyle\int_0^\cdot  b_s(X_s^\varepsilon,Y_s^\varepsilon)
-b_{s(\delta)}(X_{s(\delta)}^\varepsilon,\hat{Y}_s^\varepsilon) \mathrm{d} s \right\|_{\bar{\alpha}+\beta,2}.	
\end{align*}
For $\left\| \int_0^\cdot  b_s(X_s^\varepsilon,Y_s^\varepsilon)
-b_{s(\delta)}(X_{s(\delta)}^\varepsilon,\hat{Y}_s^\varepsilon) \mathrm{d} s \right\|_{\bar{\alpha},2} $, using (\ref{F1Lip}) and Minkowski's inequality we have
\begin{align}\label{K_1eta}
\left\| \int_0^\cdot  b_s(X_s^\varepsilon,Y_s^\varepsilon)
-b_{s(\delta)}(X_{s(\delta)}^\varepsilon,\hat{Y}_s^\varepsilon) \mathrm{d} s \right\|_{\bar{\alpha},2}
&=  \sup_{0\leq s<t \leq T}
	\frac{\left\| \int_s^t  b_r(X_r^\varepsilon,Y_r^\varepsilon)-b_{r(\delta)}(X_{r(\delta)}^\varepsilon,\hat{Y}_r^\varepsilon) \mathrm{d} r \right\|_2}{|t-s|^{\bar{\alpha}}} \nonumber\\
	& \leq \sup_{0\leq s<t \leq T}
	\frac{\int_s^t \|   b_r(X_r^\varepsilon,Y_r^\varepsilon)-b_{r(\delta)}(X_{r(\delta)}^\varepsilon,\hat{Y}_r^\varepsilon)  \|_2 \mathrm{d} r}{|t-s|^{\bar{\alpha}}} \nonumber\\
	&\leq C  \sup_{r\in [0,T]}   \left(\delta+ \| X_r^\varepsilon
	-X_{r(\delta)}^\varepsilon \|_2+\|Y_r^\varepsilon-\hat{Y}_r^\varepsilon\|_2  \right)  T^{1-\bar{\alpha}}  \nonumber\\
	&\leq  C_{T, K, \interleave\boldsymbol{\eta} \interleave_{\alpha}} (1+\|\xi\|_2+\|\gamma\|_2) \delta^{\bar{\alpha}},
\end{align}
where we used (\ref{AimAuxdifference}) and Lemma \ref{Xdifflem} in the last step.
For $\left\| \mathbb E_\bullet \int_0^\cdot  b_s(X_s^\varepsilon,Y_s^\varepsilon)
-b_{s(\delta)}(X_{s(\delta)}^\varepsilon,\hat{Y}_s^\varepsilon) \mathrm{d} s \right\|_{\bar{\alpha}+\beta,2}$, by the properties of conditional expectation and estimates analogous to those in (\ref{K_1eta}), we obtain
\begin{align}\label{K2}
& \left\| \mathbb E_\bullet \displaystyle\int_0^\cdot  b_s(X_s^\varepsilon,Y_s^\varepsilon)
-b_{s(\delta)}(X_{s(\delta)}^\varepsilon,\hat{Y}_s^\varepsilon) \mathrm{d} s \right\|_{\bar{\alpha}+\beta,2} \nonumber\\
&\leq \sup_{0\leq s<t \leq T}
	\frac{\left\|\mathbb E_s \left( \int_s^t  b_r(X_r^\varepsilon,Y_r^\varepsilon)-b_{r(\delta)}(X_{r(\delta)}^\varepsilon,\hat{Y}_r^\varepsilon) \mathrm{d} r \right) \right\|_2}{|t-s|^{\bar{\alpha}+\beta}} \nonumber\\
& \leq \sup_{0\leq s<t \leq T}
	\frac{\left\| \int_s^t  b_r(X_r^\varepsilon,Y_r^\varepsilon)-b_{r(\delta)}(X_{r(\delta)}^\varepsilon,\hat{Y}_r^\varepsilon) \mathrm{d} r  \right\|_2}{|t-s|^{\bar{\alpha}+\beta}} \nonumber\\
& \leq C \sup_{r\in [0,T]}   \left( \delta+\| X_r^\varepsilon
	-X_{r(\delta)}^\varepsilon \|_2+\|Y_r^\varepsilon-\hat{Y}_r^\varepsilon\|_2  \right)  T^{1-\bar{\alpha}-\beta}  \nonumber\\
	&\leq  C_{T, K, \interleave\boldsymbol{\eta} \interleave_{\alpha}} (1+\|\xi\|_2+\|\gamma\|_2) \delta^{\bar{\alpha}}.	
\end{align}
By (\ref{K_1eta}) and (\ref{K2}) we have
\begin{align}\label{best}
I_1 \leq C_{T, K, \interleave\boldsymbol{\eta} \interleave_{\alpha}} (1+\|\xi\|_2+\|\gamma\|_2) \delta^{\bar{\alpha}}.
\end{align}
For the term $I_3$, following similar arguments as in the proof of (\ref{best}), we obtain
\begin{align}\label{dif2}
I_3 \leq  C_{T, K, \interleave\boldsymbol{\eta} \interleave_{\alpha}} (1+\|\xi\|_2+\|\gamma\|_2) \delta^{\bar{\alpha}}.
\end{align}

We next estimate $I_2$. By (\ref{norm}), we have
\begin{align*}
I_2	&=   \left\| \displaystyle\int_0^\cdot  b_{s(\delta)}(X_{s(\delta)}^\varepsilon,\hat{Y}_s^\varepsilon)-\bar{b}_{s(\delta)}(X_{s(\delta)}^\varepsilon) \mathrm{d} s\right\|_{\bar{\alpha},2} \nonumber\\	
&~~~+ \left\| \mathbb E_\bullet \displaystyle \int_0^\cdot  b_{s(\delta)}(X_{s(\delta)}^\varepsilon,\hat{Y}_s^\varepsilon)-\bar{b}_{s(\delta)}(X_{s(\delta)}^\varepsilon) \mathrm{d} s \right\|_{\bar{\alpha}+\beta,2}  \nonumber\\
& =:J_1+J_2.	
\end{align*}
For $J_1$, we note that
\begin{align*}
J_1 &\leq  \left [ \sup_{0\leq s<t \leq T} |t-s|^{-\bar{\alpha}}
	\left\| \int_s^t    b_{r(\delta)}(X_{r(\delta)}^\varepsilon,\hat{Y}_r^\varepsilon)-\bar{b}_{r(\delta)}(X_{r(\delta)}^\varepsilon) \mathrm{d} r \right\|_2 1_{\{|t-s|\leq \delta \}}\right ] \nonumber\\
	&~~~+  \left [ \sup_{0\leq s<t \leq T} |t-s|^{-\bar{\alpha}}
	\left\| \int_s^t    b_{r(\delta)}(X_{r(\delta)}^\varepsilon,\hat{Y}_r^\varepsilon)-\bar{b}_{r(\delta)}(X_{r(\delta)}^\varepsilon) \mathrm{d} r \right\|_2 1_{ \{|t-s|>\delta \}} \right ] \nonumber\\
	&\leq   \left [ \sup_{0\leq s<t \leq T} |t-s|^{-\bar{\alpha}}
	\left\| \int_s^t    b_{r(\delta)}(X_{r(\delta)}^\varepsilon,\hat{Y}_r^\varepsilon)-\bar{b}_{r(\delta)}(X_{r(\delta)}^\varepsilon) \mathrm{d} r \right\|_2 1_{\{|t-s|\leq \delta \}}\right ] \nonumber\\
	&~~~+   \left [ \sup_{0\leq s<t \leq T} |t-s|^{-\bar{\alpha}}
	\left\| \int_s^{([s/\delta]+1)\delta}    b_{r(\delta)}(X_{r(\delta)}^\varepsilon,\hat{Y}_r^\varepsilon)-\bar{b}_{r(\delta)}(X_{r(\delta)}^\varepsilon) \mathrm{d} r \right\|_2 1_{ \{|t-s|>\delta \}} \right ] \nonumber\\
	&~~~+  \left [ \sup_{0\leq s<t \leq T} |t-s|^{-\bar{\alpha}}
	\left\| \int_{t(\delta)}^t    b_{r(\delta)}(X_{r(\delta)}^\varepsilon,\hat{Y}_r^\varepsilon)-\bar{b}_{r(\delta)}(X_{r(\delta)}^\varepsilon) \mathrm{d} r \right\|_2 1_{ \{|t-s|>\delta \}} \right ] \nonumber\\
	&~~~+   \left[ \sup_{0\leq s<t \leq T} |t-s|^{-\bar{\alpha}}
	\left\| \sum_{k=[s/\delta]+1}^{[t/\delta]-1} \int_{k\delta}^{(k+1)\delta}  b_{k\delta}(X_{k\delta}^\varepsilon,\hat{Y}_r^\varepsilon)-\bar{b}_{k\delta}(X_{k\delta}^\varepsilon) \mathrm{d} r \right\|_2 1_{ \{|t-s|>\delta \}} \right ] \nonumber\\
	&=:K_1+K_2+K_3+K_4.
\end{align*}
In view of assumption $(\mathbf{A1})$, Lemma \ref{slowest}, and estimate (\ref{Auxest}), the term $K_1$ is controlled by
\begin{align}\label{hatK1}
	K_1 &\leq    \left[ \sup_{0\leq s<t \leq T} |t-s|^{-\bar{\alpha}}
	\left( \left\| \int_s^t    b_{r(\delta)}(X_{r(\delta)}^\varepsilon,\hat{Y}_r^\varepsilon) \mathrm{d} r \right \|_2 +\left\|\int_s^t \bar{b}_{r(\delta)}(X_{r(\delta)}^\varepsilon) \mathrm{d} r  \right \|_2   \right)  1_{\{|t-s|\leq \delta \}} \right] \nonumber\\
	&\leq  C  \left\{ \sup_{0\leq s<t \leq T} |t-s|^{1-\bar{\alpha}}
	\left(\delta+\sup_{r \in [0,T]} \|X_{r(\delta)}^\varepsilon\|_2+ \sup_{t\in [0,T]} \|\hat{Y}_t^\varepsilon\|_2 \right)    1_{\{|t-s|\leq \delta \}} \right\} \nonumber\\
&+C  \left\{ \sup_{0\leq s<t \leq T}   |t-s|^{1-\frac 1{n^b}-\bar{\alpha} }
 \left( \mathbb E \left(\int_s^t |K_r^b|^{n^b}\mathrm{d} r \right)^{\frac 2 {n^b}} \right)^{\frac 12}
	   1_{\{|t-s|\leq \delta \}} \right\} \nonumber\\
	&\leq  C   \left( \delta+\sup_{r \in [0,T]} \|X_{r(\delta)}^\varepsilon\|_2+ \sup_{t \in [0,T]}\|\hat{Y}_t^\varepsilon\|_2  \right)    \delta^{1-\bar{\alpha}}  +C \delta^{1-\frac 1{n^b}-\bar{\alpha}} \nonumber\\
	& \leq C_{T, K, \interleave\boldsymbol{\eta} \interleave_{\alpha}} (1+\|\xi\|_2+\|\gamma\|_2) \delta^{1-\bar{\alpha}}+C \delta^{1-\frac 1{n^b}-\bar{\alpha}},
\end{align}
where the second inequality is obtained by applying an estimate analogous to (\ref{bst}).
Using (\ref{bst}), (\ref{Auxest}) and Lemma \ref{slowest} we have
\begin{align}\label{hatK2}
	K_2 & \leq   \left[ \sup_{0\leq s<t \leq T} \delta^{-\bar{\alpha}}
	\left( \left\| \int_s^{([s/\delta]+1)\delta}     b_{r(\delta)}(X_{r(\delta)}^\varepsilon,\hat{Y}_r^\varepsilon) \mathrm{d} r \right\|_2 +\left\| \int_s^{([s/\delta]+1)\delta}\bar{b}_{r(\delta)}(X_{r(\delta)}^\varepsilon) \mathrm{d} r \right\|_2  \right) \right] \nonumber\\
&\leq  C   \left( \delta+\sup_{r \in [0,T]} \|X_{r(\delta)}^\varepsilon\|_2+ \sup_{t \in [0,T]}\|\hat{Y}_t^\varepsilon\|_2  \right)    \delta^{1-\bar{\alpha}}  +C \delta^{1-\frac 1{n^b}-\bar{\alpha}} \nonumber\\
	& \leq C_{T, K, \interleave\boldsymbol{\eta} \interleave_{\alpha}} (1+\|\xi\|_2+\|\gamma\|_2) \delta^{1-\bar{\alpha}}+C \delta^{1-\frac 1{n^b}-\bar{\alpha}}.
\end{align}
For $K_3$, similar to the estimation of $K_2$, we have
\begin{equation}\label{hatK3}
K_3 \leq C_{T, K, \interleave\boldsymbol{\eta} \interleave_{\alpha}} (1+\|\xi\|_2+\|\gamma\|_2) \delta^{1-\bar{\alpha}}+C \delta^{1-\frac 1{n^b}-\bar{\alpha}}.
\end{equation}
Finally, we estimate the term $K_4$.
\begin{align}\label{K4}
K_4
	&\leq  \delta^{-\bar{\alpha}}\Bigg[\sup_{0\leq s<t \leq T} \left(\Big [\frac t\delta \Big]-\Big [\frac s\delta \Big ]-1 \right) \nonumber\\
	&~~~~~~~~~~~~~~\times \sum_{k=[s/\delta]+1}^{[t/\delta]-1} \left\|  \int_{k\delta}^{(k+1)\delta}  b_{k\delta}(X_{k\delta}^\varepsilon,\hat{Y}_r^\varepsilon)-\bar{b}_{k\delta}(X_{k\delta}^\varepsilon) \mathrm{d} r \right\|_2 1_{ \{|t-s|>\delta \}} \Bigg ] \nonumber\\
	&\leq  \frac {C_T}{\delta^{1+\bar{\alpha}}}  \left [\sum_{k=0}^{[T/\delta]-1} \left\|  \int_{k\delta}^{(k+1)\delta}  b_{k\delta}(X_{k\delta}^\varepsilon,\hat{Y}_r^\varepsilon)-\bar{b}_{k\delta}(X_{k\delta}^\varepsilon) \mathrm{d} r \right\|_2 1_{ \{|t-s|>\delta \}} \right ] \nonumber\\
	&\leq \frac {C_T}{\delta^{2+\bar{\alpha}}} \max_{0\leq k\leq[T/\delta]-1} \left\|  \int_{k\delta}^{(k+1)\delta}  b_{k\delta}(X_{k\delta}^\varepsilon,\hat{Y}_r^\varepsilon)-\bar{b}_{k\delta}(X_{k\delta}^\varepsilon)  \mathrm{d} r \right\|_2  \nonumber\\
	&\leq \frac {C_T\varepsilon}{\delta^{2+\bar{\alpha}}} \max_{0\leq k\leq[T/\delta]-1}
	 \left\|\int_0^{\frac \delta\varepsilon} b_{k\delta}(X_{k\delta}^\varepsilon,\hat{Y}_{r\varepsilon+k\delta}^\varepsilon)-\bar{b}_{k\delta}(X_{k\delta}^\varepsilon) \mathrm{d} r \right\|_2  \nonumber\\
	&\leq \frac {C_T\varepsilon}{\delta^{2+\bar{\alpha}}} \max_{0\leq k\leq[T/\delta]-1}
	\left[\int_0^{\frac \delta\varepsilon}\int_r^{\frac \delta\varepsilon}\Psi_k (s,r) \mathrm{d} s \mathrm{d} r \right]^{\frac 12} ,
\end{align}
where for any $0\leq r\leq s\leq \frac \delta\varepsilon$,
\begin{equation}\label{psi}
\Psi_k(s,r):=\mathbb E \left[\langle b_{k\delta}(X_{k\delta}^\varepsilon,\hat{Y}_{s\varepsilon+k\delta}^\varepsilon)-\bar{b}_{k\delta}(X_{k\delta}^\varepsilon),
b_{k\delta}(X_{k\delta}^\varepsilon,\hat{Y}_{r\varepsilon+k\delta}^\varepsilon)-\bar{b}_{k\delta}(X_{k\delta}^\varepsilon)\rangle \right].
\end{equation}
According to Lemma \ref{phiest} one has
\begin{equation}\label{phires}
\Psi_k(s,r) \leq C(1+\|\xi\|_2^2+\| \gamma \|_2^2) e^{-\frac \lambda 2 (s-r)}.
\end{equation}
Substituting (\ref{phires}) into (\ref{K4}), we obtain
\begin{align}\label{L4}
K_4 & \leq \frac {C_T\varepsilon}{\delta^{2+\bar{\alpha}}} (1+\|\xi\|_2+\| \gamma \|_2)  \left[\int_0^{\frac \delta\varepsilon}\int_r^{\frac \delta\varepsilon} e^{-\frac \lambda 2 (s-r)}  \mathrm{d} s \mathrm{d}r \right]^{\frac 12} \nonumber\\
&\leq C_T (1+\|\xi\|_2+\| \gamma \|_2) \frac {\varepsilon}{\delta^{2+\bar{\alpha}}} \Big(\frac {2\delta}{\lambda\varepsilon}-\frac 4{\lambda^2}+\frac 4{\lambda^2}e^{-\frac {\lambda\delta}{2\varepsilon}}\Big)^{\frac 12}.
\end{align}
Combining the estimates (\ref{hatK1}), (\ref{hatK2}), (\ref{hatK3}) and  (\ref{L4}), we obtain
\begin{align*}
J_1 \leq C_{T, K, \interleave\boldsymbol{\eta} \interleave_{\alpha}} (1+\|\xi\|_2+\|\gamma\|_2) \left ( \delta^{1-\bar{\alpha}}+ \frac {\varepsilon}{\delta^{2+\bar{\alpha}}} +\frac {\varepsilon^{\frac 12}}{\delta^{\frac 32+\bar{\alpha}}} \right)+C \delta^{1-\frac 1{n^b}-\bar{\alpha}}.
\end{align*}
For the term $J_2$, by the properties of conditional expectation and an argument analogous to that used for $J_1$, we obtain
\begin{align*}
J_2 \leq C_{T, K, \interleave\boldsymbol{\eta} \interleave_{\alpha}} (1+\|\xi\|_2+\|\gamma\|_2) \left ( \delta^{1-\bar{\alpha}-\beta}+ \frac {\varepsilon}{\delta^{2+\bar{\alpha}+\beta}} +\frac {\varepsilon^{\frac 12}}{\delta^{\frac 32+\bar{\alpha}+\beta}} \right)+C \delta^{1-\frac 1{n^b}-\bar{\alpha}-\beta}.
\end{align*}
Combining the above estimates, we obtain the desired result. The proof is completed.
\end{proof}

~~~~~~~~~~~~~~\\
\textbf{Proof of Theorem \ref{MainRes}}. According to the definitions of solutions to Eqs. (\ref{eq1}) and (\ref{aveq}), we have
\begin{align*}
X_t^\varepsilon-\bar{X}_t
=& \int_0^t   b_s(X_s^\varepsilon,Y_s^\varepsilon)-\bar{b}_s(X_s^\varepsilon)  \mathrm{d} s +\int_0^t  \bar{b}_s(X_s^\varepsilon)-\bar{b}_s(\bar{X}_s) \mathrm{d} s  \nonumber\\
&+ \int_0^t  \sigma_s(X_s^\varepsilon)-\sigma_s(\bar{X}_s)  \mathrm{d} W_s +\int_0^t f_s (X_s^\varepsilon-\bar{X}_s) \mathrm{d} \boldsymbol{\eta}_s.
\end{align*}
It is easy to deduce that
\begin{align*}
&\left\|(X^\varepsilon-\bar{X}, f (X^\varepsilon-\bar{X}))-\left(\int_0^\cdot   b_s(X_s^\varepsilon,Y_s^\varepsilon)-\bar{b}_s(X_s^\varepsilon)  \mathrm{d} s,0 \right) \right\|_{\eta, \bar{\alpha}, \beta, 2} \nonumber\\
= &\left\| \int_0^\cdot  \bar{b}_s(X_s^\varepsilon)-\bar{b}_s(\bar{X}_s) \mathrm{d} s+\int_0^\cdot  \sigma_s(X_s^\varepsilon)-\sigma_s(\bar{X}_s)  \mathrm{d}  W_s+\int_0^\cdot f_s (X_s^\varepsilon-\bar{X}_s) \mathrm{d} \boldsymbol{\eta}_s, f (X^\varepsilon-\bar{X})  \right\|_{\eta, \bar{\alpha}, \beta, 2} \nonumber\\
\leq & \left\| \int_0^\cdot  \bar{b}_s(X_s^\varepsilon)-\bar{b}_s(\bar{X}_s) \mathrm{d} s,0 \right\|_{\eta, \bar{\alpha}, \beta, 2}
+\left\|\int_0^\cdot  \sigma_s(X_s^\varepsilon)-\sigma_s(\bar{X}_s)  \mathrm{d}  W_s, 0  \right\|_{\eta, \bar{\alpha}, \beta, 2} \nonumber\\
&+\left\| \int_0^\cdot f_s (X_s^\varepsilon-\bar{X}_s) \mathrm{d} \boldsymbol{\eta}_s, f (X^\varepsilon-\bar{X})  \right\|_{\eta, \bar{\alpha}, \beta, 2} \nonumber\\
=:& L_1+L_2+L_3.
\end{align*}
For $L_1$, from (\ref{remainder}) and (\ref{norm}) we have
\begin{align}\label{L1}
L_1
=& \left\| \int_0^\cdot  \bar{b}_s(X_s^\varepsilon)-\bar{b}_s(\bar{X}_s) \mathrm{d} s \right\|_{\bar{\alpha}, 2}
+\left\| \mathbb E_{\bullet} \int_0^\cdot  \bar{b}_s(X_s^\varepsilon)-\bar{b}_s(\bar{X}_s) \mathrm{d} s \right\|_{\bar{\alpha}+\beta, 2}.
\end{align}
For the first term of the right-hand side of (\ref{L1}), by Minkowski's inequality and (\ref{Fbar}) we have
\begin{align}\label{b1}
&\left\| \int_s^t  \bar{b}_r(X_r^\varepsilon)-\bar{b}_r(\bar{X}_r) \mathrm{d} r \right\|_2
 \leq \int_s^t   \|\bar{b}_r(X_r^\varepsilon)-\bar{b}_r(\bar{X}_r) \|_2  \mathrm{d} r  \nonumber\\
\leq &  C \int_s^t  \|X_r^\varepsilon-\bar{X}_r \|_2 \mathrm{d} r
\leq C \sup_{t \in [0,T]} \|X_t^\varepsilon-\bar{X}_t \|_2 |t-s|.
\end{align}
Therefore, it follows that
\begin{align}\label{b}
\left\| \int_0^\cdot  \bar{b}_s(X_s^\varepsilon)-\bar{b}_s(\bar{X}_s) \mathrm{d} s \right\|_{\bar{\alpha}, 2}
\leq C \sup_{t \in [0,T]} \|X_t^\varepsilon-\bar{X}_t \|_2 T^{1-\bar{\alpha}}.
\end{align}
For the second term of the right-hand side of (\ref{L1}), by H\"{o}lder's inequality, the properties of conditional expectation and (\ref{b1}) we have
\begin{align}\label{F1the1}
& \left\| \mathbb E_{\bullet} \int_0^\cdot  \bar{b}_s(X_s^\varepsilon)-\bar{b}_s(\bar{X}_s) \mathrm{d} s \right\|_{\bar{\alpha}+\beta, 2}
= \sup_{0 \leq s<t \leq T} \frac {\left\| \mathbb E_s  \int_s^t  \bar{b}_r(X_r^\varepsilon)-\bar{b}_r(\bar{X}_r)  \mathrm{d} r \right\|_2} {|t-s|^{\bar{\alpha}+\beta}} \nonumber\\
\leq & \sup_{0 \leq s<t \leq T} \frac {\left\| \int_s^t  \bar{b}_r(X_r^\varepsilon)-\bar{b}_r(\bar{X}_r)  \mathrm{d} r \right\|_2} {|t-s|^{\bar{\alpha}+\beta}}
 \leq  C \sup_{t \in [0,T]} \|X_t^\varepsilon-\bar{X}_t \|_2 T^{1-\bar{\alpha}-\beta}.
\end{align}
For $L_2$, by the martingale property of the stochastic integral, we have
\begin{equation}\label{sig2}
\left\| \mathbb E_{\bullet} \int_0^\cdot  \sigma_s(X_s^\varepsilon)-\sigma_s(\bar{X}_s) \mathrm{d} W_s \right\|_{\bar{\alpha}+\beta, 2}=0.
\end{equation}
It remains to estimate $\left\| \int_0^\cdot  \sigma_s(X_s^\varepsilon)-\sigma_s(\bar{X}_s) \mathrm{d} W_s \right\|_{\bar{\alpha}, 2}$. By the Burkholder-Davis-Gundy's inequality and (\ref{F2Lip}), we obtain
\begin{align*}
\left\|\int_s^t  \sigma_r(X_r^\varepsilon)-\sigma_r(\bar{X}_r)  \mathrm{d}  W_r  \right\|_2
& \leq C \left( \int_s^t  \|\sigma_r(X_r^\varepsilon)-\sigma_r(\bar{X}_r)\|^2_2   \mathrm{d} r \right)^{\frac 12}  \nonumber\\
& \leq C \left( \int_s^t \|X_r^\varepsilon-\bar{X}_r\|_2^2 \right)^{\frac 12} \nonumber\\
&  \leq C \sup_{t\in [0,T]} \|X_t^\varepsilon-\bar{X}_t \|_2 |t-s|^{\frac 12}.
\end{align*}
Consequently,
\begin{align}
\left\| \int_0^\cdot  \sigma_s(X_s^\varepsilon)-\sigma_s(\bar{X}_s) \mathrm{d} W_s \right\|_{\bar{\alpha}, 2}
\leq C \sup_{t\in [0,T]} \|X_t^\varepsilon-\bar{X}_t \|_2  T^{\frac 12 -\bar{\alpha}}.
\end{align}

For $T \leq 1$, according to (\ref{disrest}), (\ref{Gdif1}) and Lemma \ref{Glem2} we have
\begin{align}\label{fest}
&~~~ \left\| \int_0^\cdot f_s (X_s^\varepsilon-\bar{X}_s) \mathrm{d} \boldsymbol{\eta}_s, f (X^\varepsilon-\bar{X})  \right\|_{\eta, \bar{\alpha}, \beta, 2} \nonumber\\
& \lesssim  \interleave \boldsymbol{\eta} \interleave_{\alpha} (1+\interleave \boldsymbol{\eta} \interleave_{\alpha}) (\|f_0(X_0^\varepsilon-\bar{X}_0)\|_2 +\|(f (X^\varepsilon-\bar{X}))^{\prime}_0 \|_2) \nonumber\\
&~~~+\|f (X^\varepsilon-\bar{X})\|_{\beta, 2}+\interleave \boldsymbol{\eta} \interleave_{\alpha} (1+\interleave \boldsymbol{\eta} \interleave_{\alpha}) \|f (X^\varepsilon-\bar{X}), (f (X^\varepsilon-\bar{X}))^{\prime}\|_{\eta, \beta, \beta', 2} T^{\alpha-\bar{\alpha} +\beta'} \nonumber\\
& \lesssim  \|f (X^\varepsilon-\bar{X})\|_{\beta, 2}+\interleave \boldsymbol{\eta} \interleave_{\alpha} (1+\interleave \boldsymbol{\eta} \interleave_{\alpha}) \|f (X^\varepsilon-\bar{X}), (f (X^\varepsilon-\bar{X}))^{\prime}\|_{\eta, \beta, \beta', 2} T^{\alpha-\bar{\alpha} +\beta'} \nonumber\\
& \leq   K \|X^\varepsilon-\bar{X}\|_{\bar{\alpha},2} (T^{\bar{\alpha}}+T^{\bar{\alpha}-\beta}) + C_T \interleave \boldsymbol{\eta} \interleave_{\alpha} (1+\interleave \boldsymbol{\eta} \interleave_{\alpha})
 K (1+K) \|X^\varepsilon-\bar{X},f (X^\varepsilon-\bar{X}) \|_{\eta, \bar{\alpha}, \beta, 2} T^{\alpha-\bar{\alpha} +\beta'},
\end{align}
where we used $X_0^\varepsilon=\bar{X}_0=\xi$ in the second inequality.
Combining the estimates (\ref{L1})--(\ref{fest}), we obtain the following estimate for $T\leq 1$:
\begin{align*}
& \left\|(X^\varepsilon-\bar{X}, f(X^\varepsilon-\bar{X}))-\left(\int_0^\cdot   b_s(X_s^\varepsilon,Y_s^\varepsilon)-\bar{b}_s(X_s^\varepsilon)  \mathrm{d} s,0 \right) \right\|_{\eta, \bar{\alpha}, \beta, 2} \nonumber\\
\leq & C_T \interleave \boldsymbol{\eta} \interleave_{\alpha} (1+\interleave \boldsymbol{\eta} \interleave_{\alpha})
 K (1+K) \|X^\varepsilon-\bar{X},f (X^\varepsilon-\bar{X}) \|_{\eta, \bar{\alpha}, \beta, 2}T^{\alpha-\bar{\alpha} +\beta'} +K \|X^\varepsilon-\bar{X}\|_{\bar{\alpha},2} (T^{\bar{\alpha}}+T^{\bar{\alpha}-\beta})\nonumber\\
 &+C \sup_{t\in [0,T]} \|X_t^\varepsilon-\bar{X}_t \|_2  \left(T^{1-\bar{\alpha}}+T^{1-\bar{\alpha}-\beta}+T^{\frac 12-\bar{\alpha}} \right) \nonumber\\
 \leq & C_T (1+K (1+K)\interleave \boldsymbol{\eta} \interleave_{\alpha} (1+\interleave \boldsymbol{\eta} \interleave_{\alpha}) ) \|X^\varepsilon-\bar{X},f (X^\varepsilon-\bar{X}) \|_{\eta, \bar{\alpha}, \beta, 2} \left( T^{\alpha-\bar{\alpha} +\beta'}+T^{\bar{\alpha}}+T^{\bar{\alpha} -\beta}+ T+T^{1-\beta}+T^{\frac 12} \right),
\end{align*}
where we used the estimate $\sup_{t\in [0,T]}\|X_t^\varepsilon-\bar{X}_t \|_2 \leq \|X^\varepsilon-\bar{X}\|_{\bar{\alpha}, 2} T^{\bar{\alpha}} +\|X_0^\varepsilon-\bar{X}_0\|_2 \leq \|X^\varepsilon-\bar{X},f (X^\varepsilon-\bar{X}) \|_{\eta, \bar{\alpha}, \beta, 2} T^{\bar{\alpha}}$ for the second inequality.

Let $0<T<1$ be small enough such that $6 C_T (1+K (1+K)\interleave \boldsymbol{\eta} \interleave_{\alpha} (1+\interleave \boldsymbol{\eta} \interleave_{\alpha}) )  T^{\bar{\alpha} -\beta} <1/2$, then we have
\begin{align*}
&\|X^\varepsilon-\bar{X}, f(X^\varepsilon-\bar{X})\|_{\eta, \bar{\alpha}, \beta, 2} \nonumber\\
\leq &\left\|\int_0^\cdot   b_s(X_s^\varepsilon,Y_s^\varepsilon)-\bar{b}_s(X_s^\varepsilon)  \mathrm{d} s,0 \right\|_{\eta, \bar{\alpha}, \beta, 2}
+ \frac 12 \|X^\varepsilon-\bar{X},f(X^\varepsilon-\bar{X})\|_{\eta, \bar{\alpha}, \beta, 2}.
\end{align*}
It is easy to obtain that
\begin{equation}\label{normT}
 \|X^\varepsilon-\bar{X}, f(X^\varepsilon-\bar{X})\|_{\eta, \bar{\alpha}, \beta, 2} \leq 2 \left\|\int_0^\cdot   b_s(X_s^\varepsilon,Y_s^\varepsilon)-\bar{b}_s(X_s^\varepsilon)  \mathrm{d} s,0 \right\|_{\eta, \bar{\alpha}, \beta, 2}.
\end{equation}

For any $T>0$, we divide the time interval $[0,T]$ into $N \in \mathbf N$ identical subintervals such that $ 6C_T (1+K (1+K)\interleave \boldsymbol{\eta} \interleave_{\alpha} (1+\interleave \boldsymbol{\eta} \interleave_{\alpha}) ) {(\frac T N)}^{\bar{\alpha} -\beta} <1/2$,
then on each subinterval $[t_k,t_{k+1}]$ with $t_k=\frac kN T, k=0, \cdots , N-1$, similar to the estimation of (\ref{normT}), one has
\begin{align}\label{Xk}
&\|X^\varepsilon-\bar{X}, f(X^\varepsilon-\bar{X})\|_{\eta, \bar{\alpha}, \beta, 2, [t_k,t_{k+1}]}  \nonumber\\
\leq & 2 \left\|\int_0^\cdot   b_s(X_s^\varepsilon,Y_s^\varepsilon)-\bar{b}_s(X_s^\varepsilon)  \mathrm{d} s,0 \right\|_{\eta, \bar{\alpha}, \beta, 2}+K(1+K) \interleave \boldsymbol{\eta} \interleave_{\alpha} (1+\interleave \boldsymbol{\eta} \interleave_{\alpha}) \left\|X_{t_k}^\varepsilon-\bar{X}_{t_k} \right\|_2.
\end{align}
Next, we will estimate $\|X_{t_k}^\varepsilon-\bar{X}_{t_k}\|_2$ on the subinterval $[t_{k-1},t_k]$ for $k=1, \cdots, N-1$.
Using (\ref{Xk}) one has
\begin{align}\label{xik}
\|X_{t_k}^\varepsilon-\bar{X}_{t_k}\|_2
&\leq \|X_{t_k}^\varepsilon-\bar{X}_{t_k}-(X^\varepsilon_{t_{k-1}}-\bar{X}_{t_{k-1}})\|_2
+\|X^\varepsilon_{t_{k-1}}-\bar{X}_{t_{k-1}}\|_2  \nonumber\\
&\leq  \|X^\varepsilon-\bar{X}\|_{\bar{\alpha},2,[t_{k-1},t_k]} \Big(\frac T N \Big)^{\bar{\alpha}}+\|X^\varepsilon_{t_{k-1}}-\bar{X}_{t_{k-1}}\|_2  \nonumber\\
&\leq  \|X^\varepsilon-\bar{X}, f(X^\varepsilon-\bar{X})\|_{\eta, \bar{\alpha}, \beta, 2, [t_{k-1},t_k]} \Big(\frac T N \Big)^{\bar{\alpha}}
+\|X^\varepsilon_{t_{k-1}}-\bar{X}_{t_{k-1}}\|_2  \nonumber\\
&\leq   2 \left\|\int_0^\cdot   b_s(X_s^\varepsilon,Y_s^\varepsilon)-\bar{b}_s(X_s^\varepsilon)  \mathrm{d} s,0 \right\|_{\eta, \bar{\alpha}, \beta, 2} \Big(\frac T N \Big)^{\bar{\alpha}} \nonumber\\
&+K(1+K) \interleave \boldsymbol{\eta} \interleave_{\alpha} (1+\interleave \boldsymbol{\eta} \interleave_{\alpha}) \|X^\varepsilon_{t_{k-1}}-\bar{X}_{t_{k-1}}\|_2  \Big(\frac T N \Big)^{\bar{\alpha}}
+\|X^\varepsilon_{t_{k-1}}-\bar{X}_{t_{k-1}}\|_2  \nonumber\\
&\leq \left\|\int_0^\cdot   b_s(X_s^\varepsilon,Y_s^\varepsilon)-\bar{b}_s(X_s^\varepsilon)  \mathrm{d} s,0 \right\|_{\eta, \bar{\alpha}, \beta, 2}+ 2\|X^\varepsilon_{t_{k-1}}-\bar{X}_{t_{k-1}}\|_2,
\end{align}
where in the last inequality, we used $K(1+K) \interleave \boldsymbol{\eta} \interleave_{\alpha} (1+\interleave \boldsymbol{\eta} \interleave_{\alpha}) (\frac T N)^{\bar{\alpha}} \leq K(1+K) \interleave \boldsymbol{\eta} \interleave_{\alpha} (1+\interleave \boldsymbol{\eta} \interleave_{\alpha}) (\frac T N)^{\bar{\alpha}-\beta} <1/2$.
Therefore, for $k=1$, according to (\ref{xik}) and $X_0^\varepsilon=\bar{X}_0=\xi$ we obtain
\begin{equation}\label{k1}
\|X^\varepsilon_{t_1}-\bar{X}_{t_1}\|_2
\leq  \left\|\int_0^\cdot   b_s(X_s^\varepsilon,Y_s^\varepsilon)-\bar{b}_s(X_s^\varepsilon)  \mathrm{d} s,0 \right\|_{\eta, \bar{\alpha}, \beta, 2}.
\end{equation}
For $k=2$, by (\ref{xik}) and (\ref{k1}) we have
\begin{align*}
\|X^\varepsilon_{t_2}-\bar{X}_{t_2}\|_2
\leq & \left \|\int_0^\cdot   b_s(X_s^\varepsilon,Y_s^\varepsilon)-\bar{b}_s(X_s^\varepsilon)  \mathrm{d} s,0 \right\|_{\eta, \bar{\alpha}, \beta, 2}+2\|X^\varepsilon_{t_1}-\bar{X}_{t_1}\|_2 \\
\leq & \left \|\int_0^\cdot   b_s(X_s^\varepsilon,Y_s^\varepsilon)-\bar{b}_s(X_s^\varepsilon)  \mathrm{d} s,0 \right\|_{\eta, \bar{\alpha}, \beta, 2}+2\left \|\int_0^\cdot   b_s(X_s^\varepsilon,Y_s^\varepsilon)-\bar{b}_s(X_s^\varepsilon)  \mathrm{d} s,0 \right\|_{\eta, \bar{\alpha}, \beta, 2}.
\end{align*}
For $k=3$ we have
\begin{align*}
\|X^\varepsilon_{t_3}-\bar{X}_{t_3}\|_2
&\leq  \left \|\int_0^\cdot   b_s(X_s^\varepsilon,Y_s^\varepsilon)-\bar{b}_s(X_s^\varepsilon)  \mathrm{d} s,0 \right\|_{\eta, \bar{\alpha}, \beta, 2} +2\|X^\varepsilon_{t_2}-\bar{X}_{t_2}\|_2 \\
&\leq  \left \|\int_0^\cdot   b_s(X_s^\varepsilon,Y_s^\varepsilon)-\bar{b}_s(X_s^\varepsilon)  \mathrm{d} s,0 \right\|_{\eta, \bar{\alpha}, \beta, 2} \\
&+2\left (\left \|\int_0^\cdot   b_s(X_s^\varepsilon,Y_s^\varepsilon)-\bar{b}_s(X_s^\varepsilon)  \mathrm{d} s,0 \right\|_{\eta, \bar{\alpha}, \beta, 2}+2\left \|\int_0^\cdot   b_s(X_s^\varepsilon,Y_s^\varepsilon)-\bar{b}_s(X_s^\varepsilon)  \mathrm{d} s,0 \right\|_{\eta, \bar{\alpha}, \beta, 2} \right) \\
&= (1+2+2^2)\left \|\int_0^\cdot   b_s(X_s^\varepsilon,Y_s^\varepsilon)-\bar{b}_s(X_s^\varepsilon)  \mathrm{d} s,0 \right\|_{\eta, \bar{\alpha}, \beta, 2} .
\end{align*}
By recursively using (\ref{xik}) we conclude that
\begin{align}\label{xiest}
\|X_{t_k}^\varepsilon-\bar{X}_{t_k}\|_2 & \leq (1+2+2^2+\cdots+2^{k-1})\left \|\int_0^\cdot   b_s(X_s^\varepsilon,Y_s^\varepsilon)-\bar{b}_s(X_s^\varepsilon)  \mathrm{d} s,0 \right\|_{\eta, \bar{\alpha}, \beta, 2} \nonumber\\
&=(2^k-1)\left \|\int_0^\cdot   b_s(X_s^\varepsilon,Y_s^\varepsilon)-\bar{b}_s(X_s^\varepsilon)  \mathrm{d} s,0 \right\|_{\eta, \bar{\alpha}, \beta, 2}, ~~k=0,\cdots, N-1.
\end{align}
Substituting (\ref{xiest}) into (\ref{Xk}) yields that
\begin{align} \label{Xkest}
&\|X^\varepsilon-\bar{X}, f(X^\varepsilon-\bar{X})\|_{\eta, \bar{\alpha}, \beta, 2, [t_k,t_{k+1}]} \nonumber\\
\leq & (1+K(1+K) \interleave \boldsymbol{\eta} \interleave_{\alpha} (1+\interleave \boldsymbol{\eta} \interleave_{\alpha})) (2^N-1) \left \|\int_0^\cdot   b_s(X_s^\varepsilon,Y_s^\varepsilon)-\bar{b}_s(X_s^\varepsilon)  \mathrm{d} s,0 \right\|_{\eta, \bar{\alpha}, \beta, 2}.
\end{align}
Consequently, for any finite time horizon $T>0$, by \eqref{Xkest} we have
\begin{align}\label{Xdifeta}
\|X^\varepsilon-\bar{X}\|_{\bar{\alpha}, 2,[0,T]} &\leq \sum_{k=0}^{N-1} \|X^\varepsilon-\bar{X}\|_{\bar{\alpha}, 2, [t_k, t_{k+1}]} \leq  \sum_{k=0}^{N-1}\|X^\varepsilon-\bar{X}, f(X^\varepsilon-\bar{X})\|_{\eta, \bar{\alpha}, \beta, 2, [t_k,t_{k+1}]}  \nonumber\\
&\leq  (1+K(1+K) \interleave \boldsymbol{\eta} \interleave_{\alpha} (1+\interleave \boldsymbol{\eta} \interleave_{\alpha})) N (2^N-1)  \left \|\int_0^\cdot   b_s(X_s^\varepsilon,Y_s^\varepsilon)-\bar{b}_s(X_s^\varepsilon)  \mathrm{d} s,0 \right\|_{\eta, \bar{\alpha}, \beta, 2}.
\end{align}
By Lemma \ref{bint} and letting $\delta:=\varepsilon^{\frac 1{2(2+\bar{\alpha}+\beta)}}$, we have
\begin{equation}\label{con}
\lim_{\varepsilon\rightarrow 0}   \|X^\varepsilon-\bar{X}\|_{\bar{\alpha},2}=0.
\end{equation}
Therefore, for any $p \in [2, \infty)$, combining estimate (\ref{X1}) with Lemma \ref{barXest}, we obtain
\begin{align*}
\sup_{0 \leq s < t \leq T} \frac {\mathbb E |X_t^\varepsilon-\bar{X}_t-(X_s^\varepsilon-\bar{X}_s)|^p}{|t-s|^{\bar{\alpha}}}
 =& \sup_{0 \leq s < t \leq T} \frac {\mathbb E [|X_t^\varepsilon-\bar{X}_t-(X_s^\varepsilon-\bar{X}_s)|^{p-1} |X_t^\varepsilon-\bar{X}_t-(X_s^\varepsilon-\bar{X}_s)|] }{|t-s|^{\bar{\alpha}}} \nonumber\\
\leq & \sup_{0 \leq s < t \leq T} \frac {\left[\mathbb E |X_t^\varepsilon-\bar{X}_t-(X_s^\varepsilon-\bar{X}_s)|^{2p-2}\right]^{\frac 12} \| X_t^\varepsilon-\bar{X}_t-(X_s^\varepsilon-\bar{X}_s)\|_2 }{|t-s|^{\bar{\alpha}}} \nonumber\\
\leq &  \sup_{0 \leq s < t \leq T} \left( \|X_t^\varepsilon-X_s^\varepsilon\|_{2p-2}^{p-1}+ \|\bar{X}_t-\bar{X}_s\|_{2p-2}^{p-1}\right)  \|X^\varepsilon-\bar{X}\|_{\bar{\alpha},2} \nonumber\\
\leq &  C_T \left( \|X^\varepsilon\|_{\bar{\alpha},2p-2}^{p-1}+ \|\bar{X}\|_{\bar{\alpha},2p-2}^{p-1}\right)  \|X^\varepsilon-\bar{X}\|_{\bar{\alpha},2} \nonumber\\
\leq & C_{T, K, \interleave\boldsymbol{\eta} \interleave_{\alpha}} (1+\|\xi\|_{2p-2}^{p-1}+\|\gamma\|_{2p-2}^{p-1})\|X^\varepsilon-\bar{X}\|_{\bar{\alpha},2}.
\end{align*}
Applying (\ref{con}) implies that
\begin{equation*}
\lim_{\varepsilon\rightarrow 0}  \sup_{0 \leq s < t \leq T} \frac {\mathbb E |X_t^\varepsilon-\bar{X}_t-(X_s^\varepsilon-\bar{X}_s)|^p}{|t-s|^{\bar{\alpha}}}=0.
\end{equation*}
The proof is completed. \hfill $\square$

\section{Appendix}\label{appendix}

\appendix
\renewcommand{\thelemma}{A.\arabic{lemma}} 
\setcounter{lemma}{0}
\renewcommand{\theequation}{A.\arabic{equation}} 
\setcounter{equation}{0} 

~~~~~~~~~~~~~~~~~~~~\\
\textbf{Proof of Lemma \ref{stab}}.	
Note that the proof of (\ref{Int}) is very similar to the proof of estimate (\ref{disrest}), so here we
only give the detailed proof of (\ref{disrest}).
By (\ref{dis}) we have
\begin{align*}
	\left\| \int_0^\cdot Y_s-\bar{Y}_s \mathrm{d} \boldsymbol{\eta}_s, Y-\bar{Y} \right\|_{\eta,\alpha, \beta,p}
	=&\left\|\int_0^\cdot  Y_s-\bar{Y}_s \mathrm{d} \boldsymbol{\eta}_s \right\|_{\alpha, p}+\|Y-\bar{Y}\|_{\beta,p}\\
	 &+\left\|\mathbb E_\bullet R^{\int_0^\cdot  Y_s-\bar{Y}_s \mathrm{d} \boldsymbol{\eta}_s} \right\|_{\alpha+\beta,p} .
\end{align*}
It is straightforward that
\begin{align}\label{Yint}
\left\|\int_s^t  Y_r-\bar{Y}_r \mathrm{d} \boldsymbol{\eta}_r \right\|_p
\leq & \left\|\int_s^t  Y_r-\bar{Y}_r \mathrm{d} \boldsymbol{\eta}_r -(Y_s-\bar{Y}_s) \eta_{s,t}-(Y_s^{\prime}-\bar{Y}_s^{\prime}) \eta_{s,t}^{(2)} \right\|_p \nonumber\\
&+\|(Y_s-\bar{Y}_s) \eta_{s,t}\|_p+\|(Y_s^{\prime}-\bar{Y}_s^{\prime}) \eta_{s,t}^{(2)} \|_p.	
\end{align}
By (\ref{int}), we have
\begin{align}\label{Galpsig}
&\left\|\int_s^t  Y_r-\bar{Y}_r \mathrm{d} \boldsymbol{\eta}_r -(Y_s-\bar{Y}_s) \eta_{s,t}-(Y_s^{\prime}-\bar{Y}_s^{\prime}) \eta_{s,t}^{(2)} \right\|_p \nonumber\\
	\lesssim &  (\interleave \boldsymbol{\eta} \interleave_{\alpha} \| Y-\bar{Y} \|_{\beta,p} + \interleave \boldsymbol{\eta} \interleave_{\alpha}^2 \sup_{r \in [s,t]} \| Y_r^{\prime}-\bar{Y}_r^{\prime} \|_p) |t - s|^{\alpha + \beta} \nonumber\\
&+ (\interleave \boldsymbol{\eta} \interleave_{\alpha} \| \mathbb E_\bullet R^Y -\mathbb E_\bullet R^{\bar{Y}} \|_{\beta + \beta',p} + \interleave \boldsymbol{\eta} \interleave_{\alpha}^2 \| \mathbb E_\bullet (Y^{\prime}-\bar{Y}^{\prime}) \|_{\beta',p}) |t - s|^{\alpha + \beta + \beta'} \nonumber\\
\lesssim &  (\interleave \boldsymbol{\eta} \interleave_{\alpha} \| Y-\bar{Y} \|_{\beta,p} + \interleave \boldsymbol{\eta} \interleave_{\alpha}^2  (\| Y^{\prime}-\bar{Y}^{\prime} \|_{\beta',p} T^{\beta'}+\|Y_0^{\prime}-\bar{Y}_0^{\prime}\|_p)) |t - s|^{\alpha + \beta} \nonumber\\
&+ (\interleave \boldsymbol{\eta} \interleave_{\alpha} \| \mathbb E_\bullet R^Y -\mathbb E_\bullet R^{\bar{Y}} \|_{\beta + \beta',p} + \interleave \boldsymbol{\eta} \interleave_{\alpha}^2 \| Y^{\prime}-\bar{Y}^{\prime} \|_{\beta',p}) |t - s|^{\alpha + \beta + \beta'},
\end{align}
where the second inequality is derived from the properties of conditional expectation, which yield $\|\mathbb E_\bullet (Y^{\prime}-\bar{Y}^{\prime}) \|_{\beta',p} \leq \| Y^{\prime}-\bar{Y}^{\prime} \|_{\beta',p}$, together with the observation that $\sup_{r \in [s,t]} \| Y_r^{\prime}-\bar{Y}_r^{\prime} \|_p \leq \| Y^{\prime}-\bar{Y}^{\prime} \|_{\beta',p} T^{\beta'}+\|Y_0^{\prime}-\bar{Y}_0^{\prime}\|_p$.

For $\|(Y_s-\bar{Y}_s) \eta_{s,t}\|_p$, we have
\begin{equation}\label{Y}
	\|(Y_s-\bar{Y}_s) \eta_{s,t}\|_p
	\leq |\eta|_\alpha |t-s|^\alpha \|Y_s-\bar{Y}_s\|_p \leq \interleave \boldsymbol{\eta} \interleave_{\alpha} |t-s|^\alpha (\|Y-\bar{Y}\|_{\beta,p} T^\beta+ \|Y_0-\bar{Y}_0\|_p).
\end{equation}
For $\|(Y_s^{\prime}-\bar{Y}_s^{\prime}) \eta_{s,t}^{(2)} \|_p$ we have
\begin{align}\label{DGGsup}
	\|(Y_s^{\prime}-\bar{Y}_s^{\prime}) \eta_{s,t}^{(2)} \|_p
	\leq & |\eta^{(2)}|_{2\alpha} |t-s|^{2 \alpha} \|Y_s^{\prime}-\bar{Y}_s^{\prime}\|_p \nonumber\\
\leq & \interleave \boldsymbol{\eta} \interleave_{\alpha}^2 |t-s|^{2 \alpha} (\|Y^{\prime}-\bar{Y}^{\prime}\|_{\beta',p} T^{\beta'}+\|Y_0^{\prime}-\bar{Y}_0^{\prime}\|_p).
\end{align}
Combining the estimates (\ref{Galpsig})-(\ref{DGGsup}), we obtain
\begin{align}\label{Holder}
\left\|\int_0^\cdot  Y_s-\bar{Y}_s \mathrm{d} \boldsymbol{\eta}_s \right\|_{\alpha, p}
\lesssim & \interleave \boldsymbol{\eta} \interleave_{\alpha} \|Y_0-\bar{Y}_0\|_p+ \interleave \boldsymbol{\eta} \interleave_{\alpha}^2 \|Y_0^{\prime}-\bar{Y}_0^{\prime}\|_p \nonumber\\
&+\interleave \boldsymbol{\eta} \interleave_{\alpha} \|Y-\bar{Y}\|_{\beta,p} T^\beta +\interleave \boldsymbol{\eta} \interleave_{\alpha}^2  \|Y^{\prime}-\bar{Y}^{\prime}\|_{\beta',p} T^{\alpha+\beta'} \nonumber\\
&+ (\interleave \boldsymbol{\eta} \interleave_{\alpha} \| Y-\bar{Y} \|_{\beta,p}  + \interleave \boldsymbol{\eta} \interleave_{\alpha}^2  \| Y^{\prime}-\bar{Y}^{\prime} \|_{\beta',p} T^{\beta'}) T^\beta \nonumber\\
&+ (\interleave \boldsymbol{\eta} \interleave_{\alpha} \| \mathbb E_\bullet R^Y -\mathbb E_\bullet R^{\bar{Y}} \|_{\beta + \beta',p} + \interleave \boldsymbol{\eta} \interleave_{\alpha}^2 \| Y^{\prime}-\bar{Y}^{\prime} \|_{\beta',p}) T^{\beta + \beta'} \nonumber\\
\lesssim & \interleave \boldsymbol{\eta} \interleave_{\alpha} \|Y_0-\bar{Y}_0\|_p+ \interleave \boldsymbol{\eta} \interleave_{\alpha}^2 \|Y_0^{\prime}-\bar{Y}_0^{\prime}\|_p \nonumber\\
&+\interleave \boldsymbol{\eta} \interleave_{\alpha} (1+\interleave \boldsymbol{\eta} \interleave_{\alpha}) \|Y-\bar{Y}, Y^{\prime}-\bar{Y}^{\prime}\|_{\eta, \beta, \beta',p} T^\beta.
\end{align}

For the remainder $\left\|\mathbb E_\bullet R^{\int_0^\cdot  Y_s-\bar{Y}_s \mathrm{d} \boldsymbol{\eta}_s} \right\|_{\alpha+\beta,p}$, we note that
\begin{align*}
	\left \| \mathbb E_s R_{s,t}^{\int_0^\cdot  Y_s-\bar{Y}_s \mathrm{d} \boldsymbol{\eta}_s } \right \|_p
	\leq & \left \| \mathbb E_s \left(\int_s^t Y_r-\bar{Y}_r  \mathrm{d} \boldsymbol{\eta} _r - (Y_s-\bar{Y}_s) \eta_{s,t}-(Y_s^{\prime}-\bar{Y}_s^{\prime}) \eta_{s,t}^{(2)}  \right) \right\|_p  \nonumber\\
&+ \|\mathbb E_s (Y_s^{\prime}-\bar{Y}_s^{\prime}) \eta_{s,t}^{(2)}\|_p.
\end{align*}
For $\|\mathbb E_s (Y_s^{\prime}-\bar{Y}_s^{\prime}) \eta_{s,t}^{(2)}\|_p$, by the properties of conditional expectation and (\ref{DGGsup}), we have
\begin{align}\label{remdev}
\|\mathbb E_s (Y_s^{\prime}-\bar{Y}_s^{\prime}) \eta_{s,t}^{(2)}\|_p
\leq \|(Y_s^{\prime}-\bar{Y}_s^{\prime}) \eta_{s,t}^{(2)}\|_p
\leq \interleave \boldsymbol{\eta} \interleave_{\alpha}^2 |t-s|^{2 \alpha} (\|Y^{\prime}-\bar{Y}^{\prime}\|_{\beta',p} T^{\beta'}+\|Y_0^{\prime}-\bar{Y}_0^{\prime}\|_p).
\end{align}
By (\ref{Eint}) we have
\begin{align}\label{remint}
& \left \| \mathbb E_s \left(\int_s^t Y_r-\bar{Y}_r  \mathrm{d} \boldsymbol{\eta} _r - (Y_s-\bar{Y}_s) \eta_{s,t}-(Y_s^{\prime}-\bar{Y}_s^{\prime}) \eta_{s,t}^{(2)}  \right) \right\|_p \nonumber\\
\lesssim & (\interleave \boldsymbol{\eta} \interleave_{\alpha} \| \mathbb E_\bullet R^Y -\mathbb E_\bullet R^{\bar{Y}} \|_{\beta + \beta',p} + \interleave \boldsymbol{\eta} \interleave_{\alpha}^2 \|\mathbb E_\bullet (Y^{\prime}-\bar{Y}^{\prime} )\|_{\beta',p}) |t - s|^{\alpha + \beta + \beta'} \nonumber\\
\lesssim & (\interleave \boldsymbol{\eta} \interleave_{\alpha} \| \mathbb E_\bullet R^Y -\mathbb E_\bullet R^{\bar{Y}} \|_{\beta + \beta',p} + \interleave \boldsymbol{\eta} \interleave_{\alpha}^2 \| Y^{\prime}-\bar{Y}^{\prime} \|_{\beta',p}) |t - s|^{\alpha + \beta + \beta'}.
\end{align}
In view of estimates (\ref{remdev}) and (\ref{remint}), we have
\begin{align}\label{rem}
 \left\|\mathbb E_\bullet R^{\int_0^\cdot  Y_s-\bar{Y}_s \mathrm{d} \boldsymbol{\eta}_s} \right\|_{\alpha+\beta,p}
\lesssim & \interleave \boldsymbol{\eta} \interleave_{\alpha}^2  \|Y_0^{\prime}-\bar{Y}_0^{\prime}\|_p+ \interleave \boldsymbol{\eta} \interleave_{\alpha}^2 \|Y^{\prime}-\bar{Y}^{\prime}\|_{\beta',p} T^{\alpha-\beta+\beta'}  \nonumber\\
&+(\interleave \boldsymbol{\eta} \interleave_{\alpha} \| \mathbb E_\bullet R^Y -\mathbb E_\bullet R^{\bar{Y}} \|_{\beta + \beta',p} + \interleave \boldsymbol{\eta} \interleave_{\alpha}^2 \| Y^{\prime}-\bar{Y}^{\prime} \|_{\beta',p}) T^{\beta'} \nonumber\\
\lesssim & \interleave \boldsymbol{\eta} \interleave_{\alpha}^2  \|Y_0^{\prime}-\bar{Y}_0^{\prime}\|_p
+\interleave \boldsymbol{\eta} \interleave_{\alpha} (1+\interleave \boldsymbol{\eta} \interleave_{\alpha}) \|Y-\bar{Y}, Y^{\prime}-\bar{Y}^{\prime}\|_{\eta, \beta, \beta',p} T^{\beta'}.
\end{align}
Combining estimates (\ref{Holder}) and (\ref{rem}), we obtain
\begin{align*}
\left\| \int_0^\cdot Y_s-\bar{Y}_s \mathrm{d} \boldsymbol{\eta}_s, Y-\bar{Y} \right\|_{\eta, \alpha, \beta,p}
\lesssim & \interleave \boldsymbol{\eta} \interleave_{\alpha} (1+\interleave \boldsymbol{\eta} \interleave_{\alpha}) (\|Y_0-\bar{Y}_0\|_p +\|Y_0^{\prime}-\bar{Y}_0^{\prime}\|_p) \nonumber\\
&+\|Y-\bar{Y}\|_{\beta,p}+\interleave \boldsymbol{\eta} \interleave_{\alpha} (1+\interleave \boldsymbol{\eta} \interleave_{\alpha}) \|Y-\bar{Y}, Y^{\prime}-\bar{Y}^{\prime}\|_{\eta, \beta, \beta',p} T^{\beta'}.
\end{align*}
The proof is completed.   \hfill $\square$

~~~~~~~~~~~~~~~~~~~~\\
\textbf{Proof of Theorem \ref{wellpose}}.
Define
\begin{align*}
&Z^\varepsilon := \begin{pmatrix} X^\varepsilon \\ Y^\varepsilon \end{pmatrix}, ~~~~
\mathcal Z := \begin{pmatrix} \xi \\ \gamma \end{pmatrix}, ~~~~\tilde{b}_t^\varepsilon(Z^\varepsilon_t) := \begin{pmatrix} b_t (X_t^\varepsilon,
		Y_t^\varepsilon) \\ \frac 1\varepsilon h_t (X_t^\varepsilon,
		Y_t^\varepsilon) \end{pmatrix},\\
&~~~~\tilde{\sigma}_t^\varepsilon(Z_t^\varepsilon) := \begin{pmatrix} \sigma_t (X_t^\varepsilon) \\ \frac 1{\sqrt{\varepsilon}} g_t (X_t^\varepsilon,
		Y_t^\varepsilon) \end{pmatrix},
~~~~\tilde{f}_t Z_t^\varepsilon :=\begin{pmatrix} f_t X_t^\varepsilon \\ 0 \end{pmatrix}.
\end{align*}
With the above notation, Eq. (\ref{eq1}) can be reformulated into the following compact form:
\begin{equation}\label{eq8}
\left\{
\begin{aligned}
\mathrm{d} Z^\varepsilon_t
&= \tilde{b}_t^\varepsilon(Z^\varepsilon) \mathrm{d}t
 +\tilde{\sigma}_t^\varepsilon (Z^\varepsilon) \mathrm{d}W_t
 +\tilde{f}_t Z^\varepsilon  \mathrm{d} \boldsymbol{\eta}_t,\\
Z^\varepsilon_0&=\mathcal Z.
\end{aligned}
\right.
\end{equation}

Under assumptions $(\mathbf{A1})$ and $(\mathbf{A2})$, one can verify that the new coefficients in equation (\ref{eq8}) satisfy the conditions in \cite[Assumption 3.2]{HZ26}. Indeed, for almost every $\omega \in \Omega$ and any $t\in [0,T], z_i=(x_i, y_i) \in \mathbb{R}^n \times \mathbb{R}^m ,i=1,2$, we have
\begin{align*}
&|\tilde{b}_t^\varepsilon (z_1)-\tilde{b}_t^\varepsilon (z_2)|^2+|\tilde{\sigma}_t^\varepsilon(z_1)-\tilde{\sigma}_t^\varepsilon(z_2)|^2 \\
= &  |b_t(x_1, y_1)-b_t(x_2, y_2)|^2+ \frac 1{\varepsilon^2} |h_t(x_1, y_1)-h_t(x_2, y_2)|^2\\
&+|\sigma_t(x_1)-\sigma_t(x_2)|^2+ \frac 1\varepsilon |g_t(x_1, y_1)-g_t(x_2, y_2)|^2\\
\leq & C(1+\frac 1{\varepsilon^2})(|x_1-x_2|^2+|y_1-y_2|^2)\\
= & C(1+\frac 1{\varepsilon^2}) |z_1-z_2|^2,
\end{align*}
and
\begin{align*}
|\tilde{b}_t^\varepsilon (z_1)|^2+|\tilde{\sigma}_t^\varepsilon(z_1)|^2
=& |b_t(x_1, y_1)|^2 +\frac 1{\varepsilon^2} |h_t(x_1, y_1)|^2+|\sigma_t(x_1)|^2+\frac 1\varepsilon |g_t(x_1, y_1) |^2\\
\leq & [K_t^b(\omega)]^2+C(|x|^2+|y|^2)+[K_t^\sigma(\omega)]^2+C|x|^2+\frac 1{\varepsilon^2} C_T (1+|x|^2+|y|^2) \\
\leq & (K_t^b(\omega)+K_t^\sigma(\omega))^2 +C_T\left(1+\frac {1}{\varepsilon^2} \right) (1+|x|^2+|y|^2) \\
=&(K_t^b(\omega)+K_t^\sigma(\omega))^2 +C_T \left(1+\frac {1}{\varepsilon^2}\right) (1+|z|^2).
\end{align*}
Moreover, under assumption $(\mathbf{A4})$, it is readily verified that $(\tilde{f}, \tilde{f}^{\prime}) \in \mathbf{D}_{\eta}^{\beta, \beta'} L^\infty([0,T], \Omega; \mathcal L(\mathbb R^{d}; \mathbb{R}^{n} \times \mathbb{R}^{m}))$ and for some constant $K>0$,
\begin{equation*}
\operatorname*{ess\,sup}_{t \in [0,T],\omega\in\Omega} |\tilde{f}_t| \vee |\tilde{f}_t^\prime|  \vee \|\tilde{f}, \tilde{f}^\prime\|_{\eta, \beta, \beta',\infty} \leq K.
\end{equation*}
Hence by \cite[Theorem 3.5]{HZ26}, there exists a unique solution $(Z^\varepsilon, \tilde{f}Z^\varepsilon)  \in \mathbf{D}_{\eta}^{\bar{\alpha},\beta} L^p([0,T], \Omega; \mathbb{R}^{n} \times \mathbb{R}^{m})$.
The proof is completed.   \hfill $\square$

~~~~~~~~~~~~~~~~~~~~\\
\textbf{Proof of Lemma \ref{AuxiliaryEstimate}}.
The proof of estimate (\ref{Auxest}) is similar to that of (\ref{Yres}), we only prove (\ref{AimAuxdifference}).
It is easy to see that
\begin{align*}
	 \mathrm{d} ( Y_t^\varepsilon-\hat{Y}_t^\varepsilon)=&\frac 1\varepsilon \big[h_t(X_t^\varepsilon, Y_t^\varepsilon)-
	h_{t(\delta)}(X_{t(\delta)}^\varepsilon,\hat{Y}_t^\varepsilon)\big]\mathrm{d} t \\
&+ \frac 1{\sqrt{\varepsilon}}  \big[g_t(X_t^\varepsilon, Y_t^\varepsilon)-
	g_{t(\delta)}(X_{t(\delta)}^\varepsilon,\hat{Y}_t^\varepsilon)\big]\mathrm{d} W_t.
\end{align*}
For $|Y_t^\varepsilon-\hat{Y}_t^\varepsilon|^2$, applying It\^{o}'s formula we have
\begin{align*}
| Y_t^\varepsilon-\hat{Y}_t^\varepsilon |^2
=&\frac 2\varepsilon \int_0^t  \langle h_s (X_s^\varepsilon, Y_s^\varepsilon)-h_{s(\delta)}(X_{s(\delta)}^\varepsilon,\hat{Y}_s^\varepsilon), Y_s^\varepsilon-\hat{Y}_s^\varepsilon \rangle \mathrm{d} s \\
&+\frac 2{\sqrt{\varepsilon}} \int_0^t  \langle  [ g_s (X_s^\varepsilon, Y_s^\varepsilon)-g_{s(\delta)}(X_{s(\delta)}^\varepsilon,\hat{Y}_s^\varepsilon) ]\mathrm{d} W_s, Y_s^\varepsilon-\hat{Y}_s^\varepsilon \rangle  \\
&+\frac 1\varepsilon \int_0^t  | g_s (X_s^\varepsilon, Y_s^\varepsilon)-g_{s(\delta)}(X_{s(\delta)}^\varepsilon,\hat{Y}_s^\varepsilon) |^2 \mathrm{d} s .
\end{align*}
Taking expectations on both sides of the above equality, and then applying condition $({\mathbf{A2}})$ and Young's inequality, yields
\begin{align*}
\frac {\mathrm{d} }{\mathrm{d} t} \mathbb E| Y_t^\varepsilon-\hat{Y}_t^\varepsilon |^2
=&\frac 1{\varepsilon} \mathbb E \Big[ 2\langle h_t (X_t^\varepsilon, Y_t^\varepsilon)-h_t(X_t^\varepsilon,\hat{Y}_t^\varepsilon), Y_t^\varepsilon-\hat{Y}_t^\varepsilon \rangle
+| g_t (X_t^\varepsilon, Y_t^\varepsilon)-g_t(X_t^\varepsilon,\hat{Y}_t^\varepsilon) |^2  \Big] \\
&+ \frac 2{\varepsilon} \mathbb E  \langle h_t(X_t^\varepsilon,\hat{Y}_t^\varepsilon)-h_{t(\delta)}(X_{t(\delta)}^\varepsilon,\hat{Y}_t^\varepsilon), Y_t^\varepsilon-\hat{Y}_t^\varepsilon \rangle \\
&+ \frac 2{\varepsilon} \mathbb E  \langle g_t (X_t^\varepsilon, Y_t^\varepsilon)-g_t(X_t^\varepsilon,\hat{Y}_t^\varepsilon), g_t(X_t^\varepsilon,\hat{Y}_t^\varepsilon)-g_{t(\delta)}(X_{t(\delta)}^\varepsilon,\hat{Y}_t^\varepsilon) \rangle \\
&+\frac 1{\varepsilon} \mathbb E |g_t(X_t^\varepsilon,\hat{Y}_t^\varepsilon)-g_{t(\delta)}(X_{t(\delta)}^\varepsilon,\hat{Y}_t^\varepsilon)|^2\\
\leq& -\frac {\lambda }{\varepsilon} \mathbb E |Y_t^\varepsilon-\hat{Y}_t^\varepsilon |^2
+\frac {C}{\varepsilon} \mathbb E  \left [|Y_t^\varepsilon-\hat{Y}_t^\varepsilon | (|t-t(\delta)|+|X_t^\varepsilon-X_{t(\delta)}^\varepsilon|) \right]\\
&+\frac {C}{\varepsilon} |t-t(\delta)|^2 +\frac {C}{\varepsilon} \mathbb E|X_t^\varepsilon-X_{t(\delta)}^\varepsilon|^2   \\
\leq & -\frac {\lambda}{2\varepsilon} \mathbb E |Y_t^\varepsilon-\hat{Y}_t^\varepsilon |^2  +C \frac {\delta^2}\varepsilon +\frac {C}{\varepsilon} \mathbb E|X_t^\varepsilon-X_{t(\delta)}^\varepsilon|^2.
\end{align*}
The comparison theorem implies that
\begin{align*}
\mathbb E|  Y_t^\varepsilon-\hat{Y}_t^\varepsilon|^2
&\leq  \frac {C}{\varepsilon} \int_0^t e^{-\frac {\lambda}{2\varepsilon} (t-s)} \mathbb E |X_s^\varepsilon-X_{s(\delta)}^\varepsilon|^2 \mathrm{d} s+\frac {C}{\varepsilon} \int_0^t e^{-\frac {\lambda}{2\varepsilon} (t-s)} \delta^2 \mathrm{d} s  \\
&\leq \sup_{s\in [0,T] }\mathbb E|X_s^\varepsilon-X_{s(\delta)}^\varepsilon|^2 \cdot \frac {C}{\varepsilon} \int_0^t e^{-\frac {\lambda}{2\varepsilon} (t-s)}  \mathrm{d} s +C \delta^2 \\
&\leq  C \sup_{s\in [0,T] }\mathbb E|X_s^\varepsilon-X_{s(\delta)}^\varepsilon|^2+C \delta^2.
\end{align*}
By Lemma \ref{Xdifflem} we have
\begin{align*}
\|  Y_t^\varepsilon-\hat{Y}_t^\varepsilon\|_2 \leq C \sup_{s\in [0,T] }\|X_s^\varepsilon-X_{s(\delta)}^\varepsilon\|_2+C \delta
\leq C_{T, K, \interleave\boldsymbol{\eta} \interleave_{\alpha}} (1+\|\xi\|_2+\|\gamma\|_2) \delta^{\bar{\alpha}}.
\end{align*}
The proof is completed. \hfill $\square$

\begin{lemma} \label{phiest}
Let \(\Psi_k(s,r)\) be defined as in \eqref{psi}. Then, for any $0\leq r\leq s\leq \frac{\delta}{\varepsilon}$, the following estimate holds:
\begin{equation*}
\Psi_k(s,r) \leq C(1+\|\xi\|_2^2+\| \gamma \|_2^2) e^{-\frac \lambda 2 (s-r)}.
\end{equation*}	
\end{lemma}
\begin{proof}
Recall that
\begin{equation*}
	\Psi_k(s,r)= \mathbb E\left[ \langle b_{k\delta}(X_{k\delta}^\varepsilon,\hat{Y}_{s\varepsilon+k\delta}^\varepsilon)-\bar{b}_{k\delta}(X_{k\delta}^\varepsilon),b_{k\delta}(X_{k\delta}^\varepsilon,\hat{Y}_{r\varepsilon+k\delta}^\varepsilon)-\bar{b}_{k\delta}(X_{k\delta}^\varepsilon) \rangle \right].
\end{equation*}
For $s>0$, let $X$ and $Y$ be $\mathbb R^n$- and $\mathbb R^m$-valued $\mathcal F_s$-measurable random variables, respectively.  We consider the following equation
$$
\left\{ \begin{aligned}
	\mathrm{d} Y_t&=\frac 1\varepsilon h_s(X,Y_t)\mathrm{d} t+\frac 1{\sqrt{\varepsilon}}g_s(X,Y_t)\mathrm{d} W_t, ~~t\geq s,\\
	Y_s&=Y,
\end{aligned} \right.
$$
which admits a unique solution $\{\widetilde{Y}^{\varepsilon,s,X,Y}_t\}_{t\geq s}$ under assumptions ($\mathbf{A2}$) and ($\mathbf{A3}$).
By the definition of the auxiliary process (\ref{Auxeq}), for each $k\in\mathbf N_0$ with $k \leq [T/\delta]-1$ and any $t\in[k\delta,(k+1)\delta]$, we have
\begin{center}
	$\hat{Y}^\varepsilon_t=\widetilde{Y}^{\varepsilon,k\delta,X^\varepsilon_{k\delta},\hat{Y}^\varepsilon_{k\delta}}_t$, ~~~~$\mathbb P$-a.s.
\end{center}
Therefore, $\Psi_k(s,r)$ can be rewritten as
\begin{align*}
	\Psi_k(s,r)
	=&\mathbb E\left[ \big\langle b_{k\delta}(X^\varepsilon_{k\delta},\widetilde{Y}^{\varepsilon,k\delta,X^\varepsilon_{k\delta}, \hat{Y}^\varepsilon_{k\delta}}_{s\varepsilon+k\delta})-\bar{b}_{k\delta}(X^\varepsilon_{k\delta}),b_{k\delta}(X^\varepsilon_{k\delta},\widetilde{Y}^{\varepsilon,k\delta,X^\varepsilon_{k\delta},
		\hat{Y}^\varepsilon_{k\delta}}_{r\varepsilon+k\delta})-
	\bar{b}_{k\delta}(X^\varepsilon_{k\delta}) \big\rangle \right] \\
	=&\int_{\Omega}\mathbb E \Big[ \big\langle b_{k\delta}(X^\varepsilon_{k\delta},\widetilde{Y}^{\varepsilon,k\delta,X^\varepsilon_{k\delta},
		\hat{Y}^\varepsilon_{k\delta}}_{s\varepsilon+k\delta})-\bar{b}_{k\delta}(X^\varepsilon_{k\delta}), \\
	&~~~~~~~~~~b_{k\delta}(X^\varepsilon_{k\delta},\widetilde{Y}^{\varepsilon,k\delta,X^\varepsilon_{k\delta},
		\hat{Y}^\varepsilon_{k\delta}}_{r\varepsilon+k\delta})-
	\bar{b}_{k\delta}(X^\varepsilon_{k\delta}) \big \rangle \Big|\mathcal F_{k\delta}\Big](\omega)\mathbb P(\mathrm{d} \omega)\\
	=&\int_{\Omega} \mathbb E\Big[ \big\langle b_{k\delta}(X^\varepsilon_{k\delta}(\omega),\widetilde{Y}^{\varepsilon,k\delta,X^\varepsilon_{k\delta}(\omega),
		\hat{Y}^\varepsilon_{k\delta}(\omega)}_{s\varepsilon+k\delta})-
	\bar{b}_{k\delta}(X^\varepsilon_{k\delta}(\omega)),\\
	&~~~~~~~~~~ b_{k\delta}(X^\varepsilon_{k\delta}(\omega),\widetilde{Y}^{\varepsilon,k\delta,X^\varepsilon_{k\delta}(\omega),
		\hat{Y}^\varepsilon_{k\delta}(\omega)}_{r\varepsilon+k\delta})-
	\bar{b}_{k\delta}(X^\varepsilon_{k\delta}(\omega)) \big\rangle \Big]\mathbb P(\mathrm{d} \omega).
\end{align*}
Here, going from second to the third equality, we used the fact that $X^\varepsilon_{k\delta}$ and $\hat{Y}^\varepsilon_{k\delta}$ are $\mathcal F_{k\delta}$-measurable, and for any fixed $(x,y)\in \mathbb{R}^n \times \mathbb{R}^m$, $\{\widetilde{Y}^{\varepsilon,k\delta,x,y}_{s\varepsilon+k\delta}\}_{s\geq0}$ is independent of $\mathcal F_{k\delta}$.

According to the definition of process $\{\widetilde{Y}^{\varepsilon,k\delta,
	x,y}_t\}_{t\geq0}$, for each $k\in\mathbf N_0$, using a shift transformation, we have $\mathbb P$-a.s.,
\begin{align}\label{Step3equ}
	\widetilde{Y}^{\varepsilon,k\delta,x,y}_{s\varepsilon+k\delta}
	=&y+\frac 1\varepsilon\int_{k\delta}^{s\varepsilon+k\delta}h_{k\delta}(x,\widetilde{Y}^{\varepsilon,k\delta,x,y}_r)\mathrm{d} r+
	\frac 1{\sqrt{\varepsilon}}\int_{k\delta}^{s\varepsilon+k\delta}g_{k\delta}(x,\widetilde{Y}^{\varepsilon,k\delta,x,y}_r)\mathrm{d}W_r\nonumber\\
	=&y+\frac 1\varepsilon\int_0^{s\varepsilon}h_{k\delta}(x,\widetilde{Y}^{\varepsilon,k\delta,x,y}_{r+k\delta})\mathrm{d}r+\frac 1{\sqrt{\varepsilon}}\int_0^{s\varepsilon}g_{k\delta}(x,\widetilde{Y}^{\varepsilon,k\delta,x,y}_{r+k\delta})\mathrm{d}W^{k\delta}_r\nonumber\\
	=&y+\int_0^s h_{k\delta}(x,\widetilde{Y}^{\varepsilon,k\delta,x,y}_{r\varepsilon+k\delta})\mathrm{d}r
	+\int_0^s g_{k\delta}(x,\widetilde{Y}^{\varepsilon,k\delta,x,y}_{r\varepsilon+k\delta})\mathrm{d} \bar{W}^{k\delta}_r,
\end{align}
where $W^{k\delta}_r:=W_{r+k\delta}-W_{k\delta}$ and $\bar{W}^{k\delta}_r:=\frac 1{\sqrt{\varepsilon}}W^{k\delta}_{r\varepsilon}$.

Recall the solution of the frozen equation satisfies
\begin{equation}\label{froz}
Y_s^{k\delta,x,y}=y +\int_0^s h_{k\delta}(x,Y_r^{k\delta,x,y}) \mathrm{d} r+ \int_0^s g_{k \delta}(x,Y_r^{k\delta,x,y}) \mathrm{d} \widetilde{W}_r.
\end{equation}
The uniqueness of solutions to Eqs.~(\ref{Step3equ}) and (\ref{froz}) implies that the distribution of $\{\widetilde{Y}^{\varepsilon,k\delta,x,y}_{s\varepsilon+k\delta}\}_{0\leq s\leq \frac \delta\varepsilon}$ coincides with the distribution of $\{Y^{k\delta,x,y}_s\}_{0\leq s\leq \frac \delta\varepsilon}$. So we have
\begin{align*}
	\Psi_k(s,r)=&\int_\Omega \widetilde{\mathbb E} \Big[ \big\langle b_{k\delta}(X^\varepsilon_{k\delta}(\omega),Y^{k\delta,X^\varepsilon_{k\delta}(\omega),
		\hat{Y}^\varepsilon_{k\delta}(\omega)}_s)-\bar{b}_{k\delta}(X^\varepsilon_{k\delta}(\omega)),\\
	&\qquad\quad b_{k\delta}(X^\varepsilon_{k\delta}(\omega),Y^{k\delta,X^\varepsilon_{k\delta}(\omega),
		\hat{Y}^\varepsilon_{k\delta}(\omega)}_r)-\bar{b}_{k\delta}(X^\varepsilon_{k\delta}(\omega)) \big\rangle \Big] \mathbb P(\mathrm{d} \omega)\\
	=&\int_\Omega\int_{\widetilde{\Omega}}\Big\langle \widetilde{\mathbb E} \Big[b_{k\delta}(X^\varepsilon_{k\delta}(\omega),Y^{k\delta, X^\varepsilon_{k\delta}(\omega),
		Y^{k\delta, X^\varepsilon_{k\delta}(\omega),\hat{Y}^\varepsilon_{k\delta}(\omega)}_r(\omega')}_{s-r})-
	\bar{b}_{k\delta}(X^\varepsilon_{k\delta}(\omega))\Big],\\
	&\qquad\qquad b_{k\delta}(X^\varepsilon_{k\delta}(\omega),Y^{k\delta, X^\varepsilon_{k\delta}(\omega),
		\hat{Y}^\varepsilon_{k\delta}(\omega)}_r(\omega'))-\bar{b}_{k\delta}(X^\varepsilon_{k\delta}(\omega))\Big\rangle
	\widetilde{\mathbb P}(\mathrm{d} \omega')\mathbb P(\mathrm{d} \omega),	
\end{align*}
where the second equality follows from the Markov property of the process $\{Y^{t, x,y}_s\}_{s\geq 0}$.
By condition ($\mathbf{A1}$), Lemma \ref{ergo} and estimate (\ref{frozenest}), we obtain
\begin{align*}
	\Psi_k(s,r)
	&\leq C\int_\Omega \int_{\widetilde{\Omega}}\Big\{\Big[1+|X^\varepsilon_{k\delta}(\omega)|+|Y^{k\delta, X^\varepsilon_{k\delta}(\omega),
		\hat{Y}^\varepsilon_{k\delta}(\omega)}_r(\omega')|\Big]  e^{-\frac \lambda 2 (s-r)}  \nonumber\\
	&~~~\times\Big[K_{k \delta}^b(\omega)+|X^\varepsilon_{k\delta}(\omega)|+|Y^{k\delta, X^\varepsilon_{k\delta}(\omega),
		\hat{Y}^\varepsilon_{k\delta}(\omega)}_r(\omega')|\Big]\Big\}\widetilde{\mathbb
		P}(\mathrm{d} \omega')\mathbb P(\mathrm{d} \omega)  \nonumber\\
	&\leq C\int_\Omega\Big[|K_{k \delta}^b(\omega)|^2+|X^\varepsilon_{k\delta}(\omega)|^2+|\hat{Y}^\varepsilon_{k\delta}(\omega)|^2 \Big]\mathbb P(\mathrm{d} \omega) e^{-\frac \lambda 2 (s-r)}   \nonumber\\
	&\leq C \left[ \mathbb E|K_{k \delta}^b|^2+\|X^\varepsilon_{k\delta}\|_2^2+\|\hat{Y}^\varepsilon_{k\delta}\|_2^2\right] e^{-\frac \lambda 2 (s-r)}   \nonumber\\
	&\leq C(1+\|\xi\|_2^2+\| \gamma \|_2^2) e^{-\frac \lambda 2 (s-r)},
\end{align*}
where in the last inequality, we used (\ref{X1}) and (\ref{Auxest}).
\end{proof}

\section*{Acknowledgements}
Y. Xu was partially supported by National Natural Science Foundation (NSF) of China under Grant No. U2441204.
M. Li and B. Pei were partially supported by NSFC under Grant No.12672040, Natural Science Basic Research Program of Shaanxi under Grant No. 2026JC-JCQN-010, Fundamental Research Funds for the Central Universities.

\end{document}